\documentclass[notitlepage,11pt,reqno]{amsart}
\usepackage[foot]{amsaddr}
\usepackage{amssymb,nicefrac,bm,upgreek,mathtools,verbatim}
\usepackage[final]{hyperref}
\usepackage[mathscr]{eucal}
\usepackage{dsfont}
\usepackage[normalem]{ulem}
\usepackage{amsopn}

\usepackage[margin=1in]{geometry}
\allowdisplaybreaks

\newcommand{\stkout}[1]{\ifmmode\text{\sout{\ensuremath{#1}}}\else\sout{#1}\fi}

\newtheorem{lemma}{Lemma}[section]
\newtheorem{theorem}{Theorem}[section]
\newtheorem{proposition}{Proposition}[section]
\newtheorem{corollary}{Corollary}[section]

\theoremstyle{definition}
\newtheorem{definition}{Definition}[section]

\theoremstyle{remark}
\newtheorem{remark}{Remark}[section]
\numberwithin{equation}{section}
\numberwithin{theorem}{section}
\numberwithin{equation}{section}

\hypersetup{
 colorlinks=true,
 citecolor=mblue,
 linkcolor=mblue,
 urlcolor = mblue,
 anchorcolor = blue,
 frenchlinks=false,
 pdfborder={0 0 0},
 naturalnames=false,
 hypertexnames=false,
 breaklinks}

\usepackage[capitalize,nameinlink]{cleveref}

\crefname{section}{Section}{Sections}
\crefname{subsection}{Subsection}{Subsections}
\crefname{condition}{Condition}{Conditions}
\crefname{hypothesis}{Hypothesis}{Conditions}
\crefname{assumption}{Assumption}{Assumptions}
\crefname{lemma}{Lemma}{Lemmas}
\crefname{fact}{Fact}{Facts}
\crefname{corollary}{Corollary}{Corollaries}
\crefname{theorem}{Theorem}{Theorems}
\crefname{claim}{Claim}{Claims}

\Crefname{figure}{Figure}{Figures}

\crefformat{equation}{\textup{#2(#1)#3}}
\crefrangeformat{equation}{\textup{#3(#1)#4--#5(#2)#6}}
\crefmultiformat{equation}{\textup{#2(#1)#3}}{ and \textup{#2(#1)#3}}
{, \textup{#2(#1)#3}}{, and \textup{#2(#1)#3}}
\crefrangemultiformat{equation}{\textup{#3(#1)#4--#5(#2)#6}}%
{ and \textup{#3(#1)#4--#5(#2)#6}}{, \textup{#3(#1)#4--#5(#2)#6}}%
{, and \textup{#3(#1)#4--#5(#2)#6}}

\Crefformat{equation}{#2Equation~\textup{(#1)}#3}
\Crefrangeformat{equation}{Equations~\textup{#3(#1)#4--#5(#2)#6}}
\Crefmultiformat{equation}{Equations~\textup{#2(#1)#3}}{ and \textup{#2(#1)#3}}
{, \textup{#2(#1)#3}}{, and \textup{#2(#1)#3}}
\Crefrangemultiformat{equation}{Equations~\textup{#3(#1)#4--#5(#2)#6}}%
{ and \textup{#3(#1)#4--#5(#2)#6}}{, \textup{#3(#1)#4--#5(#2)#6}}%
{, and \textup{#3(#1)#4--#5(#2)#6}}

\crefdefaultlabelformat{#2\textup{#1}#3}

\newcommand{\vertiii}[1]{{\left\vert\kern-0.25ex\left\vert\kern-0.25ex\left\vert #1
 \right\vert\kern-0.25ex\right\vert\kern-0.25ex\right\vert}}

\newcommand{\R}{\mathbb R}
\newcommand{\Ls}{(-\Delta)^s}
\newcommand{\E}{\mathcal E_s}
\DeclareMathOperator{\dist}{dist}
\newcommand{\Et}{\mathcal E_t}
\newcommand{\Lt}{(-\Delta)^t}
\newcommand{\La}{L_b}
\DeclareMathOperator{\supp}{supp}

\usepackage{color}
\definecolor{dmagenta}{rgb}{.4,.1,.5}
\definecolor{dblue}{rgb}{.0,.0,.5}
\definecolor{mblue}{rgb}{.0,.0,.55}
\definecolor{ddblue}{rgb}{.0,.0,.4}
\definecolor{dred}{rgb}{.7,.0,.0}
\definecolor{dgreen}{rgb}{.0,.5,.0}
\definecolor{Eeom}{rgb}{.0,.0,.5}

\makeatletter
\@namedef{subjclassname@2020}{\textup{2020} Mathematics Subject Classification}
\makeatother

\begin{document}
\title[A local-nonlocal segregation problem]
{A local-nonlocal segregation problem}

\author[Ioannis Athanasopoulos]{Ioannis Athanasopoulos$^*$}
\address{$^*$Department of Mathematics,
University of Crete,
71409, Heraklion, GREECE}
\email{athan@uoc.gr}

\author[Emmanouil Milakis]{Emmanouil Milakis$^\dag$ $^\ddag$}
\address{$^\dag$Department of Mathematics \& Statistics,
University of Cyprus,
P. O. Box 20537, Nicosia, 1678 CYPRUS}
\email{emilakis@ucy.ac.cy}
\thanks{$^\ddag${Corresponding author}}




\begin{abstract}
We study the strong-competition limit of a segregation system in which
one population diffuses by $\Delta$ and the other by $(-\Delta)^s$,
$1/2<s<1$. We prove interior H\"older estimates independent of the
competition parameter, hence compactness. Every limit is, locally, the
gap and pressure of a fractional obstacle problem of order $1-s$, which
gives optimal regularity. The free boundary splits into a regular part
of frequency $2-s$, locally a $C^{1,\alpha}$ hypersurface, and a
singular part of frequency two with unique quadratic blow-ups. The
reaction is absolutely continuous, and finite mass near the fixed
boundary yields uniqueness for prescribed energy data.
\end{abstract}

\maketitle

\setcounter{tocdepth}{2}{\small\linespread{0.9}\selectfont\tableofcontents}

\section{Introduction}

Spatial segregation arises in competition systems when the interaction
strength tends to infinity \cite{CTV05,DHMP}. The limiting populations
have disjoint positivity sets, whose boundaries constitute free
boundaries. We consider two populations with different diffusion
operators: the Laplacian for one component and the integral fractional
Laplacian for the other. This coupling is motivated by population
dynamics. Field data indicate that animal movement can follow both
Brownian and L\'evy-flight patterns, with individuals switching between
them according to habitat \cite{HQD10}; at the macroscopic level these
correspond to local and fractional diffusion, respectively. For $n\ge 2$
and $1/2<s<1$, we consider the approximating system 
\[
\Delta u_\varepsilon=\varepsilon^{-1}u_\varepsilon v_\varepsilon,
\qquad
(-\Delta)^s v_\varepsilon=-\varepsilon^{-1}u_\varepsilon v_\varepsilon.
\]
The components are nonnegative and uniformly bounded; the bound for
$v_\varepsilon$ includes its exterior values. The principal questions
concern uniform interior regularity, compactness as $\varepsilon\downarrow 0$,
the structure of the limiting free boundary, and uniqueness under
prescribed data.

Segregation systems with local diffusion were studied, among others, by Berestycki, Lin, Wei, and Zhao
\cite{BLWZ}, Berestycki, Terracini, Wang, and Wei \cite{BTWW}, Caffarelli, Karakhanyan, and Lin \cite{CKL},  Caffarelli and Lin \cite{CL08}, Conti, Terracini, and Verzini \cite{CTV05},  Noris, Tavares, Terracini, and Verzini \cite{NTTV10},  and Soave and Zilio \cite{SZ15}. For systems with a common fractional
diffusion order, uniform regularity and segregation limits were investigated by
Terracini, Verzini, and Zilio~\cite{TVZsmall,TVZhalf} and by Verzini and
Zilio~\cite{VZ}; regularity of segregated fractional configurations was further
studied by Tortone and Zilio~\cite{TZ}. Related free-boundary problems for
different operators were treated by Caffarelli, De Silva, and Savin~\cite{CDS}
in the two-membranes setting. Their constraint orders two membranes; our
present limit concerns nonnegative segregated densities linked by a balance law.
A different nonlocal interaction occurs
in the model of Caffarelli, Patrizi, and Quitalo~\cite{CPQ}, where local diffusion
is coupled to competition over neighborhoods of a prescribed radius. That
mechanism enforces separation of the populations at a positive distance.
In the present system, competition is pointwise and nonlocality occurs in
diffusion. We will see that whenever both limiting phases occur in a connected domain, their
distance is zero (see Corollary~\ref{prop:no-gap}). Models
combining local and nonlocal diffusion for a single population were
studied by Berestycki, Coulon, Roquejoffre, and Rossi \cite{BCRR15}.
To the best of our knowledge, the competition system
considered here, in which two segregating species disperse by different
mechanisms, has not been treated before. 

Our first result is an estimate independent of the competition parameter:
for every compact $K\Subset D$ and every $0<\beta<2s-1$,
\[
\|u_\varepsilon\|_{C^{2-2s+\beta}(K)}
+\|v_\varepsilon\|_{C^\beta(K)}\leq C.
\]
The proof uses simultaneous normalization of two different H\"older seminorms.
The required Liouville theorem follows from the complementary-order identity
\[
(-\Delta)^{1-s}\delta_h U=\delta_h V,
\qquad \delta_h f(x)=f(x+h)-f(x),
\]
for entire pairs satisfying the balance equation and the corresponding
sublinear H\"older bounds. At a maximum of an increment of $U$, this identity
combines with the reaction equation, or with segregation, to force constancy.
This supplies the mixed-order argument within the blow-up and Liouville method
used for competition systems~\cite{TVZsmall}.
The restriction $s>1/2$ also ensures integrability
of the linear tail error introduced by localization.

For fixed exterior data, the estimates yield subsequential local uniform
convergence and convergence of the reaction measures to a nonnegative Radon
measure $\mu$. The limiting equations are
\[
u,v\geq0,\qquad uv=0,\qquad
\Delta u=\mu=-(-\Delta)^s v \quad\text{in }D.
\]
These conclusions require neither a contact-density hypothesis nor an assumed
geometry of the interface. Global boundedness of the nonlocal component suffices
for the tail estimates. We prove that the limiting balance law determines an obstacle problem of complementary order
$t=1-s$. For a suitable cutoff $\chi$, the localized potential
$q=I_{2t}(\chi v)$ satisfies $q-u=\psi$, where $\psi$ is real analytic in the
localization region. Thus $u$ is the obstacle gap and $v$ is its pressure.
The extension of Caffarelli and Silvestre~\cite{CS}, together with the analytic
lifting construction of Garofalo and Ros-Oton~\cite{GRO}, produces an exact local
minimizer for a zero thin obstacle. We show the correspondence for every
bounded segregated balance pair, then the established obstacle estimates
of Caffarelli, Salsa, and Silvestre~\cite{CSS} give
$u\in C^{1,1-s}_{\mathrm{loc}}(D)$ and
$v\in C^s_{\mathrm{loc}}(D)$.

In the second part of the paper, we provide the complete decomposition of the free boundary which requires an additional (though common for obstacle type problems) property
of the mixed system. Strict positivity of the nonlocal kernel gives
$\Delta u\geq c>0$ locally in the positive phase, with a constant determined by
positive mass of $v$. Consequently,
$\sup_{B_r(x_0)}u\geq c r^2$ at every free-boundary point. This estimate excludes
frequencies greater than two and combined with the obstacle frequency gap, it leaves
only the regular frequency $2-s$ and the singular frequency two. The implication
from quadratic nondegeneracy to this frequency restriction follows the method of
Barrios, Figalli, and Ros-Oton~\cite{BFR}; the nondegeneracy estimate here follows
directly from the mixed balance equations.

The regular-set analysis uses the frequency and boundary-Harnack theory of
Athanasopoulos, Caffarelli, and Salsa~\cite{ACS} and its fractional counterpart
\cite{CSS}. The quadratic singular blow-ups and their $C^1$ stratification use
the Monneau method~\cite{Monneau}, its thin-obstacle development
\cite{GP}, and the weighted theory of Garofalo and Ros-Oton~\cite{GRO}.
Higher regularity of regular fractional free boundaries is established in
\cite{KRS}; epiperimetric methods provide further quantitative results
\cite{Carducci}. The contribution here is the identification of the mixed system
with the applicable obstacle class and the exclusion of all remaining frequency
classes. The resulting manifold covering and the estimate
$\mu(B_r(x))\leq C r^{n-s}$ imply that the free boundary carries no reaction mass.
The phase equations then yield $\mu=\rho\,dx$ with
$\rho\in L^1_{\mathrm{loc}}(D)$.  

Finally, uniqueness is established in a class with prescribed energy traces and
finite reaction mass near the fixed boundary. Segregation gives opposite signs
for the component differences, permitting an $L^1$ comparison of the local and
fractional Dirichlet generators~\cite{Ouhabaz}. A compact interior interface is a sufficient
condition for the required boundary integrability. An annular construction gives
a nontrivial example with both populations present. Convergence of the entire
approximating family follows when all cluster pairs retain the same prescribed
traces and satisfy the boundary-mass hypothesis.

\subsection{Preliminaries}

Let $D\subset\R^n$ be open, $n\ge2$, and $1/2<s<1$. The system considered in this paper is
\begin{equation}\label{eq:intro-system}
\Delta u_\varepsilon=\varepsilon^{-1}u_\varepsilon v_\varepsilon,
\qquad (-\Delta)^sv_\varepsilon=-\varepsilon^{-1}u_\varepsilon v_\varepsilon
\quad\text{in }D,
\end{equation}
with $0\le u_\varepsilon\le M$ in $D$ and $0\le v_\varepsilon\le M$ on $\R^n$. The balance equation, understood in the distributional sense, is then
\begin{equation}\label{eq:intro-balance}
\Delta u_\varepsilon=-(-\Delta)^sv_\varepsilon.
\end{equation}

For $0<\theta<1$, the integral fractional Laplacian is defined by
\begin{equation}\label{eq:normalization}
(-\Delta)^\theta f(x)=c_{n,\theta}\operatorname{PV}\int_{\R^n}
\frac{f(x)-f(z)}{|x-z|^{n+2\theta}}\,dz,
\qquad c_{n,\theta}=\frac{4^\theta\Gamma(n/2+\theta)}{\pi^{n/2}|\Gamma(-\theta)|}.
\end{equation}
Here PV is the limit with $B_\delta(x)$ removed as $\delta\downarrow0$. The symbol $\Gamma(a)$ in constants denotes Euler's Gamma function, distinguished by its argument from the free boundary $\Gamma$ below in the text.  For bounded measurable $f$, the distributional convention is
\[
\langle(-\Delta)^\theta f,\phi\rangle
=\int_{\R^n}f(x)(-\Delta)^\theta\phi(x)\,dx,
\qquad\phi\in C_c^\infty(\R^n).
\]
A bounded function is $\theta$-harmonic in $O$ if this distribution vanishes in $O$. The distributional pairing includes all exterior values. For $R>0$, $|x|\le R/2$, and $|f|\le M$ on $\R^n$, the tail satisfies
\[
\int_{|z|>R}\frac{|f(z)|}{|x-z|^{n+2\theta}}\,dz
\le\frac{2^{n+2\theta}M|\mathbb S^{n-1}|}{2\theta}R^{-2\theta}.
\]

The Fourier transform and convolution are defined by
\[
\widehat f(\xi)=\int_{\R^n}e^{-ix\cdot\xi}f(x)\,dx,
\qquad f(x)=(2\pi)^{-n}\int_{\R^n}e^{ix\cdot\xi}\widehat f(\xi)\,d\xi,
\quad (f*g)(x)=\int f(x-z)g(z)\,dz,
\]
with the inverse formula understood in its appropriate function or distribution class. 

For $0<\alpha<n$, the Riesz kernel and potential are
\begin{equation}\label{eq:notation-riesz}
K_\alpha(x)=a_{n,\alpha}|x|^{\alpha-n},\qquad
a_{n,\alpha}=\frac{\Gamma((n-\alpha)/2)}{2^\alpha\pi^{n/2}\Gamma(\alpha/2)},
\qquad I_\alpha f=\mathcal I_\alpha f=K_\alpha*f.
\end{equation}
For a compactly supported measure $\nu$, this means $I_\alpha\nu(x)=a_{n,\alpha}\int|x-z|^{\alpha-n}\,d\nu(z)$, interpreted as a locally integrable potential; it need not be finite at every point. In particular,
\begin{equation}\label{eq:notation-I2t}
I_{2t}f(x)=\frac{\Gamma(n/2-t)}{2^{2t}\pi^{n/2}\Gamma(t)}
\int_{\R^n}\frac{f(z)}{|x-z|^{n-2t}}\,dz,
\qquad t=1-s.
\end{equation}
For the localized data used here, $(-\Delta)^tI_{2t}f=f$, $(-\Delta)^sI_{2s}f=f$, and $-\Delta I_{2-2s}f=(-\Delta)^sf$ distributionally. In the Appendix we provide the proofs of  these identities. Throughout the paper, the data to which $I_\alpha$ is applied are compactly supported.

For $0<\theta<1$, the bilinear energy and its quadratic form are
\begin{equation}\label{eq:notation-energy}
\mathcal E_\theta(f,k)=\frac{c_{n,\theta}}2\iint_{\R^n\times\R^n}
\frac{(f(x)-f(z))(k(x)-k(z))}{|x-z|^{n+2\theta}}\,dx\,dz,
\qquad\mathcal E_\theta(f)=\mathcal E_\theta(f,f).
\end{equation}
For admissible functions and test functions, the bilinear energy equals the distributional pairing $\langle(-\Delta)^\theta f,k\rangle$. Throughout the text, unspecified double integrals in these energy identities run over $\R^n\times\R^n$.

We set $H^1(O)=W^{1,2}(O)$ and $H_0^1(O)=\overline{C_c^\infty(O)}^{H^1(O)}$. For $0<\theta<1$,
\[
H^\theta(O)=W^{\theta,2}(O),\qquad
\|f\|_{H^\theta(O)}^2=\|f\|_{L^2(O)}^2+
\iint_{O\times O}\frac{|f(x)-f(z)|^2}{|x-z|^{n+2\theta}}\,dx\,dz.
\]
The zero-exterior energy space is
\begin{equation}\label{eq:notation-X}
X_\theta(O)=\{f\in H^\theta(\R^n):f=0\text{ a.e. on }O^c\}.
\end{equation}
From now on,   $u-h\in H_0^1(D)$ encodes the local Dirichlet datum, whereas $v-g\in X_s(D)$ encodes the fractional exterior datum.

For $0<\beta<1$ and a compact set $K$, we define
\[
[f]_{C^\beta(K)}=\sup_{\substack{x,z\in K\\x\ne z}}
\frac{|f(x)-f(z)|}{|x-z|^\beta},\qquad
\|f\|_{C^\beta(K)}=\sup_{x\in K}|f(x)|+[f]_{C^\beta(K)}.
\]

Let a family indexed by $\varepsilon\in(0,1)$ satisfy
\begin{equation}\label{eq:system}
\Delta u_\varepsilon=R_\varepsilon,\qquad
\Ls v_\varepsilon=-R_\varepsilon\quad\hbox{in }D,
\qquad R_\varepsilon=\varepsilon^{-1}u_\varepsilon v_\varepsilon,
\end{equation}
with
\begin{equation}\label{eq:bounds}
0\le u_\varepsilon\le M\quad\hbox{in }D,
\qquad 0\le v_\varepsilon\le M\quad\hbox{on }\R^n.
\end{equation}
The equations hold in distributions, and the components satisfy
\begin{equation}\label{eq:spaces}
u_\varepsilon\in H^1_{\rm loc}(D),\qquad
v_\varepsilon\in H^s_{\rm loc}(D)\cap L^\infty(\R^n).
\end{equation}
For $\phi\in C_c^\infty(D)$, the distributional equations mean
\begin{equation}\label{eq:distributional-convention}
\int_Du_\varepsilon\Delta\phi=\int_D R_\varepsilon\phi,
\qquad
\int_{\R^n}v_\varepsilon\Ls\phi=-\int_D R_\varepsilon\phi.
\end{equation}
For fixed $\varepsilon$, $R_\varepsilon\in L^\infty(D)$ and $\|R_\varepsilon\|_\infty\le M^2/\varepsilon$. 

The nonnegative components $u_\varepsilon$ (local diffusion) and $v_\varepsilon$ (nonlocal diffusion) define their reaction density and measure by
\[
R_\varepsilon=\varepsilon^{-1}u_\varepsilon v_\varepsilon,
\qquad d\mu_\varepsilon=R_\varepsilon\,dx.
\]

We now give the definition of a bounded segregated balance pair.
\begin{definition}\label{ii:def:pair}
Let $D\subset\R^n$ be open, $n\ge2$, and $s\in(1/2,1)$. A bounded segregated balance pair in $D$ is a pair $(u,v)$ for which
\[
0\le u\le M\text{ in }D,\qquad 0\le v\le M\text{ on }\R^n,\qquad uv=0\text{ a.e. in }D,
\]
and there is a nonnegative Radon measure $\mu$ on $D$ such that
\begin{equation}\label{ii:eq:balance}
\Delta u=\mu=-\Ls v\quad\text{in }\mathcal D'(D).
\end{equation}
For bounded $v$, the last equation means
$\int_{\R^n}v\Ls\phi=-\int_D\phi\,d\mu$ for $\phi\in C_c^\infty(D)$.
\end{definition}

The symbols $u,v,\mu$ denote a segregated limit: $uv=0$ a.e. and $\Delta u=\mu=-(-\Delta)^sv$ in $D$, with $\mu\ge0$; Definition~\ref{ii:def:pair} specifies the complete class. Once continuity is obtained, we are allowed to write
\[
\Omega_u=\{u>0\}\cap D,\quad\Omega_v=\{v>0\}\cap D,
\quad\Lambda=\{u=0\}\cap D,\quad\Gamma=\partial\Omega_u\cap D.
\]
The set $\Lambda$ is the contact set, and $\Gamma$ is the free boundary of the local component. The notation $\operatorname{int}_D\Lambda$ denotes its interior relative to $D$.

In the extension space, we write $X=(x,y)\in\R^{n+1}$ and
\[
\mathbb B_r(X_0)=\{X:|X-X_0|<r\},\quad\mathbb B_r=\mathbb B_r(0),
\quad L_bW=\operatorname{div}(|y|^b\nabla W).
\]
The gradient and divergence in $L_b$ use all $n+1$ variables while the thin space is $\{y=0\}$. The weighted space $H^1(\mathbb B_R,|y|^b)$ consists of functions with
\[
\int_{\mathbb B_R}|y|^b(|W|^2+|\nabla W|^2)\,dX<\infty.
\]
Its weighted Dirichlet energy is $\int|y|^b|\nabla W|^2\,dX$ and  thin traces are interpreted in the weighted Sobolev sense.

The exponent $\alpha_*\in(0,1)$ denotes the regularity exponent of the regular free boundary. The regular set $\Gamma_{\rm reg}$ consists of points where $c r^{1+t}\le\sup_{B_r(x_0)}u\le C r^{1+t}$ for all sufficiently small $r$, with positive point-dependent constants. The zero-density singular set is
\[
\Sigma=\left\{x_0\in\Gamma:\lim_{r\downarrow0}
\frac{|\Lambda\cap B_r(x_0)|}{|B_r|}=0\right\},
\qquad \Sigma_2=\{x_0\in\Sigma:\kappa(x_0)=2\}.
\]
At $x_0\in\Sigma_2$, $P_{x_0}$ denotes the unique quadratic extension blow-up and $p_{x_0}(x)=P_{x_0}(x,0)=x^TA_{x_0}x$ its trace, where $A_{x_0}$ is a nonzero symmetric positive semidefinite matrix. In addition, we denote
\[
S(p)=\{\xi\in\R^n:\xi\cdot\nabla p(x)=0\text{ for every }x\},
\qquad\Sigma_2^d=\{x_0\in\Sigma_2:\dim S(p_{x_0})=d\},
\]
for $0\le d\le n-1$, while for a quadratic trace, $S(p_{x_0})=\ker A_{x_0}$.

\subsection{Main results}

Below we list the four main results of the present article. The first theorem concerns uniform interior H\"older estimates. 
\begin{theorem}\label{hold:thm:main}
Assume \eqref{eq:system}--\eqref{eq:spaces}. For every $K\Subset D$ and every $0<\beta<2s-1$, there is a constant $C=C(n,s,\beta,M,K,D)$, independent of $\varepsilon$, such that
\begin{equation}\label{hold:eq:main}
\|u_\varepsilon\|_{C^{2-2s+\beta}(K)}+
\|v_\varepsilon\|_{C^\beta(K)}\le C.
\end{equation}
The exterior values of $v_\varepsilon$ may depend on $\varepsilon$, subject to the common bound in \eqref{eq:bounds}. 
\end{theorem}

The second result provides the compactness of the segregation.

\begin{theorem}\label{thm:compact}
Assume \eqref{eq:system}--\eqref{eq:spaces}, and suppose $v_\varepsilon=g$ almost everywhere on $D^c$ for a fixed bounded measurable function $g$, $0\le g\le M$. Every sequence $\varepsilon_j\downarrow0$ has a subsequence such that
\begin{align}
u_{\varepsilon_j}\longrightarrow u,\quad v_{\varepsilon_j}&\longrightarrow v
\quad\text{locally uniformly in }D,\label{eq:compact-u}\\
u_{\varepsilon_j}\longrightarrow u,\quad v_{\varepsilon_j}&\longrightarrow v
\quad\text{strongly in }L^p_{\rm loc}(D),\quad 1\le p<\infty,\label{eq:compact-lp}\\
\mu_{\varepsilon_j}:=R_{\varepsilon_j}\,dx&\rightharpoonup^*\mu
\quad\text{locally in }D.\label{eq:compact-mu}
\end{align}
If we extend $v$ by $g$ on $D^c$, then $(u,v)$ is a bounded segregated balance pair, $u\in H^1_{\rm loc}(D)$, and $v\in H^s_{\rm loc}(D)$. The component convergence is also weak in these local Sobolev spaces.
\end{theorem}

Our third result obtains the regularity and complete characterisation of the  free-boundary structure.

\begin{theorem}\label{thm:structure}
Every pair in Definition~\ref{ii:def:pair} satisfies 
\[
u\in C^{1,1-s}_{\rm loc}(D),\qquad v\in C^s_{\rm loc}(D),\qquad
\mu(B_r(x))\le C_Kr^{n-s}\quad(x\in K\Subset D)
\]
for sufficiently small $r$. Locally, $u$ and $v$ are the gap and pressure of a fractional obstacle problem of order $1-s$ with analytic obstacle. Its free boundary has the disjoint decomposition
\[
\Gamma=\Gamma_{\rm reg}\mathbin{\dot\cup}\Sigma_2,
\qquad \kappa=2-s\text{ on }\Gamma_{\rm reg},\qquad \kappa=2\text{ on }\Sigma_2.
\]
The regular set is relatively open in $\Gamma$ and locally a $C^{1,\alpha_*}$ hypersurface. The singular set is relatively closed and consists exactly of the zero-contact-density points. Each such point has a unique nonzero quadratic gap blow-up $p_{x_0}(x)=x^TA_{x_0}x$, with $A_{x_0}$ symmetric positive semidefinite. For $0\le d\le n-1$, $\Sigma_2^d$ is contained in a countable union of $d$-dimensional $C^1$ submanifolds. Moreover,
\[
\mu(\Gamma)=0,\qquad \mu=\rho\,dx,\qquad \rho\in L^1_{\rm loc}(D).
\]
\end{theorem}

Finally our last result concerns uniqueness of the segregation under boundary hypotheses.

\begin{theorem}\label{thm:main-uniqueness}
Let $D\subset\R^n$ be bounded and $C^2$, and fix $H\in C^2(\overline D)$ and $G\in C_c^\infty(\R^n)$ with the necessary trace compatibility $HG=0$ on $\partial D$. There is at most one bounded segregated balance pair satisfying
\[
u-H\in H_0^1(D),\qquad v-G\in X_s(D),\qquad \Gamma\Subset D.
\]
More generally, $\Gamma\Subset D$ can be replaced by finite reaction mass in some boundary collar. 
\end{theorem}

\textbf{Notations:}
\begin{itemize}
\item $\delta_hf(x)=f(x+h)-f(x)$ is the translation increment .
\item $A\Subset D$ means that $\overline A$ is compact and contained in $D$. 
\item For sets $A,B$, $\dist(A,B)=\inf\{|x-z|:x\in A,z\in B\}$. 
\item  $B_r(x_0)=\{x\in\R^n:|x-x_0|<r\},\ \ B_r=B_r(0), \ \ \omega_n=|B_1|,\ \ \mathbb S^{n-1}=\partial B_1.
$
\item $|x|$ is the Euclidean norm, $|A|$ is Lebesgue measure, and $\mathcal H^d$ denotes $d$-dimensional Hausdorff measure. In particular, $d\mathcal H^{n-1}$ denotes hypersurface measure. 
\item The indicator of $A$ is $\mathbf1_A$. 
\item For a real-valued function $f$,
$f_+=\max\{f,0\}, \ \ f^-=\max\{-f,0\},\ \ f=f_+-f^-.$
\item For a multi-index $\ell\in\mathbb N_0^n$, $|\ell|=\sum_i\ell_i$ and $D^\ell=\partial_{x_1}^{\ell_1}\cdots\partial_{x_n}^{\ell_n}$. 
\item The Schwartz space $\mathcal S(\R^n)$ consists of smooth rapidly decreasing functions, and $\mathcal S'(\R^n)$ is its dual.
For $N=n+3$, the Schwartz seminorm used in the Appendix  is
$\mathcal P_N(\phi)=\max_{|\ell|\le2}\sup_x(1+|x|)^N|D^\ell\phi(x)|$.
\item $d_D(x)=\dist(x,\partial D)$. 
\item Sign conventions are $\operatorname{Sign}(r)=\{\operatorname{sgn}(r)\}\quad(r\ne0), \ \  \operatorname{Sign}(0)=[-1,1],\ \ \operatorname{sgn}(0)=0.$
\item $\dot\cup$ denotes disjoint union.

\item Although we use the same letter for a universal constant, its precise value can vary from line to line. 

\end{itemize}

\section{Existence and local energy estimates}\label{sec:existence}
The fixed-parameter problem is solved by a frozen-coefficient Schauder argument (see \cite[Theorem 4.1]{CPQ} for the long range segregation model) and the local energy estimates are uniform in $\varepsilon$. The next lemma treats the interior regularity for a fixed parameter model while Theorem~\ref{thm:existence} treats the existence.

\begin{lemma}\label{lem:fixed-regularity}
Assume~\eqref{eq:system}--\eqref{eq:spaces} for a fixed $\varepsilon>0$ then both components are locally Lipschitz. More precisely, if $B_{4r}(x_0)\Subset D$, then
\begin{align}
\|\nabla u_\varepsilon\|_{L^\infty(B_r(x_0))}
&\le C\bigl(r^{-1}M+r\|R_\varepsilon\|_{L^\infty(B_{4r}(x_0))}\bigr),\notag\\
\|\nabla v_\varepsilon\|_{L^\infty(B_r(x_0))}
&\le C\bigl(r^{-1}M+r^{2s-1}\|R_\varepsilon\|_{L^\infty(B_{4r}(x_0))}\bigr)
\label{eq:fixed-lipschitz}
\end{align}
where constants depend only on $n,s$.
\end{lemma}
\begin{proof}
The local Poisson gradient estimate gives the first bound by a standard argument. More precisely, it follows by subtracting the Newtonian potential of a cutoff of $R_\varepsilon$, estimating its gradient by the integral of $|x-z|^{1-n}$, and applying the interior gradient estimate to the harmonic remainder. In dimension two the Newtonian kernel is normalized at scale $r$; the same gradient bound holds.

Choose $\zeta\in C_c^\infty(B_{4r}(x_0))$ with $0\le\zeta\le1$ and $\zeta=1$ on $B_{3r}(x_0)$. Set
\[
P=I_{2s}(\zeta R_\varepsilon),\qquad h=v_\varepsilon+P.
\]
Lemma~\ref{lem:riesz} gives $\Ls h=0$ in $B_{3r}(x_0)$. Since $n>2s$,
\[
\|P\|_{L^\infty(\R^n)}\le Cr^{2s}\|R_\varepsilon\|_\infty,
\qquad
\|\nabla P\|_{L^\infty(B_{2r}(x_0))}
\le C\|R_\varepsilon\|_\infty\int_0^{6r}\rho^{2s-2}\,d\rho
\le Cr^{2s-1}\|R_\varepsilon\|_\infty.
\]
The gradient exists and is continuous because the differentiated kernel is locally integrable when $2s>1$; truncation of the kernel and continuity of its translations in $L^1$ justify differentiation and continuity.

The ball Poisson representation for bounded fractional-harmonic functions \cite{Bucur} gives
\[
\|\nabla h\|_{L^\infty(B_r(x_0))}\le Cr^{-1}\|h\|_{L^\infty(\R^n)}.
\]
On $B_{2r}$ the Poisson kernel takes the form
\[
P_{2r}(x,z)=c\,
\frac{((2r)^2-|x|^2)^s}{(|z|^2-(2r)^2)^s|x-z|^n},\qquad |z|>2r,
\]
after translation of $x_0$ to zero, where $c>0$ makes its exterior integral equal to one. For $|x|\le r$, differentiation gives $|\nabla_xP_{2r}(x,z)|\le Cr^{-1}P_{2r}(x,z)$, which proves the asserted estimate. Combining it with the bounds for $P$ gives the second inequality in~\eqref{eq:fixed-lipschitz}. Finally, $\|R_\varepsilon\|_\infty\le M^2/\varepsilon<\infty$.
\end{proof}

\begin{theorem}\label{thm:existence}
Let $D\subset\R^n$ be a bounded Lipschitz domain, $n\ge2$, $1/2<s<1$, and $\varepsilon>0$. Suppose
\[
h\in H^1(D),\qquad g\in H^s(\R^n),\qquad
0\le h\le M\text{ in }D,\quad 0\le g\le M\text{ on }\R^n.
\]
There exists a weak solution of~\eqref{eq:system} satisfying
\begin{equation}\label{eq:existence-class}
u_\varepsilon-h\in H_0^1(D),\qquad
v_\varepsilon-g\in X_s(D),
\end{equation}
and the bounds~\eqref{eq:bounds}. In particular $u_\varepsilon\in H^1(D)$ and $v_\varepsilon\in H^s(\R^n)$, and both admit continuous representatives in $D$. 
\end{theorem}
\begin{proof}
Choose $R>0$ with $D\subset B_R$. The ordinary Poincar\'e inequality gives a constant $\lambda_1>0$ with
\[
\|\nabla w\|_2^2\ge\lambda_1\|w\|_{L^2(D)}^2,
\qquad w\in H_0^1(D).
\]
For $w\in X_s(D)$, the separated part of the fractional energy gives
\begin{align*}
\E(w)
&\ge c_{n,s}\int_D|w(x)|^2
\int_{|z|>2R}|x-z|^{-n-2s}\,dz\,dx\\
&\ge c_{n,s}(2/3)^{n+2s}\frac{|\mathbb S^{n-1}|}{2s}(2R)^{-2s}
\|w\|_{L^2(D)}^2
=: \lambda_s\|w\|_{L^2(D)}^2.
\end{align*}
The second inequality follows from $|x-z|\le3|z|/2$ for $|x|<R$, $|z|>2R$. Thus $\E^{1/2}$ is a norm equivalent to the $H^s$ norm on $X_s(D)$.

Let now
\[
\mathcal K=\{(p,q)\in L^2(D)^2:0\le p,q\le M\text{ a.e.}\}.
\]
This is a nonempty, closed, bounded, convex subset of $L^2(D)^2$. Given $(p,q)\in\mathcal K$, define $(U,V)$ by
\begin{align}
\int_D\nabla U\cdot\nabla\phi+\varepsilon^{-1}\int_DqU\phi&=0,
&&\phi\in H_0^1(D),\label{eq:frozen-local}\\
\E(V,\psi)+\varepsilon^{-1}\int_DpV\psi&=0,
&&\psi\in X_s(D),\label{eq:frozen-fractional}
\end{align}
with $U-h\in H_0^1(D)$, $V-g\in X_s(D)$. The two bilinear forms are continuous and coercive, since $p,q\ge0$. The Lax--Milgram theorem, applied to $U-h$ and $V-g$, yields unique solutions of the two linear problems.

For $W=U-h$, the weak equation is
\[
\int\nabla W\cdot\nabla\phi+\varepsilon^{-1}\int qW\phi
=-\int\nabla h\cdot\nabla\phi-\varepsilon^{-1}\int qh\phi.
\]
Taking $\phi=W$ and using Poincar\'e gives
\begin{equation}\label{eq:frozen-energy-u}
\|\nabla W\|_2
\le\|\nabla h\|_2+\frac{M}{\varepsilon\sqrt{\lambda_1}}\|h\|_{L^2(D)}.
\end{equation}
For the fractional problem, $Z=V-g$ satisfies
\[
\E(Z,\psi)+\varepsilon^{-1}\int_DpZ\psi
=-\E(g,\psi)-\varepsilon^{-1}\int_Dpg\psi.
\]
Testing with $\psi=Z$, omitting the nonnegative zeroth-order term, and applying Cauchy--Schwarz yield
\begin{align*}
\E(Z)&\le\E(g)^{1/2}\E(Z)^{1/2}
+\frac M\varepsilon\|g\|_{L^2(D)}\|Z\|_{L^2(D)}\\
&\le\left(\E(g)^{1/2}+\frac M{\varepsilon\sqrt{\lambda_s}}\|g\|_{L^2(D)}\right)\E(Z)^{1/2}.
\end{align*}
If $\E(Z)=0$, the estimate below is trivial. Otherwise, division by the square root of the energy yields
\begin{equation}\label{eq:frozen-energy-v}
\E(Z)^{1/2}
\le\E(g)^{1/2}+\frac{M}{\varepsilon\sqrt{\lambda_s}}\|g\|_{L^2(D)}.
\end{equation}
These bounds are uniform over $(p,q)\in\mathcal K$ for fixed $\varepsilon$.

Now $U^-:=\max\{-U,0\}$ and $(U-M)_+$ belong to $H_0^1(D)$ because the trace of $h$ is in $[0,M]$. Testing~\eqref{eq:frozen-local} gives respectively
\[
0=-\|\nabla U^-\|_2^2-\varepsilon^{-1}\int q(U^-)^2,
\qquad
0=\|\nabla(U-M)_+\|_2^2+\varepsilon^{-1}\int qU(U-M)_+.
\]
All terms in the second equality are nonnegative. Therefore $0\le U\le M$.

The functions $V^-$ and $(V-M)_+$ belong to $X_s(D)$. The elementary inequalities
\begin{align*}
(A-B)(A^--B^-)&\le-|A^--B^-|^2,\\
(A-B)((A-M)_+-(B-M)_+)&\ge|(A-M)_+-(B-M)_+|^2
\end{align*}
give, after integration against the kernel,
\[
\E(V,V^-)\le-\E(V^-),\qquad
\E(V,(V-M)_+)\ge\E((V-M)_+).
\]
Equation~\eqref{eq:frozen-fractional} and the signs of the potential terms imply $V^-=0$ and $(V-M)_+=0$. Thus $0\le V\le M$ on $\R^n$. Define $T_\varepsilon(p,q)=(U,V|_D)$; then $T_\varepsilon(\mathcal K)\subset\mathcal K$.

To prove continuity we set $(U,V)=T_\varepsilon(p,q)$ and $(U',V')=T_\varepsilon(p',q')$, with the exterior extension satisfied. The differences $dU=U-U'$ and $dV=V-V'$ have zero boundary and exterior data. Subtracting the frozen equations and testing by these differences gives
\begin{align*}
\|\nabla dU\|_2^2+\varepsilon^{-1}\int q(dU)^2
&=-\varepsilon^{-1}\int(q-q')U'dU\\
&\le\frac M\varepsilon\|q-q'\|_2\|dU\|_2,\\
\E(dV)+\varepsilon^{-1}\int p(dV)^2
&=-\varepsilon^{-1}\int(p-p')V'dV\\
&\le\frac M\varepsilon\|p-p'\|_2\|dV\|_2.
\end{align*}
Consequently
\begin{equation}\label{eq:frozen-continuity}
\|dU\|_2\le\frac{M}{\varepsilon\lambda_1}\|q-q'\|_2,
\qquad
\|dV\|_2\le\frac{M}{\varepsilon\lambda_s}\|p-p'\|_2.
\end{equation}
These inequalities follow by applying the coercivity bounds to the left-hand sides and dividing by the corresponding $L^2$ norms when they are nonzero. Thus $T_\varepsilon$ is Lipschitz continuous in $L^2(D)^2$ for each fixed $\varepsilon$.

To apply the fixed point theory first note that equations~\eqref{eq:frozen-energy-u}--\eqref{eq:frozen-energy-v} bound $U-h$ in $H_0^1(D)$ and $V-g$ in $X_s(D)$. Rellich compactness for $H^1(D)$ and fractional compactness for $H^s(D)$ on bounded Lipschitz domains \cite{DPV} imply that $T_\varepsilon(\mathcal K)$ is relatively compact in $L^2(D)^2$. Closedness of $\mathcal K$ follows because every $L^2$-convergent sequence admits an almost-everywhere convergent subsequence whose limit belongs to $[0,M]^2$. Convexity follows from the pointwise order inequalities. Schauder's fixed-point theorem therefore gives a fixed point $(u_\varepsilon,v_\varepsilon|_D)$. At the fixed point, $q=v_\varepsilon$ and $p=u_\varepsilon$, so~\eqref{eq:frozen-local}--\eqref{eq:frozen-fractional} give the weak equations~\eqref{eq:system}. The bounds and boundary conditions follow from our consideration above while Lemma~\ref{lem:fixed-regularity} gives the interior continuity of both components.
\end{proof}

The fractional energy is normalized as in \eqref{eq:notation-energy}. Next we compute the local energy identities.
\begin{lemma}\label{lem:energy}
Assume \eqref{eq:system}--\eqref{eq:spaces}. For $\eta\in C_c^\infty(D)$,
\begin{align}
\int|\nabla(\eta u_\varepsilon)|^2+\int R_\varepsilon u_\varepsilon\eta^2
&=\int u_\varepsilon^2|\nabla\eta|^2,\label{eq:energyu}\\
\E(\eta v_\varepsilon)+\int R_\varepsilon v_\varepsilon\eta^2
&=\frac{c_{n,s}}2\iint
\frac{v_\varepsilon(x)v_\varepsilon(z)(\eta(x)-\eta(z))^2}{|x-z|^{n+2s}}\,dx\,dz
\le M^2\E(\eta).\label{eq:energyv}
\end{align}
These identities imply uniform $H^1$ and $H^s$ bounds on compact subsets of $D$.
\end{lemma}
\begin{proof}

We drop $\varepsilon$, $u=u_\varepsilon$, $R=R_\varepsilon$ and test $\Delta u=R$ by $\eta^2u$ to obtain
\[
\int R\eta^2u=-\int\nabla u\cdot\nabla(\eta^2u)
=-\int\eta^2|\nabla u|^2-2\int\eta u\nabla\eta\cdot\nabla u.
\]
Since
\[
|\nabla(\eta u)|^2
=\eta^2|\nabla u|^2+2\eta u\nabla\eta\cdot\nabla u+u^2|\nabla\eta|^2,
\]
identity~\eqref{eq:energyu} follows. In particular,
\begin{equation}\label{eq:energyu-bound}
\|\nabla(\eta u)\|_2^2
\le M^2\|\nabla\eta\|_2^2.
\end{equation}

Write $v=v_\varepsilon$. Testing $\Ls v=-R$ gives
$\E(v,\eta^2v)=-\int R\eta^2v$. For real numbers $A,B,p,q$,
\begin{align*}
(A-B)(p^2A-q^2B)
&=p^2A^2+q^2B^2-(p^2+q^2)AB\\
&=(pA-qB)^2-AB(p-q)^2.
\end{align*}
Substitution of $A=v(x)$, $B=v(z)$, $p=\eta(x)$, $q=\eta(z)$ yields
\begin{align*}
-\int R\eta^2v
&=\E(v,\eta^2v)\\
&=\E(\eta v)-\frac{c_{n,s}}2\iint
\frac{v(x)v(z)(\eta(x)-\eta(z))^2}{|x-z|^{n+2s}}\,dx\,dz.
\end{align*}
Since $0\le v(x)v(z)\le M^2$, this proves~\eqref{eq:energyv} and
\begin{equation}\label{eq:energyv-bound}
\E(\eta v)\le M^2\E(\eta).
\end{equation}

Choose bounded open sets $\supp\eta\Subset O_1\Subset O_2\Subset D$, and put $d=\dist(\overline{O_1},O_2^c)>0$. Multiplication by a smooth compactly supported function and extension by zero give $\eta u,\eta^2u\in H^1(\R^n)$. The corresponding fractional assertion follows directly from the assumed local energy, before either identity is used. Indeed, for $x,z\in O_2$,
\[
|\eta(x)v(x)-\eta(z)v(z)|^2
\le2\|\eta\|_\infty^2|v(x)-v(z)|^2
+2M^2|\eta(x)-\eta(z)|^2.
\]
Both terms have finite integral against $|x-z|^{-n-2s}\,dx\,dz$: the first by $v\in H^s(O_2)$, and the second by smoothness of $\eta$ and $s<1$. The part outside $O_2\times O_2$ has one point in $\supp\eta$ and is bounded by $C_{n,s}M^2d^{-2s}\|\eta\|_2^2$, hence $\eta v\in H^s(\R^n)$. Replacing $\eta$ by $\eta^2$ proves $\eta^2v\in H^s(\R^n)$ as well.

Extend the test functions by zero and convolve with a smooth approximate identity of radius $\delta\downarrow0$. For sufficiently small $\delta$, the resulting test functions are in $C_c^\infty(O_1)$ and converge to $\eta^2u$ in $H^1(\R^n)$ and to $\eta^2v$ in $H^s(\R^n)$, respectively. The reaction integrals converge because $R\le M^2/\varepsilon$ for fixed $\varepsilon$ and $O_1$ is bounded. The local gradient pairing is continuous in $H^1$.

For the fractional pairing, let $\zeta$ be the difference between an approximating test and $\eta^2v$. Its support lies in $\overline{O_1}$, and Cauchy--Schwarz on $O_2\times O_2$, followed by direct estimation on the separated part, gives
\begin{align*}
|\E(v,\zeta)|
&\le C_{n,s}\|v\|_{H^s(O_2)}\|\zeta\|_{H^s(O_2)}
+2c_{n,s}M\int_{O_1}|\zeta(x)|
\int_{|x-z|\ge d}|x-z|^{-n-2s}\,dz\,dx\\
&\le C_{n,s}\|v\|_{H^s(O_2)}\|\zeta\|_{H^s(O_2)}
+\frac{2c_{n,s}M|\mathbb S^{n-1}|}{2s}d^{-2s}\|\zeta\|_1
\longrightarrow0.
\end{align*}
Thus both weak equations admit the stated test functions. Integrate the algebraic identity above first over $|x-z|>\delta$. The energy of $\eta v$ is already finite by the preceding argument, and the cutoff term is dominated by the integrable function defining $M^2\E(\eta)$. Passage to the limit proves the identity.

If $\eta=1$ on $O'\Subset O_1$, equations~\eqref{eq:energyu-bound}--\eqref{eq:energyv-bound}, together with $\|\eta u\|_2,\|\eta v\|_2\le M\|\eta\|_2$, give
\[
\|u_\varepsilon\|_{H^1(O')}+\|v_\varepsilon\|_{H^s(O')}\le C_{M,\eta,n,s}.
\]
\end{proof}

\section{Uniform estimates and segregated limits}\label{sec:coupled-holder}

The present section is mainly devoted to the proofs of  Theorem~\ref{hold:thm:main} and Theorem~\ref{thm:compact}. The approach uses a blow-up and Liouville-type strategy for uniform competition estimates; see \cite{TVZsmall} for systems with a common fractional diffusion order. 
\subsection{Coupled Liouville theorem and the uniform estimate}
Fix
\begin{equation}\label{hold:eq:exponents}
a=2-2s=2t,\qquad 0<\beta<2s-1,\qquad \gamma=a+\beta<1.
\end{equation}

The proof of Theorem~\ref{hold:thm:main} uses simultaneous normalization of the $C^\gamma$ and $C^\beta$ seminorms. The global seminorm bound $[f]_{C^q(\R^n)}<\infty$ implies
\[
|f(x)|\le |f(0)|+[f]_{C^q}|x|^q,
\qquad \|\delta_hf\|_\infty\le[f]_{C^q}|h|^q.
\]
The increment identity in Lemma~\ref{hold:lem:increments} implies a Liouville theorem, which excludes nonconstant normalized limits. First, notice that Lemma~\ref{lem:fourier-localization} justifies the Fourier identities below for these polynomially growing functions.
For fractional-harmonic Liouville type theorems, we refer the reader to \cite{CDL}.
\begin{lemma}\label{hold:lem:linear}
Let $0<\theta<1$, $\lambda\ge0$, and $0\le q<\min\{1,2\theta\}$. If
\[
|f(x)|\le C(1+|x|^q),\qquad
(-\Delta)^\theta f+\lambda f=0\quad\text{in }\mathcal D'(\R^n),
\]
then $f$ is constant and $\lambda f=0$. The same conclusion holds for $-\Delta f+\lambda f=0$ under the growth assumption with $q<1$.
\end{lemma}
\begin{proof}
The growth assumption makes $f$ a tempered distribution. By Lemma~\ref{lem:fourier-localization},
\[
(|\xi|^{2\theta}+\lambda)\widehat f=0
\quad\text{in }\mathcal D'(\R^n\setminus\{0\}).
\]
If $\omega\in C_c^\infty(\R^n\setminus\{0\})$, the function
$\omega/(|\xi|^{2\theta}+\lambda)$ is a smooth test function on the same set. Testing against it gives $\langle\widehat f,\omega\rangle=0$, hence $\operatorname{supp}\widehat f\subset\{0\}$. The structure theorem for distributions supported at one point expresses $\widehat f$ as a finite sum of derivatives of the Dirac mass, therefore its inverse Fourier transform is a polynomial. On the other hand,  a nonconstant polynomial has growth at least linear along some ray, contrary to $q<1$. Therefore $f$ is constant. Equation~\eqref{eq:zero-integral} shows that the fractional Laplacian of a constant vanishes, and substitution gives $\lambda f=0$.

For the local equation, the same argument uses the smooth multiplier $|\xi|^2+\lambda$ and requires no fractional tail estimate. 
\end{proof}

\begin{lemma}\label{hold:lem:increments}
Suppose $U,V$ are continuous on $\R^n$ and
\begin{equation}\label{hold:eq:global-holder}
[U]_{C^\gamma(\R^n)}+[V]_{C^\beta(\R^n)}<\infty,
\qquad \Delta U=-\Ls V\quad\text{in }\mathcal D'(\R^n).
\end{equation}
Then, for every $h\in\R^n$,
\begin{equation}\label{hold:eq:increment}
\Lt\delta_hU=\delta_hV\quad\text{on }\R^n.
\end{equation}
The integral on the left is absolutely convergent and continuous.
\end{lemma}
\begin{proof}
Set $z=\delta_hU$ and $w=\delta_hV$. Then
\[
\|z\|_\infty\le[U]_{C^\gamma}|h|^\gamma,
\quad [z]_{C^\gamma}\le2[U]_{C^\gamma},
\quad \|w\|_\infty\le[V]_{C^\beta}|h|^\beta.
\]
Since $\gamma>a=2t$, the function
\[
p(x)=c_{n,t}\int\frac{z(x)-z(x+y)}{|y|^{n+a}}\,dy
\]
is well defined and
\[
\|p\|_\infty\le c_{n,t}|\mathbb S^{n-1}|
\left(\frac{[z]_{C^\gamma}}{\gamma-a}+\frac{2\|z\|_\infty}{a}\right).
\]
The same integrable majorant, independent of $x$, proves continuity by dominated convergence. Fubini's theorem, justified by this diagonal bound and the integrable tails of compact tests, gives
$\int p\phi=\int z\Lt\phi$.

Translation of the balance equation gives $-\Delta z=\Ls w$. Lemma~\ref{lem:fourier-localization} implies, away from $\xi=0$,
\[
|\xi|^2\widehat z=|\xi|^{2s}\widehat w,
\qquad |\xi|^a\widehat z=\widehat w=\widehat p.
\]
Thus $\widehat{p-w}$ is supported at the origin. Since $p-w$ is bounded, the point-support argument in Lemma~\ref{hold:lem:linear} yields $p-w=c_h$ for a constant $c_h$.

Choose $\varphi\in C_c^\infty$ with $\int\varphi=1$ and set $\varphi_R(x)=R^{-n}\varphi(x/R)$. Self-adjointness and scaling give
\[
|\langle p,\varphi_R\rangle|
\le\|z\|_\infty\|\Lt\varphi_R\|_1
=R^{-a}\|z\|_\infty\|\Lt\varphi\|_1\longrightarrow0.
\]
Changing variables in the translation term gives
\[
\langle w,\varphi_R\rangle
=\int(V(x)-V(0))\bigl(\varphi_R(x-h)-\varphi_R(x)\bigr)\,dx.
\]
For $R\ge\max\{1,|h|\}$, the integrand is supported in $B_{CR}$, its first factor is at most $C[V]_{C^\beta}R^\beta$, and its second factor is at most $C|h|R^{-n-1}$. Consequently
\[
|\langle w,\varphi_R\rangle|
\le C[V]_{C^\beta}|h|R^{\beta-1}\longrightarrow0.
\]
Since $\langle p-w,\varphi_R\rangle=c_h$, one obtains $c_h=0$. This proves~\eqref{hold:eq:increment} both pointwise and distributionally.
\end{proof}

Next we prove our Louiville type result for entire segregated pairs.

\begin{theorem}\label{hold:thm:liouville}
Let $U,V\ge0$ on $\R^n$ satisfy~\eqref{hold:eq:global-holder}. Assume either
\begin{equation}\label{hold:eq:entire-finite}
\Delta U=\kappa UV=-\Ls V,
\qquad \kappa\in[0,\infty),
\end{equation}
or
\begin{equation}\label{hold:eq:entire-segregated}
\Delta U=\mu=-\Ls V,\qquad \mu\ge0,\qquad UV=0,
\end{equation}
where $\mu$ is locally finite. Then $U,V$ are constant with their product being zero if $\kappa>0$ or if~\eqref{hold:eq:entire-segregated} holds.
\end{theorem}
\begin{proof}
If $\kappa=0$, Lemma~\ref{hold:lem:linear} applies separately to the two equations. Assume $\kappa>0$ or~\eqref{hold:eq:entire-segregated}, and denote the reaction measure in either case by $\mu$. We proceed in several steps: 

Choose $\zeta\in C_c^\infty(B_2)$ with $0\le\zeta\le1$ and $\zeta=1$ on $B_1$, and put $\zeta_{R,x}(y)=\zeta((y-x)/R)$. Since $\int\Delta\zeta_{R,x}=0$,
\begin{align}
\mu(B_R(x))
&\le\int\zeta_{R,x}\,d\mu
=\int(U(y)-U(x))\Delta\zeta_{R,x}(y)\,dy\notag\\
&\le C[U]_{C^\gamma}R^{n-2+\gamma}.
\label{hold:eq:entire-mass}
\end{align}
The constant is independent of $x$ and $R$.

Fix now $h\ne0$. Suppose
$m=\sup_{\R^n}(U(x+h)-U(x))>0$,
and choose $x_j$ with $U(x_j+h)-U(x_j)\to m$. Define
\[
U^j(x)=U(x_j+x),\quad V^j(x)=V(x_j+x),
\quad A_j=U(x_j),\quad B_j=V(x_j).
\]
The centered translates satisfy
\[
|U^j(x)-A_j|\le[U]_{C^\gamma}|x|^\gamma,
\qquad |V^j(x)-B_j|\le[V]_{C^\beta}|x|^\beta,
\]
with the same global seminorm bounds as $U,V$. A diagonal Arzel\`a--Ascoli extraction gives locally uniform limits of both centered sequences. After a further extraction, $A_j$ and $B_j$ have limits in $[0,\infty]$.

Assume first that $A_j\to\infty$. For every fixed $R$, $U^j\ge A_j/2$ on $B_{R+1}$ for large $j$. In the finite-$\kappa$ case,~\eqref{hold:eq:entire-mass} gives
\[
\int_{B_{R+1}}V^j
\le\frac{2\mu(B_{R+1}(x_j))}{\kappa A_j}
\longrightarrow0.
\]
This implies $\sup_{B_R}V^j\to0$. Indeed, if $V^j(y_j)\ge\delta>0$ at $y_j\in B_R$, the common $C^\beta$ seminorm gives $V^j\ge\delta/2$ on a ball of radius
$\min\{1,(\delta/(2[V]_{C^\beta}))^{1/\beta}\}$,
with the zero-seminorm case interpreted separately. Its integral has a positive lower bound, a contradiction. In the segregated case $V^j=0$ on $B_{R+1}$ once $U^j>0$, so the same uniform conclusion holds. 

In particular $B_j\to0$ and
$|V^j(x)|\le o(1)+[V]_{C^\beta}|x|^\beta$.
For $\phi\in C_c^\infty$, the tail estimate of Lemma~\ref{lem:test-tail} and $\beta<2s$ justify
$\int V^j\Ls\phi\to0$.
The balance law therefore implies that the centered limit $U^0$ satisfies $\Delta U^0=0$ on $\R^n$. Its global $C^\gamma$ bound and $U^0(0)=0$ give $U^0=0$ by Lemma~\ref{hold:lem:linear}. However,
$U^0(h)=\lim_j(U^j(h)-A_j)=m$, a contradiction.

If $B_j\to\infty$, then $V^j\ge B_j/2$ on every fixed ball. In the finite-$\kappa$ case,
\[
\int_{B_{R+1}}U^j\le
\frac{2\mu(B_{R+1}(x_j))}{\kappa B_j}\longrightarrow0.
\]
The preceding mass-to-supremum argument, with exponent $\gamma$, gives $U^j\to0$ locally uniformly. Segregation gives the same conclusion in the other case. Thus $U^j(h)-U^j(0)\to0$, again a contradiction.

Consequently $A_j\to A<\infty$ and $B_j\to B<\infty$ along a subsequence. The uncentered translates converge locally uniformly to nonnegative functions $U_*,V_*$ with the original global seminorm bounds. Their tails satisfy
$|V^j(x)|\le C(1+|x|^\beta)$.
Hence the fractional equation passes to the limit. For finite $\kappa$, the reaction products converge locally uniformly. In the segregated case,~\eqref{hold:eq:entire-mass} gives local weak compactness of the translated measures, and local uniform convergence gives $U_*V_*=0$. The limiting pair therefore satisfies the same alternative as the original pair.

Now set $z=\delta_hU_*$. Since $\delta_hU^j\le m$ everywhere and $\delta_hU^j(0)\to m$,
\[
z(0)=m=\max_{\R^n}z,
\qquad \Lt z=\delta_hV_*.
\]
The second equality follows from Lemma~\ref{hold:lem:increments}. Its integral is absolutely convergent, and the global maximum gives $\Lt z(0)\ge0$.

For finite $\kappa>0$, the locally $C^\beta$ product $U_*V_*$ and the Poisson equation imply $U_*\in C^{2,\beta}_{\rm loc}$. If $U_*(0)=0$, the strong maximum principle for $-\Delta+\kappa V_*$, applied on balls and then by connectedness, gives $U_*\equiv0$, contrary to $z(0)>0$. Hence $U_*(0)>0$. At the maximum of the $C^2$ function $z$,
\begin{align}
0\ge\Delta z(0)
&=\kappa\bigl(U_*(h)V_*(h)-U_*(0)V_*(0)\bigr)\notag\\
&=\kappa\bigl(V_*(h)m+U_*(0)(V_*(h)-V_*(0))\bigr)\notag\\
&=\kappa\bigl(V_*(h)m+U_*(0)\Lt z(0)\bigr)\ge0.
\label{hold:eq:max-identity}
\end{align}
Both summands are nonnegative, and the coefficient of $\Lt z(0)$ is positive. Thus $\Lt z(0)=0$.

For the segregated alternative, $U_*(h)=U_*(0)+m>0$, so $V_*(h)=0$. Finally, the increment identity gives directly
\[
0\le\Lt z(0)=V_*(h)-V_*(0)=-V_*(0)\le0.
\]
Thus $\Lt z(0)=0$ in both alternatives.

We conclude the proof by proving that both $U$ and $V$ are constant as follows. Strict positivity of the kernel gives
\[
0=c_{n,t}\int_{\R^n}\frac{m-z(y)}{|y|^{n+a}}\,dy,
\qquad m-z(y)\ge0
\]
and continuity implies $z\equiv m$. For every positive integer $k$.
\[
U_*(kh)-U_*(0)=\sum_{j=0}^{k-1}\delta_hU_*(jh)=km,
\qquad km\le[U_*]_{C^\gamma}k^\gamma|h|^\gamma
\]
while division by $k$ and $\gamma<1$ contradict $m>0$. Therefore $\delta_hU\le0$ for every $h$. Replacing $h$ by $-h$ gives the reverse inequality, so every translation increment vanishes. Thus $U$ is constant. The balance law and Lemma~\ref{hold:lem:linear} imply constancy of $V$. Finally, $\kappa UV=0$ in the finite case, while segregation supplies the product assertion in the other case.
\end{proof}

Next we proceed to the proof of our first main result.

\begin{proof}[Proof of Theorem~\ref{hold:thm:main}]
Fix $K\Subset D$ and $\eta\in C_c^\infty(D)$ with $0\le\eta\le1$ and $\eta=1$ near $K$. Extend $\eta u_\varepsilon$ by zero outside $D$. The case $M=0$ is immediate, so assume $M>0$. We proceed the proof in several steps.

If the assertion fails, there is a sequence of admissible solutions such that
\begin{equation}\label{hold:eq:L}
L_j=\max\{[\eta u_{\varepsilon_j}]_{C^\gamma(\R^n)},
[\eta v_{\varepsilon_j}]_{C^\beta(\R^n)}\}\longrightarrow\infty.
\end{equation}
These seminorms are finite by Lemma~\ref{lem:fixed-regularity}. Choose a component $f_j$, its exponent $q_j\in\{\gamma,\beta\}$, and distinct points $x_j,y_j$ such that
\begin{equation}\label{hold:eq:selected}
|\eta(x_j)f_j(x_j)-\eta(y_j)f_j(y_j)|
\ge\tfrac12L_jr_j^{q_j},\qquad r_j=|x_j-y_j|.
\end{equation}
After extraction, the selected component and exponent are fixed. Since the products take values in $[0,M]$, $L_jr_j^{q_j}\le2M$, so $r_j\to0$. Interchange $x_j,y_j$ if necessary so that
$\eta_j:=\eta(x_j)\ge\eta(y_j)$.
Then $\eta_j>0$ and $x_j\in\operatorname{supp}\eta\Subset D$. In particular, $y_j\in D$ for large $j$.

Writing $C_\eta=\|\nabla\eta\|_\infty$, one has
\[
\tfrac12L_jr_j^{q_j}
\le\eta_j|f_j(x_j)-f_j(y_j)|
+|\eta_j-\eta(y_j)|f_j(y_j)
\le M\eta_j+MC_\eta r_j.
\]
Since $r_j^{1-q_j}/L_j\to0$, this implies
\begin{equation}\label{hold:eq:cutoff-scale}
\eta_j\ge\frac{L_jr_j^{q_j}}{4M},\qquad
\frac{r_j}{\eta_j}\le\frac{4M}{L_j}r_j^{1-q_j}\longrightarrow0.
\end{equation}

Let now $D_j=(D-x_j)/r_j$ and define
\begin{equation}\label{hold:eq:rescaling}
U_j(x)=\frac{\eta_j u_{\varepsilon_j}(x_j+r_jx)}{L_jr_j^\gamma}
\quad(x\in D_j),\qquad
V_j(x)=\frac{\eta_j v_{\varepsilon_j}(x_j+r_jx)}{L_jr_j^\beta}
\quad(x\in\R^n).
\end{equation}
Every fixed ball is contained in $D_j$ for large $j$. Direct scaling yields
\[
\Delta U_j=\frac{L_jr_j^{2+\beta}}{\varepsilon_j\eta_j}U_jV_j,
\qquad
-\Ls V_j=\frac{L_jr_j^{2s+\gamma}}{\varepsilon_j\eta_j}U_jV_j.
\]
The identity $2s+\gamma=2+\beta$ gives
\begin{equation}\label{hold:eq:rescaled-system}
\Delta U_j=\kappa_jU_jV_j=-\Ls V_j,
\qquad \kappa_j=\frac{L_jr_j^{2+\beta}}{\varepsilon_j\eta_j}.
\end{equation}

Define on $\R^n$
\[
\widetilde U_j(x)=\frac{(\eta u_{\varepsilon_j})(x_j+r_jx)}{L_jr_j^\gamma},
\qquad
\widetilde V_j(x)=\frac{(\eta v_{\varepsilon_j})(x_j+r_jx)}{L_jr_j^\beta}.
\]
Their global $C^\gamma$ and $C^\beta$ seminorms are at most one. For
$d_{j,q}=MC_\eta L_j^{-1}r_j^{1-q}$, one has
\begin{equation}\label{hold:eq:cutoff-errors}
|U_j(x)-\widetilde U_j(x)|\le d_{j,\gamma}|x|,
\qquad |V_j(x)-\widetilde V_j(x)|\le d_{j,\beta}|x|.
\end{equation}
The first inequality holds on $D_j$ and the second on $\R^n$. Both $d_{j,\gamma}$ and $d_{j,\beta}$ tend to zero.

Local equicontinuity of the uncut rescalings follows from~\eqref{hold:eq:cutoff-scale}. On $B_R$, for all sufficiently large $j$,
$\eta(x_j+r_jx)\ge\eta_j/2$.
For $F_j=U_j$ or $V_j$, and $q=\gamma$ or $\beta$ respectively, the identity
\begin{align*}
\eta_j\bigl(f(x_j+r_jx)-f(x_j+r_jy)\bigr)
={}&\frac{\eta_j}{\eta(x_j+r_jx)}
\bigl((\eta f)(x_j+r_jx)-(\eta f)(x_j+r_jy)\bigr)\\
&+\frac{\eta_j}{\eta(x_j+r_jx)}
\bigl(\eta(x_j+r_jy)-\eta(x_j+r_jx)\bigr)f(x_j+r_jy)
\end{align*}
gives
\begin{equation}\label{hold:eq:local-equicontinuity}
|F_j(x)-F_j(y)|\le2|x-y|^q+2d_{j,q}|x-y|
\qquad(x,y\in B_R).
\end{equation}
Put $A_j=U_j(0)$ and $B_j=V_j(0)$. The bounds at the origin,~\eqref{hold:eq:cutoff-errors}, and~\eqref{hold:eq:local-equicontinuity} imply, after diagonal extraction,
\begin{equation}\label{hold:eq:centered-limits}
U_j-A_j\to U^0,\qquad V_j-B_j\to V^0
\quad\text{locally uniformly on }\R^n.
\end{equation}
Here $U^0(0)=V^0(0)=0$. Passing to the cutoff-normalized increments gives
\[
[U^0]_{C^\gamma(\R^n)}\le1,
\qquad [V^0]_{C^\beta(\R^n)}\le1.
\]
These are global bounds: each fixed pair of points belongs to a common ball for all sufficiently large $j$.

Since $\widetilde V_j(0)=B_j$,~\eqref{hold:eq:cutoff-errors} gives the global estimate
\begin{equation}\label{hold:eq:tail-control}
|V_j(x)-B_j|\le|x|^\beta+d_j|x|,
\qquad d_j=d_{j,\beta}\longrightarrow0.
\end{equation}
For $R\ge1$, radial integration yields
\begin{equation}\label{hold:eq:tail-tightness}
\int_{|x|>R}\frac{|V_j(x)-B_j|}{|x|^{n+2s}}\,dx
\le |\mathbb S^{n-1}|
\left(\frac{R^{\beta-2s}}{2s-\beta}
+\frac{d_jR^{1-2s}}{2s-1}\right).
\end{equation}
The second denominator is positive since $s>1/2$. For every $\phi\in C_c^\infty$, Lemma~\ref{lem:test-tail} bounds $|\Ls\phi(x)|$ by $C_\phi|x|^{-n-2s}$ outside a fixed ball. Local uniform convergence, followed by~\eqref{hold:eq:tail-tightness}, therefore gives
\[
\int(V_j-B_j)\Ls\phi\longrightarrow\int V^0\Ls\phi.
\]
The identities $\int\Ls\phi=0$ and $\int\Delta\phi=0$ permit subtraction of both centers in~\eqref{hold:eq:rescaled-system}. Thus
\begin{equation}\label{hold:eq:limit-balance}
\Delta U^0=-\Ls V^0\quad\text{in }\mathcal D'(\R^n).
\end{equation}

Let $\nu_j=\kappa_jU_jV_j\,dx$ on $D_j$. These measures are nonnegative. For a cutoff $\zeta_R\in C_c^\infty(B_{2R})$ equal to one on $B_R$,
\begin{equation}\label{hold:eq:mass-compact}
\nu_j(B_R)\le\int\zeta_R\,d\nu_j
=\int(U_j-A_j)\Delta\zeta_R\le C_R.
\end{equation}
The last bound follows from~\eqref{hold:eq:cutoff-errors} and the centered global seminorm of $\widetilde U_j$. Hence the reaction measures are locally weakly precompact on $\R^n$.

Set $e_j=(y_j-x_j)/r_j$ and extract $e_j\to e\in\mathbb S^{n-1}$. The selected cutoff increment in~\eqref{hold:eq:selected}, together with~\eqref{hold:eq:cutoff-errors} and local equicontinuity, gives
\begin{equation}\label{hold:eq:nonconstant}
\max\{|U^0(e)|,|V^0(e)|\}\ge\tfrac12.
\end{equation}
After a further subsequence, $A_j,B_j$ have limits in $[0,\infty]$. For reader's sake, we gather all cases and limiting equations in the following table, before proving them; the infinite-coefficient cases use the local mass bound~\eqref{hold:eq:mass-compact}.
\begin{center}
\small
\renewcommand{\arraystretch}{1.25}
\begin{tabular}{@{}p{0.12\linewidth}p{0.12\linewidth}p{0.25\linewidth}p{0.43\linewidth}@{}}
\hline
$A_j$ & $B_j$ & Coefficient limit & Limiting equation or constraint \\
\hline
bounded & bounded & $\kappa_j\to\kappa<\infty$ & $\Delta U=\kappa UV=-\Ls V$ \\
bounded & bounded & $\kappa_j\to\infty$ & $UV=0$, $\Delta U=\nu=-\Ls V$ \\
$\to\infty$ & bounded & $\kappa_jA_j\to\lambda$ & $\Ls V+\lambda V=0$ if $\lambda<\infty$; $V=0$ if $\lambda=\infty$ \\
bounded & $\to\infty$ & $\kappa_jB_j\to\lambda$ & $-\Delta U+\lambda U=0$ if $\lambda<\infty$; $U=0$ if $\lambda=\infty$ \\
$\to\infty$ & $\to\infty$ & $\kappa_jA_jB_j\to\ell<\infty$ & $\Delta U^0=\ell$; growth forces $\ell=0$ \\
\hline
\end{tabular}
\end{center}

Suppose $A_j\to A<\infty$ and $B_j\to B<\infty$. Then
$U_j\to U=U^0+A\ge0$ and $V_j\to V=V^0+B\ge0$ locally uniformly. Extract $\kappa_j\to\kappa\in[0,\infty]$. If $\kappa<\infty$, the products converge locally uniformly, and the fractional tail estimate gives
\[
\Delta U=\kappa UV=-\Ls V.
\]
If $\kappa=\infty$, then for every fixed ball
\[
\int_{B_R}U_jV_j\le\frac{C_R}{\kappa_j}\longrightarrow0.
\]
Local uniform convergence and nonnegativity imply $UV=0$ pointwise. A locally weak limit $\nu$ of $\nu_j$ is nonnegative and satisfies
$\Delta U=\nu=-\Ls V$.
Theorem~\ref{hold:thm:liouville} gives constancy of $U,V$ in either case, contradicting~\eqref{hold:eq:nonconstant}.

Suppose $A_j\to\infty$ and $B_j\to B<\infty$, and extract
$\kappa_jA_j\to\lambda\in[0,\infty]$.
On every fixed ball $U_j\ge A_j/2$ for large $j$. If $\lambda=\infty$,~\eqref{hold:eq:mass-compact} gives
\[
\int_{B_R}V_j\le\frac{2C_R}{\kappa_jA_j}\longrightarrow0.
\]
The locally uniform compactness already established implies $V_j\to0$ locally uniformly: every cluster limit is nonnegative and has zero integral on every ball. Hence $V^0=0$. By~\eqref{hold:eq:limit-balance}, $\Delta U^0=0$, and Lemma~\ref{hold:lem:linear} gives $U^0=0$.

If $\lambda<\infty$, then $\kappa_j\to0$ and
\[
\kappa_jU_j=\kappa_jA_j+\kappa_j(U_j-A_j)\to\lambda
\]
locally uniformly. With $V=V^0+B$, passage to the equations gives
\[
\Ls V+\lambda V=0,\qquad \Delta U^0=\lambda V.
\]
Lemma~\ref{hold:lem:linear} gives $V$ constant and $\lambda V=0$. Therefore $U^0$ is entire harmonic and vanishes identically. Both subcases contradict~\eqref{hold:eq:nonconstant}.

Suppose $A_j\to A<\infty$ and $B_j\to\infty$, and extract
$\kappa_jB_j\to\lambda\in[0,\infty]$.
If $\lambda=\infty$, the mass bound and $V_j\ge B_j/2$ give
$\int_{B_R}U_j\le2C_R/(\kappa_jB_j)\to0$.
Consequently $U_j\to0$ locally uniformly. Equation~\eqref{hold:eq:limit-balance} and Lemma~\ref{hold:lem:linear} give $V^0=0$.

If $\lambda<\infty$, then $\kappa_jV_j\to\lambda$ locally uniformly and $U=U^0+A$ solves
$-\Delta U+\lambda U=0$ on $\R^n$.
Lemma~\ref{hold:lem:linear} gives $U$ constant and $\lambda U=0$. The balance equation for the centered limits then gives $\Ls V^0=0$, so $V^0=0$. Again~\eqref{hold:eq:nonconstant} is contradicted.

Suppose $A_j,B_j\to\infty$. On $B_1$, eventually $U_j\ge A_j/2$ and $V_j\ge B_j/2$. Thus
\[
\frac{|B_1|}{4}\kappa_jA_jB_j\le\nu_j(B_1)\le C_1.
\]
Extract $\kappa_jA_jB_j\to\ell\ge0$. It follows that $\kappa_jA_j\to0$, $\kappa_jB_j\to0$, and $\kappa_j\to0$. Since the centered functions are uniformly bounded on fixed balls,
\begin{align*}
\kappa_jU_jV_j
={}&\kappa_jA_jB_j+\kappa_jB_j(U_j-A_j)
+\kappa_jA_j(V_j-B_j)\\
&+\kappa_j(U_j-A_j)(V_j-B_j)
\longrightarrow\ell
\end{align*}
locally uniformly. Therefore $\Delta U^0=\ell$. For a fixed nonnegative $\zeta\in C_c^\infty(B_2)$ with $\int\zeta>0$, testing at radius $R$ gives
\[
\ell R^n\int\zeta
=\int U^0(x)\Delta(\zeta(x/R))\,dx
\le C R^{n-2+\gamma}.
\]
Here $|U^0(x)|\le|x|^\gamma$ was used. Division by $R^n$ and $R\to\infty$ give $\ell=0$. Lemma~\ref{hold:lem:linear} and~\eqref{hold:eq:limit-balance} imply $U^0=V^0=0$, contrary to~\eqref{hold:eq:nonconstant}.

All cases give a contradiction. Thus the two cutoff seminorms are uniformly bounded. Since $\eta=1$ near $K$, the asserted seminorm estimates follow on $K$. The common $L^\infty$ bound completes~\eqref{hold:eq:main}.
\end{proof}

\begin{remark}
The range \eqref{hold:eq:exponents} ensures that the local translation increments are bounded and that the linear error introduced by the cutoff has vanishing amplitude. The assumption $2s>1$ ensures integrability of the linear term in~\eqref{hold:eq:tail-control} against the fractional kernel at infinity. At the endpoint $\gamma=1$, the centered harmonic limits arising when component values diverge may be nonconstant affine functions. The linear Liouville argument therefore does not exclude a nonzero normalized oscillation at the endpoint. 
\end{remark}

An immediate corollary contains the following reaction-measure estimates.

\begin{corollary}\label{hold:cor:density}
For every $0<\beta<2s-1$, every $K\Subset D$, and all sufficiently small interior radii,
\begin{equation}\label{hold:eq:density}
\mu_\varepsilon(B_r(x))\le C_Kr^{n-2s+\beta}
\qquad(x\in K),
\end{equation}
uniformly in $\varepsilon$.
\end{corollary}
\begin{proof}
Set $\gamma=2-2s+\beta$ and apply Theorem~\ref{hold:thm:main} on a fixed larger compact neighborhood. For a nonnegative cutoff $\zeta_r$ equal to one on $B_r(x)$ and supported in $B_{2r}(x)$,
\[
\mu_\varepsilon(B_r(x))
\le\int(u_\varepsilon(z)-u_\varepsilon(x))\Delta\zeta_r(z)\,dz
\le C_Kr^{\gamma+n-2}=C_Kr^{n-2s+\beta}.
\]
\end{proof}

\subsection{Compactness and identification of segregated limits}\label{sec:compactness}

Next we proceed to the proof of our second main result.

\begin{proof}[Proof of Theorem~\ref{thm:compact}] Fix $\beta_0\in(0,2s-1)$. Theorem~\ref{hold:thm:main} bounds $u_\varepsilon$ in $C^{2-2s+\beta_0}$ and $v_\varepsilon$ in $C^{\beta_0}$ on each interior compact set. Arzel\`a--Ascoli and a diagonal extraction on a compact exhaustion of $D$ give a common subsequence converging locally uniformly to continuous functions $u,v$. Nonnegativity and the bound $M$ pass to the limit. Local uniform convergence implies \eqref{eq:compact-lp} for every finite $p$.

For $O\Subset D$, choose $\eta\in C_c^\infty(D)$ equal to one near $\overline O$. Lemma~\ref{lem:energy} gives
\[
\|\eta u_\varepsilon\|_{H^1(\R^n)}+
\|\eta v_\varepsilon\|_{H^s(\R^n)}\le C_{M,\eta,n,s}.
\]
Weak compactness and identification of the local uniform limits yield $u\in H^1_{\rm loc}(D)$ and $v\in H^s_{\rm loc}(D)$, together with weak convergence in these spaces along the selected subsequence.

Corollary~\ref{hold:cor:density} and a finite cover give $\mu_\varepsilon(K)\le C_K$ for every $K\Subset D$, uniformly in $\varepsilon$.
After a further diagonal extraction, $\mu_{\varepsilon_j}\rightharpoonup^*\mu$ locally in $D$, where $\mu$ is a nonnegative Radon measure. Moreover,
\[
\int_Ku_\varepsilon v_\varepsilon
=\varepsilon\mu_\varepsilon(K)\le C_K\varepsilon\longrightarrow0.
\]
Local uniform convergence of the components therefore gives $uv=0$ in $D$.

Now for $\phi\in C_c^\infty(D)$,
\[
\int_Du\Delta\phi
=\lim_j\int_Du_{\varepsilon_j}\Delta\phi
=\lim_j\int_D\phi\,d\mu_{\varepsilon_j}
=\int_D\phi\,d\mu.
\]
Extend $v$ by $g$ on $D^c$. Then $v_{\varepsilon_j}\to v$ almost everywhere on $\R^n$ and $|v_{\varepsilon_j}|\le M$. Lemma~\ref{lem:test-tail} gives $\Ls\phi\in L^1(\R^n)$, so dominated convergence yields
\[
\int_{\R^n}v\Ls\phi
=\lim_j\int_{\R^n}v_{\varepsilon_j}\Ls\phi
=-\int_D\phi\,d\mu.
\]
Hence $\Delta u=\mu=-\Ls v$, which completes the proof.
\end{proof}

A simple interpolation argument gives convergence in smaller H\"older norms.
\begin{corollary}\label{hold:cor:compactness}
Under the fixed-exterior-data hypotheses of Theorem~\ref{thm:compact}, its selected sequence converges locally in $C^{\beta'}$ for the nonlocal component whenever $0<\beta'<2s-1$, and locally in $C^{\gamma'}$ for the local component whenever $0<\gamma'<1$.
\end{corollary}
\begin{proof}
Choose $\beta\in(0,2s-1)$ larger than $\beta'$ and apply Theorem~\ref{hold:thm:main}. Uniform convergence and the interpolation estimate
\[
[f]_{C^{q'}(K)}\le C\|f\|_{L^\infty(K)}^{1-q'/q}
[f]_{C^q(K)}^{q'/q},\qquad 0<q'<q<1,
\]
give the first assertion. For the second choose $\beta$ so that $\gamma'<2-2s+\beta<1$. The locally uniform convergence is provided by Theorem~\ref{thm:compact}.
\end{proof}

Although Theorem~\ref{thm:structure} will be proved in the next section, we are now able to identify the limits of the constructed solutions.

\begin{corollary}\label{cor:existence-limit}
Fix the data of Theorem~\ref{thm:existence} and choose one solution for each $\varepsilon\in(0,1)$. Every sequence $\varepsilon_j\downarrow0$ has a subsequence satisfying Theorem~\ref{thm:compact} and Corollary~\ref{hold:cor:compactness}. Its limit has the regularity and free-boundary structure of Theorem~\ref{thm:structure}.
\end{corollary}
\begin{proof}
Theorem~\ref{thm:existence} supplies \eqref{eq:system}--\eqref{eq:spaces} with a common bound and fixed exterior datum. Apply Theorem~\ref{thm:compact}, Corollary~\ref{hold:cor:compactness}, and Theorem~\ref{thm:structure}.
\end{proof}

\section{Obstacle representation and regularity}\label{sec:thin-obstacle}

\subsection{Localized potential and analytic obstacle}\label{ii:sec:potential}
Fix $O\Subset O_1\Subset D$ with $O$ a bounded Lipschitz domain. Choose $\chi\in C_c^\infty(D)$, $0\le\chi\le1$, equal to one on a neighborhood of $\overline{O_1}$. Write $t=1-s\in(0,1/2)$ and $\alpha=2t$. The next lemma establishes the potential and tail identities that are essential for the reduction to the obstacle-problem theory.

\begin{lemma}\label{ii:lem:transform}
Set $f=\chi v$, $q=I_{2t}f$, and $\psi=q-u$ in $O_1$. Assume $\|u\|_{L^\infty(D)}\le M$, $0\le v\le M$ on $\R^n$, and the balance law $\Delta u=-\Ls v$. Then $q\in H^t(\R^n)\cap L^\infty(\R^n)$ is continuous and
\begin{align}
\Lt q&=\chi v\quad\text{on }\R^n,\label{ii:eq:qpressure}\\
\Delta\psi&=-F_\chi\quad\text{in }O_1,\label{ii:eq:psipde}\\
F_\chi(x)&=c_{n,s}\int_{\R^n}\frac{(1-\chi(z))v(z)}{|x-z|^{n+2s}}\,dz\ge0.\label{ii:eq:tail}
\end{align}
The obstacle $\psi$ is real analytic in $O_1$, its local smooth norms are bounded in terms of $n,s,M$ and the chosen sets and cutoff.
\end{lemma}
\begin{proof}
Write $\alpha=2t=2-2s\in(0,1)$, $k_\alpha(w)=|w|^{\alpha-n}$ for $w\ne0$, and $f=\chi v$. Then $f$ has compact support, $\|f\|_\infty\le M$, and $f\in L^1(\R^n)\cap L^2(\R^n)$.

For each $x\in\R^n$, decompose
\[
q(x)=a_{n,\alpha}\left[
\int_{B_1(x)}k_\alpha(x-z)f(z)\,dz
+\int_{\R^n\setminus B_1(x)}k_\alpha(x-z)f(z)\,dz\right].
\]
The two terms satisfy
\begin{align*}
\int_{B_1(x)}k_\alpha(x-z)|f(z)|\,dz
&\le\|f\|_\infty|\mathbb S^{n-1}|\int_0^1\rho^{\alpha-1}\,d\rho
=\frac{|\mathbb S^{n-1}|}{\alpha}\|f\|_\infty,\\
\int_{\R^n\setminus B_1(x)}k_\alpha(x-z)|f(z)|\,dz
&\le\|f\|_1,
\end{align*}
because $\alpha-n<0$ and hence $k_\alpha(x-z)\le1$ when $|x-z|\ge1$. In particular,
\begin{equation}\label{ii:eq:potential-sup-bound}
\|q\|_\infty\le a_{n,\alpha}
\left(\frac{|\mathbb S^{n-1}|}{\alpha}\|f\|_\infty+\|f\|_1\right).
\end{equation}

Fix distinct $x,x'\in\R^n$ and put $h=|x-x'|$ and
$E_h=B_{2h}(x)\cup B_{2h}(x')$. Absolute convergence permits the exact decomposition
\begin{align*}
q(x)-q(x')&=a_{n,\alpha}(J_1+J_2),\\
J_1&=\int_{E_h}\bigl(k_\alpha(x-z)-k_\alpha(x'-z)\bigr)f(z)\,dz,\\
J_2&=\int_{E_h^c}\bigl(k_\alpha(x-z)-k_\alpha(x'-z)\bigr)f(z)\,dz.
\end{align*}
Since $E_h\subset B_{3h}(x)\cap B_{3h}(x')$, the near term satisfies
\begin{align*}
|J_1|
&\le\|f\|_\infty\left[
\int_{B_{3h}(x)}|x-z|^{\alpha-n}\,dz
+\int_{B_{3h}(x')}|x'-z|^{\alpha-n}\,dz\right]\\
&=\frac{2|\mathbb S^{n-1}|3^\alpha}{\alpha}\|f\|_\infty h^\alpha.
\end{align*}
For $z\in E_h^c$, let $x_\tau=x'+\tau(x-x')$, $0\le\tau\le1$. Then
\[
|x_\tau-z|\ge|x-z|-|x-x_\tau|
\ge|x-z|-h\ge\tfrac12|x-z|,
\]
because $|x-z|\ge2h$. The fundamental theorem of calculus gives
\begin{equation}\label{ii:eq:kernel-difference-segment}
k_\alpha(x-z)-k_\alpha(x'-z)
=(\alpha-n)\int_0^1
\frac{(x_\tau-z)\cdot(x-x')}{|x_\tau-z|^{n+2-\alpha}}\,d\tau.
\end{equation}
Consequently,
\[
|k_\alpha(x-z)-k_\alpha(x'-z)|
\le(n-\alpha)2^{n+1-\alpha}h|x-z|^{\alpha-n-1},
\]
and the far term satisfies
\begin{align*}
|J_2|
&\le(n-\alpha)2^{n+1-\alpha}|\mathbb S^{n-1}|\|f\|_\infty
h\int_{2h}^\infty\rho^{\alpha-2}\,d\rho\\
&=\frac{(n-\alpha)2^n|\mathbb S^{n-1}|}{1-\alpha}
\|f\|_\infty h^\alpha.
\end{align*}
Thus, for all $x,x'\in\R^n$,
\begin{equation}\label{ii:eq:potential-holder-bound}
|q(x)-q(x')|\le
a_{n,\alpha}|\mathbb S^{n-1}|\|f\|_\infty
\left(\frac{2\,3^\alpha}{\alpha}
+\frac{(n-\alpha)2^n}{1-\alpha}\right)|x-x'|^\alpha.
\end{equation}
Both endpoint integrals are finite precisely in the range used here: $\alpha>0$ at the kernel singularity and $\alpha<1$ after taking its difference at infinity.

Now Lemma~\ref{lem:riesz} gives $\widehat q(\xi)=|\xi|^{-\alpha}\widehat f(\xi)$ in tempered distributions. Since $|\widehat f|\le\|f\|_1$, splitting at $|\xi|=1$ gives
\begin{align*}
\int_{\R^n}|\widehat q(\xi)|^2\,d\xi
&=\int_{|\xi|\le1}|\xi|^{-2\alpha}|\widehat f(\xi)|^2\,d\xi
+\int_{|\xi|>1}|\xi|^{-2\alpha}|\widehat f(\xi)|^2\,d\xi\\
&\le\|f\|_1^2|\mathbb S^{n-1}|\int_0^1\rho^{n-1-2\alpha}\,d\rho
+\int_{\R^n}|\widehat f(\xi)|^2\,d\xi\\
&=\frac{|\mathbb S^{n-1}|}{n-2\alpha}\|f\|_1^2
+(2\pi)^n\|f\|_2^2,
\end{align*}
and, since $2t=\alpha$,
\begin{align*}
\int_{\R^n}|\xi|^{2t}|\widehat q(\xi)|^2\,d\xi
&=\int_{|\xi|\le1}|\xi|^{-\alpha}|\widehat f(\xi)|^2\,d\xi
+\int_{|\xi|>1}|\xi|^{-\alpha}|\widehat f(\xi)|^2\,d\xi\\
&\le\|f\|_1^2|\mathbb S^{n-1}|\int_0^1\rho^{n-1-\alpha}\,d\rho
+\int_{\R^n}|\widehat f(\xi)|^2\,d\xi\\
&=\frac{|\mathbb S^{n-1}|}{n-\alpha}\|f\|_1^2
+(2\pi)^n\|f\|_2^2.
\end{align*}
Here $n-2\alpha=n-4t>0$ and $n-\alpha=n-2t>0$, because $n\ge2$ and $t<1/2$. By Plancherel theorem, the Fourier transform is an isometry with respect to the $L^2$ norm thus $q\in H^t(\R^n)$. For a real-valued $\varphi\in C_c^\infty(\R^n)$,
\[
\Et(q,\varphi)=(2\pi)^{-n}\int|\xi|^{2t}\widehat q\,\overline{\widehat\varphi}\,d\xi
=(2\pi)^{-n}\int\widehat f\,\overline{\widehat\varphi}\,d\xi
=\int f\varphi.
\]
Both sides are continuous in $\varphi\in H^t$, respectively by the Cauchy--Schwarz inequality and $f\in L^2$. Therefore by density we have \begin{equation}\label{ii:eq:potential-energy-pairing}
\Et(q,\varphi)=\int f\varphi
\qquad(\varphi\in H^t(\R^n)).
\end{equation}
In particular, $\Lt q=f=\chi v$ distributionally on $\R^n$.

Now set $g=(1-\chi)v$ and $S=\supp(1-\chi)$. Then $0\le g\le M$, $g=0$ off $S$, and every compact $K\Subset O_1$ has separation $\delta=\dist(K,S)>0$. The Riesz identity and the balance equation give
\[
\Delta\psi=-\Ls(\chi v)+\Ls v=\Ls g
\quad\text{in }\mathcal D'(O_1).
\]
For $\phi\in C_c^\infty(O_1)$, take $K=\supp\phi$. Since $\phi$ vanishes on a neighborhood of $S$, for $z\in S$ one has
\[
\Ls\phi(z)=-c_{n,s}\int_K\frac{\phi(x)}{|x-z|^{n+2s}}\,dx.
\]
The absolute double integral satisfies
\begin{align*}
\int_S|g(z)|\int_K\frac{|\phi(x)|}{|x-z|^{n+2s}}\,dx\,dz
&\le M\int_K|\phi(x)|\int_{|x-z|\ge\delta}|x-z|^{-n-2s}\,dz\,dx\\
&=\frac{M|\mathbb S^{n-1}|}{2s}\delta^{-2s}\|\phi\|_1<\infty.
\end{align*}
Fubini's theorem is therefore applicable and yields
\begin{align*}
\langle\Ls g,\phi\rangle
&=\int_Sg(z)\Ls\phi(z)\,dz\\
&=-c_{n,s}\int_K\phi(x)\int_S\frac{g(z)}{|x-z|^{n+2s}}\,dz\,dx
=-\int_KF_\chi(x)\phi(x)\,dx.
\end{align*}
This proves~\eqref{ii:eq:psipde}--\eqref{ii:eq:tail}, including the sign of $F_\chi$.

For the derivative estimates, the following power-kernel bound will be used twice. If $p>0$, $|\ell|=m$, and $w\ne0$, then
\begin{equation}\label{ii:eq:power-kernel-derivatives}
|D^\ell|w|^{-p}|\le A_p^m m!\,|w|^{-p-m},
\qquad A_p=p+n+2.
\end{equation}
Indeed, for any ordered sequence of $m$ coordinate derivatives, write the derivative as $|w|^{-p-2m}P_m(w)$, where $P_m$ is homogeneous of degree $m$ and $P_0=1$. One further derivative gives
\[
P_{m+1}(w)=|w|^2\partial_iP_m(w)-(p+2m)w_iP_m(w).
\]
If $L_m$ is the sum of the absolute values of the coefficients of $P_m$, then
\[
L_{m+1}\le\bigl(nm+p+2m\bigr)L_m
\le A_p(m+1)L_m,
\qquad L_m\le A_p^m m!.
\]
The inequality $|P_m(w)|\le L_m|w|^m$ proves~\eqref{ii:eq:power-kernel-derivatives}.

Apply~\eqref{ii:eq:power-kernel-derivatives} with $p=n+2s$. Differentiation under the integral is justified locally as follows: if $x_0\in K$, $|x-x_0|<\delta/2$, and $z\in S$, then $|x-z|\ge|x_0-z|/2$. The derivatives of the integrand are thus dominated by a constant times $|x_0-z|^{-n-2s-m}$ on $S$, which is integrable. It follows that
\[
D^\ell F_\chi(x)=c_{n,s}\int_Sg(z)D_x^\ell|x-z|^{-n-2s}\,dz.
\]
For $x\in K$ and any $R>\delta$, splitting this integral over $S\cap B_R(x)$ and $S\setminus B_R(x)$ gives
\begin{align*}
|D^\ell F_\chi(x)|
&\le c_{n,s}MA_{n+2s}^m m!|\mathbb S^{n-1}|
\left(\int_\delta^R\rho^{-1-2s-m}\,d\rho
+\int_R^\infty\rho^{-1-2s-m}\,d\rho\right)\\
&=c_{n,s}MA_{n+2s}^m m!|\mathbb S^{n-1}|
\left(\frac{\delta^{-2s-m}-R^{-2s-m}}{2s+m}
+\frac{R^{-2s-m}}{2s+m}\right)\\
&=\frac{c_{n,s}M|\mathbb S^{n-1}|A_{n+2s}^m m!}{2s+m}
\delta^{-2s-m}.
\end{align*}
In particular $F_\chi\in C^\infty(O_1)$.

Fix now an $x_*\in O_1$ and set $d=\dist(x_*,S)>0$. Choose $r>0$ such that $4r<d$ and $\overline{B_{2r}(x_*)}\subset O_1$. For $x\in B_{2r}(x_*)$, define
\begin{equation}\label{ii:eq:compensated-tail}
T_\chi(x)=\frac{c_{n,s}}{2s(n+2s-2)}
\int_Sg(z)\bigl(k_\alpha(x-z)-k_\alpha(x_*-z)\bigr)\,dz.
\end{equation}
To verify convergence, set $a=x-x_*$ and $x_\tau=x_*+\tau a$. For $z\in S$,
\[
|x_\tau-z|\ge|z-x_*|-|a|
\ge|z-x_*|-2r\ge\tfrac12|z-x_*|.
\]
Consequently the kernel difference has the exact expression and bound
\begin{align*}
k_\alpha(x-z)-k_\alpha(x_*-z)
&=(\alpha-n)\int_0^1
\frac{(x_\tau-z)\cdot a}{|x_\tau-z|^{n+2-\alpha}}\,d\tau,\\
|k_\alpha(x-z)-k_\alpha(x_*-z)|
&\le(n-\alpha)2^{n+1-\alpha}|a|\,|z-x_*|^{\alpha-n-1}.
\end{align*}
For $R>d$, split the integral in~\eqref{ii:eq:compensated-tail} as
\begin{align*}
T_\chi(x)&=\frac{c_{n,s}}{2s(n+2s-2)}\bigl(T_1(x;R)+T_2(x;R)\bigr),\\
T_1(x;R)&=\int_{S\cap B_R(x_*)}g(z)
\bigl(k_\alpha(x-z)-k_\alpha(x_*-z)\bigr)\,dz,\\
T_2(x;R)&=\int_{S\setminus B_R(x_*)}g(z)
\bigl(k_\alpha(x-z)-k_\alpha(x_*-z)\bigr)\,dz.
\end{align*}
The preceding kernel bound and $S\cap B_d(x_*)=\varnothing$ imply
\begin{align*}
|T_1(x;R)|&\le C_{n,\alpha}M|a|\int_d^R\rho^{\alpha-2}\,d\rho
=C_{n,\alpha}M|a|\frac{d^{\alpha-1}-R^{\alpha-1}}{1-\alpha},\\
|T_2(x;R)|&\le C_{n,\alpha}M|a|\int_R^\infty\rho^{\alpha-2}\,d\rho
=C_{n,\alpha}M|a|\frac{R^{\alpha-1}}{1-\alpha}.
\end{align*}
Hence the integral is absolutely convergent, uniformly on $B_{2r}(x_*)$, and
\begin{equation}\label{ii:eq:compensated-sup-bound}
|T_\chi(x)|\le C_{n,s}M|x-x_*|\frac{d^{\alpha-1}}{1-\alpha}.
\end{equation}
Each of $T_1$ and $T_2$ retains the kernel difference. Note that separate uncompensated integrals are not justified for general bounded $g$ since the corresponding kernel tail satisfies
\[
\int_{|z-x_*|>R}|z-x_*|^{\alpha-n}\,dz
=|\mathbb S^{n-1}|\int_R^\infty\rho^{\alpha-1}\,d\rho=\infty.
\]

Let $|\ell|=m\ge1$. The anchored kernel $k_\alpha(x_*-z)$ is independent of $x$. By~\eqref{ii:eq:power-kernel-derivatives} with $p=n-\alpha$,
\begin{align*}
|D_x^\ell k_\alpha(x-z)|
&\le A_{n-\alpha}^m m!|x-z|^{\alpha-n-m}\\
&\le 2^{n-\alpha}(2A_{n-\alpha})^m m!
|z-x_*|^{\alpha-n-m}.
\end{align*}
The last expression is an integrable majorant on $S$, independent of $x\in B_{2r}(x_*)$, since $m>\alpha$ and
\[
\int_{|z-x_*|\ge d}|z-x_*|^{\alpha-n-m}\,dz
=|\mathbb S^{n-1}|\frac{d^{\alpha-m}}{m-\alpha}.
\]
Dominated differentiation, applied successively, therefore gives
\begin{align*}
D^\ell T_\chi(x)
=\frac{c_{n,s}}{2s(n+2s-2)}\bigg[
&\int_{S\cap B_R(x_*)}g(z)D_x^\ell k_\alpha(x-z)\,dz\\
+&\int_{S\setminus B_R(x_*)}g(z)D_x^\ell k_\alpha(x-z)\,dz\bigg].
\end{align*}
For $A=2A_{n-\alpha}$, the absolute values of the two integrals in brackets are bounded respectively by
\[
CM A^m m!\frac{d^{\alpha-m}-R^{\alpha-m}}{m-\alpha},
\qquad
CM A^m m!\frac{R^{\alpha-m}}{m-\alpha}.
\]
Adding the bounds gives
\begin{equation}\label{ii:eq:compensated-derivatives}
\sup_{B_{2r}(x_*)}|D^\ell T_\chi|
\le C_{n,s}M A^m m!\frac{d^{\alpha-m}}{m-\alpha}
\qquad(m\ge1).
\end{equation}
Together with~\eqref{ii:eq:compensated-sup-bound}, this implies
\[
\sup_{B_{2r}(x_*)}|D^\ell T_\chi|
\le C_*\left(\frac A d\right)^{|\ell|}|\ell|!,
\qquad |\ell|\ge0,
\]
where $C_*$ depends only on $n,s,M,d,r$. These estimates imply analyticity directly: Taylor's formula along a segment based at $x\in B_r(x_*)$ bounds the remainder of degree $N$ at $x+h$ by
\[
C_*\left(\frac{\sqrt n A|h|}{d}\right)^{N+1},
\qquad |h|<\min\{r,d/(2\sqrt n A)\}.
\]
The remainder tends to zero, so the Taylor series represents $T_\chi$ on a neighborhood of every such $x$.

We will conclude the proof by showing that the obstacle is analytic and will provide its local bounds as well. For $x\ne z$, the radial Laplacian formula gives
\[
\Delta_x k_\alpha(x-z)
=(\alpha-n)(\alpha-2)|x-z|^{\alpha-n-2}
=2s(n+2s-2)|x-z|^{-n-2s}.
\]
The differentiated integrals above are absolutely convergent for $m=2$, and therefore
\[
\Delta T_\chi(x)=c_{n,s}\int_S\frac{g(z)}{|x-z|^{n+2s}}\,dz
=F_\chi(x)\quad\text{in }B_{2r}(x_*).
\]
Also note that $h_\chi:=\psi+T_\chi$ satisfies $\Delta h_\chi=0$ distributionally in this ball. In addition, since $\psi=q-u$ is locally bounded and $T_\chi$ is bounded there, Weyl's lemma supplies a harmonic representative of $h_\chi$ which is analytic, and hence $\psi=h_\chi-T_\chi$ has an analytic representative on $B_r(x_*)$.

Using the estimates above  we also get the bound
\[
\|h_\chi\|_{L^\infty(B_{2r}(x_*))}
\le\|q\|_\infty+M+C_{n,s}Mr\frac{d^{\alpha-1}}{1-\alpha}.
\]
For $|\ell|=m$, the interior derivative estimate for harmonic functions then yields
\[
\sup_{B_r(x_*)}|D^\ell h_\chi|
\le C_n^{m+1}m!r^{-m}\|h_\chi\|_{L^\infty(B_{2r}(x_*))}.
\]
Combining this with~\eqref{ii:eq:compensated-derivatives} gives every local smooth bound for $\psi$. A finite covering of a compact subset of $O_1$ fixes $r$ and $d$ in terms of the sets and cutoff. Thus the bounds have precisely the dependencies stated in the lemma. Finally, $u=q-\psi$ has a continuous representative; its almost-everywhere bounds hold pointwise by continuity.
\end{proof}

\subsection{Weighted extension and exact zero-obstacle reduction}\label{ii:sec:lift}

First we provide the variational identification of segregated pairs.

\begin{theorem}\label{ii:thm:VI}
For a pair in Definition~\ref{ii:def:pair}, $q$ uniquely minimizes $\tfrac12\Et(w)$ over
\[
\mathcal K=\{w\in H^t(\R^n):w=q\text{ a.e. on }O^c,\ w\ge\psi\text{ a.e. in }O\}.
\]
In $O$ it satisfies $q-\psi=u\ge0$, $\Lt q=v\ge0$, and $u v=0$.
\end{theorem}
\begin{proof}
Identity~\eqref{ii:eq:potential-energy-pairing} holds for every $H^t$-test function. The function $q$ belongs to the admissible class because $q-\psi=u\ge0$ almost everywhere. For $w\in\mathcal K$, put $\eta=w-q\in X_t(O)$. Since $\chi=1$ on $O$,
\begin{align*}
\Et(q,\eta)
&=\int_Ov(w-q)
=\int_Ov(w-\psi)-\int_Ovu\ge0.
\end{align*}
All products belong to $L^1(O)$ because $v$ is bounded, $O$ is bounded, and $w,q,\psi$ are locally square integrable. The last inequality follows from $v\ge0$, $w\ge\psi$, and $uv=0$.

Expansion of the quadratic energy gives
\[
\frac12\Et(w)-\frac12\Et(q)
=\Et(q,w-q)+\frac12\Et(w-q)
\ge\frac12\Et(w-q)\ge0.
\]
Thus $q$ minimizes the energy. If another admissible $w$ has the same energy, $\Et(w-q)=0$. The nonnegative double-integral formula implies $(w-q)(x)=(w-q)(z)$ for almost every pair $(x,z)$, so $w-q$ is almost everywhere constant. It vanishes on $O^c$, a set of positive measure, and therefore is zero. The identities for the gap, pressure, and their product follow from the definitions,~\eqref{ii:eq:qpressure}, and segregation. Uniqueness here concerns the fixed transformed data $q|_{O^c}$ and $\psi$.
\end{proof}

Let $b=1-2t=2s-1\in(0,1)$ and $\La W=\operatorname{div}(|y|^b\nabla W)$. Write $X=(x,y)\in\R^{n+1}$. The extension $Q$ of $q$, reflected evenly in $y$, satisfies the extension identities of Caffarelli-Silvestre \cite{CS}:
\begin{equation}\label{ii:eq:extension}
\La Q=0\quad(y\ne0),\qquad Q(x,0)=q(x),\qquad
-d_t\lim_{y\downarrow0}y^bQ_y=\Lt q,
\end{equation}
where $d_t=2^{2t-1}\Gamma(t)/\Gamma(1-t)>0$. The flux is initially interpreted weakly. More explicitly, for $y>0$,
\[
Q(x,y)=p_{n,t}\int_{\R^n}
\frac{y^{2t}q(z)}{(|x-z|^2+y^2)^{(n+2t)/2}}\,dz,
\qquad p_{n,t}=\frac{\Gamma((n+2t)/2)}{\pi^{n/2}\Gamma(t)}.
\]
The kernel has integral one, so $\|Q\|_\infty\le\|q\|_\infty$. The extension energy identity is
\begin{equation}\label{ii:eq:extension-energy}
\int_{\R^{n+1}}|y|^b|\nabla Q|^2\,dX
=\frac{2}{d_t}\Et(q)<\infty
\end{equation}
where the factor two is due to even reflection. The half-space identity follows by integration by parts against $Q$ and the conormal relation in~\eqref{ii:eq:extension}, first for smooth data and then by standard $H^t$ approximation.

The local zero-obstacle representation Theorem~\ref{ii:thm:zero} requires an analytic zero-flux lift which is provided in the next Lemma.

\begin{lemma}\label{ii:lem:lift}
If $\psi$ is analytic near $x_0$, then in a sufficiently small neighborhood of $(x_0,0)$ the series
\begin{equation}\label{ii:eq:lift}
\Psi(x,y)=\sum_{j=0}^\infty
\frac{(-1)^j y^{2j}\Delta_x^j\psi(x)}{\prod_{k=1}^j 2k(2k-1+b)}
\end{equation}
converges with all derivatives and it defines an even analytic function satisfying $\Psi(x,0)=\psi(x)$, $\La\Psi=0$, and $\lim_{y\downarrow0}y^b\Psi_y=0$.
\end{lemma}
\begin{proof}
Choose a neighborhood $U$ of $x_0$, with compact closure in the domain of analyticity of $\psi$, and constants $C_0,A>0$ such that
\[
\sup_U|D^\ell\psi|\le C_0A^{|\ell|}|\ell|!
\qquad(\ell\in\mathbb N_0^n).
\]
Set
\[
D_0=1,\qquad D_j=\prod_{k=1}^j2k(2k-1+b),\qquad
a_j(x)=\frac{(-1)^j\Delta_x^j\psi(x)}{D_j}.
\]
Since $b>0$,
\begin{equation}\label{ii:eq:lift-denominator}
D_j\ge\prod_{k=1}^j2k(2k-1)=(2j)!.
\end{equation}
The multinomial expansion and the identity $\sum_{|\nu|=j}j!/\nu!=n^j$ give, for $m=|\ell|$,
\begin{align*}
D^\ell\Delta_x^j\psi
&=\sum_{|\nu|=j}\frac{j!}{\nu!}D^{\ell+2\nu}\psi,\\
\sup_U|D^\ell\Delta_x^j\psi|
&\le C_0 n^j A^{2j+m}(2j+m)!.
\end{align*}
Here $\nu!=\nu_1!\cdots\nu_n!$. Choose $\rho>0$ so that $\vartheta:=nA^2\rho^2<1$. For $k\in\mathbb N_0$ and $2j\ge k$, differentiation of the $j$th summand gives the exact formula
\[
D_x^\ell\partial_y^k(a_j(x)y^{2j})
=\frac{(-1)^j(2j)!}{D_j(2j-k)!}
y^{2j-k}D^\ell\Delta_x^j\psi(x).
\]
For $2j<k$ this derivative is zero. By~\eqref{ii:eq:lift-denominator},
\begin{align*}
\sup_{U\times[-\rho,\rho]}
|D_x^\ell\partial_y^k(a_jy^{2j})|
&\le C_0 n^j A^{2j+m}\frac{(2j+m)!}{(2j-k)!}\rho^{2j-k}\\
&\le C_0 A^m\rho^{-k}(1+2j+m)^{m+k}\vartheta^j.
\end{align*}
For each fixed $m,k$, the last majorant is summable in $j$, since the ratio of successive terms tends to $\vartheta<1$. The series and every mixed derivative therefore converge uniformly on this cylinder. In particular,
\begin{equation}\label{ii:eq:lift-sup-bound}
\sup_{U\times[-\rho,\rho]}|\Psi|
\le\frac{C_0}{1-\vartheta}.
\end{equation}
The derivative bounds above also give quantitative local $C^k$ bounds for $\Psi$ in terms of $C_0,A,\rho,n$ and $k$.

After shrinking $U$, the real-analytic function $\psi$ is the restriction of a holomorphic function on a complex polydisc about $x_0$. On a smaller polydisc, Cauchy's inequalities give
\[
|D^\ell\psi(z)|\le C_1A_1^{|\ell|}|\ell|!.
\]
The preceding calculation, with complex $z$ and $y$, bounds the $j$th summand by $C_1(nA_1^2|y|^2)^j$. Thus the series converges uniformly on compact subsets of the product of this smaller polydisc with $\{|y|<(\sqrt n A_1)^{-1}\}$. Every summand is holomorphic, so its sum is holomorphic. Its restriction to real variables is the function $\Psi$ constructed above; hence $\Psi$ is real analytic. Only even powers of $y$ occur, and the $j=0$ term is $\psi$. Consequently,
\[
\Psi(x,-y)=\Psi(x,y),\qquad \Psi(x,0)=\psi(x).
\]

Next we show that $\Psi$ satisfies the PDE and boundary condition for the flat part. For $y>0$,
\[
y^{-b}\La\Psi
=\Delta_x\Psi+\Psi_{yy}+\frac b y\Psi_y.
\]
Differentiation gives
\begin{align*}
\Delta_x\Psi&=\sum_{j=0}^\infty(\Delta_xa_j)y^{2j},\\
\Psi_{yy}+\frac b y\Psi_y
&=\sum_{j=1}^\infty 2j(2j-1+b)a_jy^{2j-2}\\
&=\sum_{j=0}^\infty2(j+1)(2j+1+b)a_{j+1}y^{2j}.
\end{align*}
The relation $D_{j+1}=2(j+1)(2j+1+b)D_j$ implies
\[
\Delta_xa_j+2(j+1)(2j+1+b)a_{j+1}=0
\qquad(j\ge0).
\]
Thus $\La\Psi=0$ for $y>0$, and evenness gives the same equation for $y<0$. The first two terms of the series and the corresponding differentiated remainder are
\begin{align*}
\Psi(x,y)&=\psi(x)-\frac{y^2}{2(1+b)}\Delta_x\psi(x)+O(y^4),\\
\Psi_y(x,y)&=-\frac{y}{1+b}\Delta_x\psi(x)+O(y^3).
\end{align*}
These remainders are locally uniform in $x$, by the convergent differentiated series. Therefore
\begin{equation}\label{ii:eq:lift-zero-flux}
y^b\Psi_y(x,y)
=-\frac{y^{b+1}}{1+b}\Delta_x\psi(x)+O(y^{b+3})\longrightarrow0
\quad\text{as }y\downarrow0,
\end{equation}
locally uniformly in $x$.

It remains to verify the equation across the thin space. Since $b>-1$ and $\Psi$ is smooth, $\Psi\in H^1_{\rm loc}(|y|^b)$. Let $\Phi$ be smooth and compactly supported in the cylinder of definition. Integration by parts on its portions with $y>\delta$ and $y<-\delta$, followed by even reflection, gives
\[
\int_{|y|>\delta}|y|^b\nabla\Psi\cdot\nabla\Phi\,dX
=-\int\delta^b\Psi_y(x,\delta)
\bigl[\Phi(x,\delta)+\Phi(x,-\delta)\bigr]\,dx.
\]
The right-hand side is $O(\delta^{b+1})$ by~\eqref{ii:eq:lift-zero-flux}. The omitted integral over $|y|<\delta$ is also $O(\delta^{b+1})$, because $\nabla\Psi$ and $\nabla\Phi$ are bounded on the support of $\Phi$. Passing to the limit yields
\[
\int |y|^b\nabla\Psi\cdot\nabla\Phi\,dX=0.
\]
This proves $\La\Psi=0$ distributionally in a full neighborhood of $(x_0,0)$. Formula~\eqref{ii:eq:lift} is the analytic lifting construction of \cite{GRO}, with the coefficients and convergence estimates in the present setting.
\end{proof}

\begin{theorem}\label{ii:thm:zero}
At each $x_0\in D$ there is a ball $\mathbb B_R(x_0,0)\subset\R^{n+1}$ in which $W=Q-\Psi$ is an even solution of the zero thin-obstacle problem. The flux is $-d_t\lim_{y\downarrow0}y^bW_y=v$, and it vanishes on $\{u>0\}$. In this ball $W$ minimizes the weighted Dirichlet energy for compactly supported variations preserving nonnegative thin trace. The following identities hold:
\begin{align}
W(x,0)&=u(x)\ge0,\label{ii:eq:thintrace}\\
\La W&=0\quad\text{off }\{(x,0):u(x)=0\},\label{ii:eq:thinharm}\\
\La W&=-\frac{2}{d_t}v(x)\,dx\otimes\delta_0(dy)\le0.\label{ii:eq:thinmeasure}
\end{align}
\end{theorem}

In~\eqref{ii:eq:thintrace}-\eqref{ii:eq:thinmeasure}, $x\in\R^n$ is the original spatial variable and $y\in\R$ is the extension variable. The function $W=Q-\Psi$ is the difference between the weighted harmonic extension $Q$ of the potential $q$ and the analytic lift $\Psi$ of the obstacle $\psi$; its thin trace is $W(x,0)=u(x)$. The operator and its parameters are
\[
L_bW=\operatorname{div}_{x,y}\bigl(|y|^b\nabla_{x,y}W\bigr),
\qquad t=1-s,\qquad b=1-2t,
\qquad d_t=2^{2t-1}\frac{\Gamma(t)}{\Gamma(1-t)}>0,
\]
where $\Gamma$ denotes Euler's gamma function. The nonlocal component $v\ge0$ is the obstacle pressure. The symbol $dx$ denotes $n$-dimensional Lebesgue measure, $\delta_0(dy)$ is the unit Dirac measure at $y=0$, and $\otimes$ denotes the product of measures. Thus, for every smooth test function $\Phi$ compactly supported in $\mathbb B_R(x_0,0)$,
\[
\int_{\mathbb B_R(x_0,0)}\Phi(x,y)v(x)\,dx\otimes\delta_0(dy)
=\int_{B_R(x_0)}v(x)\Phi(x,0)\,dx.
\]
Equation~\eqref{ii:eq:thinmeasure} is an equality of distributions, equivalently,
\[
-\int_{\mathbb B_R(x_0,0)}|y|^b\nabla W\cdot\nabla\Phi\,dX
=-\frac2{d_t}\int_{B_R(x_0)}v(x)\Phi(x,0)\,dx,
\qquad dX=dx\,dy.
\]
The inequality $L_bW\le0$ means that this distribution is a nonpositive Radon measure: its value on every nonnegative test function is nonpositive. The factor $2$ results from even reflection, since the upper and lower half-spaces contribute the same conormal flux. The measure is concentrated on $\{y=0\}$ and, by $uv=0$, is supported on the contact set $\{(x,0):u(x)=0\}$.

\begin{proof}
Choose $R>0$ such that $B_R(x_0)\Subset O$ and the lift in Lemma~\ref{ii:lem:lift} is defined on a neighborhood of $\overline{\mathbb B_R(x_0,0)}$. Write $\mathbb B=\mathbb B_R(x_0,0)$ and $B'=B_R(x_0)$. Lemma~\ref{ii:lem:transform} gives $q\in H^t(\R^n)\cap L^\infty(\R^n)$. The Poisson formula and~\eqref{ii:eq:extension-energy} imply
\begin{align*}
\int_{\mathbb B}|y|^bQ^2\,dX
&\le\|q\|_\infty^2\int_{\mathbb B}|y|^b\,dX<\infty,\\
\int_{\mathbb B}|y|^b|\nabla Q|^2\,dX
&\le\frac2{d_t}\Et(q)<\infty.
\end{align*}
Since $\Psi$ is smooth near $\overline{\mathbb B}$ and $b>-1$, it belongs to the same weighted space. Hence $W=Q-\Psi\in H^1(\mathbb B,|y|^b)$ and $W$ is even in $y$.

The thin trace of $Q$ also agrees with its continuous boundary value. Indeed, let $P_{t,y}$ denote the Poisson kernel above and let
$\omega_q(\delta)=\sup_{|x-x'|\le\delta}|q(x)-q(x')|$. For $0<y<\delta$,
\begin{align*}
|Q(x,y)-q(x)|
&\le\int_{|z|<\delta}P_{t,y}(z)|q(x-z)-q(x)|\,dz\\
&\quad+\int_{|z|\ge\delta}P_{t,y}(z)|q(x-z)-q(x)|\,dz\\
&\le\omega_q(\delta)
+2p_{n,t}\|q\|_\infty y^{2t}
\int_{|z|\ge\delta}|z|^{-n-2t}\,dz\\
&=\omega_q(\delta)+\frac{p_{n,t}|\mathbb S^{n-1}|}{t}
\|q\|_\infty\left(\frac y\delta\right)^{2t}.
\end{align*}
By~\eqref{ii:eq:potential-holder-bound}, $\omega_q(\delta)\to0$. First letting $y\downarrow0$ and then $\delta\downarrow0$ proves uniform convergence to $q$. Thus the weighted trace is $q$, and
\[
W(x,0)=q(x)-\psi(x)=u(x)\ge0\qquad(x\in B'),
\]
where the continuous representative of $u$ is supplied by Lemma~\ref{ii:lem:transform}.

Now set $f=\chi v$. Choose $\rho\in C_c^\infty(B_1)$ with $\rho\ge0$ and $\int\rho=1$, set $\rho_j(z)=j^n\rho(jz)$, and put $q_j=\rho_j*q$ and $f_j=\rho_j*f$. The Fourier identity $\Lt q=f$ gives $\Lt q_j=f_j$, while
\[
q_j\longrightarrow q\quad\text{in }H^t(\R^n),\qquad
f_j\longrightarrow f\quad\text{in }L^2(\R^n).
\]
Let $Q_j$ be the even Poisson extension of $q_j$. For $\Phi\in C_c^\infty(\mathbb B)$, integration by parts on the two half-spaces truncated at $|y|=\delta$ gives
\begin{align*}
\int_{|y|>\delta}|y|^b\nabla Q_j\cdot\nabla\Phi\,dX
&=-\int\delta^b(Q_j)_y(x,\delta)
\bigl[\Phi(x,\delta)+\Phi(x,-\delta)\bigr]\,dx\\
&\longrightarrow\frac2{d_t}\int f_j(x)\Phi(x,0)\,dx.
\end{align*}
The boundary limit as $\delta\downarrow0$ is the conormal identity~\eqref{ii:eq:extension} for smooth data. Both boundary terms have the same sign: the outward normal at $y=\delta$ is $-e_{n+1}$, whereas $(Q_j)_y(x,-\delta)=-(Q_j)_y(x,\delta)$. The integral over $|y|<\delta$ tends to zero by weighted Cauchy--Schwarz and finite extension energy. Moreover,
\[
\int_{\R^{n+1}}|y|^b|\nabla(Q_j-Q)|^2\,dX
=\frac2{d_t}\Et(q_j-q)\longrightarrow0.
\]
Passing to the limit as $j\to\infty$, using $f=v$ on $B'$, yields
\[
\int_{\mathbb B}|y|^b\nabla Q\cdot\nabla\Phi\,dX
=\frac2{d_t}\int_{B'}v(x)\Phi(x,0)\,dx.
\]
Lemma~\ref{ii:lem:lift} gives the same left-hand side equal to zero with $\Psi$ in place of $Q$. Consequently,
\begin{equation}\label{ii:eq:zero-weak-identity}
\int_{\mathbb B}|y|^b\nabla W\cdot\nabla\Phi\,dX
=\frac2{d_t}\int_{B'}v(x)\Phi(x,0)\,dx
\qquad(\Phi\in C_c^\infty(\mathbb B)).
\end{equation}
Since distributional divergence is defined with the opposite sign, this is exactly~\eqref{ii:eq:thinmeasure}. In particular, $\La W$ is a nonpositive Radon measure supported on the thin space. The identity $uv=0$ and continuity of $u$ imply $v=0$ almost everywhere in the open set $\{u>0\}\cap B'$. Hence this measure is supported on $\{(x,0):u(x)=0\}$, which proves~\eqref{ii:eq:thinharm}. Subtracting~\eqref{ii:eq:lift-zero-flux} from the conormal identity for $Q$ gives
\[
-d_t\lim_{y\downarrow0}y^bW_y=v
\]
in the weak conormal sense, while its restriction to $\{u>0\}$ is zero. 

Next we show admissibility of weighted-energy test functions. Let $H_0^1(\mathbb B,|y|^b)$ be the closure of $C_c^\infty(\mathbb B)$ in the weighted $H^1$ norm. Its elements are extended by zero outside $\mathbb B$. The trace estimate needed below is
\begin{equation}\label{ii:eq:weighted-trace-estimate}
\|\Phi(\cdot,0)\|_{H^t(\R^n)}^2
\le C_{n,b}\int_{\R^{n+1}}|y|^b
\bigl(|\nabla\Phi|^2+|\Phi|^2\bigr)\,dX.
\end{equation}
For completeness, the one-dimensional inequality underlying this estimate follows, for a smooth $h$ and $1\le r\le2$, from
\[
|h(0)|^2\le2|h(r)|^2+
\frac{2r^{1-b}}{1-b}\int_0^r y^b|h'(y)|^2\,dy.
\]
This is the fundamental theorem of calculus followed by Cauchy--Schwarz with weights $y^b$ and $y^{-b}$. Integration in $r\in[1,2]$ gives
\[
|h(0)|^2\le C_b\int_0^\infty y^b(|h'|^2+|h|^2)\,dy.
\]
Apply this inequality to $h(r/\lambda)$ and multiply by $\lambda^{1-b}$, where $\lambda=(1+|\xi|^2)^{1/2}$. For $h(y)=\widehat\Phi(\xi,y)$, it gives
\[
(1+|\xi|^2)^t|\widehat\Phi(\xi,0)|^2
\le C_b\int_0^\infty y^b
\left(|\partial_y\widehat\Phi|^2+
(1+|\xi|^2)|\widehat\Phi|^2\right)\,dy,
\]
because $1-b=2t$. Integration in $\xi$ and Plancherel's theorem prove~\eqref{ii:eq:weighted-trace-estimate} for smooth functions, and completion defines the trace for $H_0^1$ functions. The density property for the $A_2$ weight $|y|^b$, $-1<b<1$, places compactly supported weighted $H^1$ variations in this space.

Given $\Phi\in H_0^1(\mathbb B,|y|^b)$, choose $\Phi_j\in C_c^\infty(\mathbb B)$ converging to $\Phi$ in the weighted norm. If $\phi_j$ and $\phi$ are their thin traces, then~\eqref{ii:eq:weighted-trace-estimate} implies $\phi_j\to\phi$ in $H^t(\R^n)$ and in $L^2(\R^n)$. The two sides of~\eqref{ii:eq:zero-weak-identity} pass to the limit by
\begin{align*}
\left|\int_{\mathbb B}|y|^b\nabla W\cdot\nabla(\Phi_j-\Phi)\,dX\right|
&\le\|\nabla W\|_{L^2(|y|^b)}
\|\nabla(\Phi_j-\Phi)\|_{L^2(|y|^b)},\\
\left|\int_{B'}v(\phi_j-\phi)\,dx\right|
&\le M|B'|^{1/2}\|\phi_j-\phi\|_{L^2(B')}.
\end{align*}
Thus the weak identity holds for every such energy test function. 

We conclude the proof by providing the variational inequality and minimality. Let $\Phi\in H_0^1(\mathbb B,|y|^b)$ have trace $\phi$ satisfying $u+\phi\ge0$ almost everywhere on $B'$. Nonnegativity of $v$ and segregation give
\begin{equation}\label{ii:eq:zero-first-variation}
\int_{\mathbb B}|y|^b\nabla W\cdot\nabla\Phi\,dX
=\frac2{d_t}\int_{B'}v\phi\,dx
=\frac2{d_t}\int_{B'}v(u+\phi)\,dx\ge0.
\end{equation}
Every integral is finite, since $v$ is bounded and $u,\phi\in L^2(B')$. Expanding the two energies therefore gives the exact identity
\begin{align*}
&\int_{\mathbb B}|y|^b|\nabla(W+\Phi)|^2\,dX
-\int_{\mathbb B}|y|^b|\nabla W|^2\,dX\\
&\qquad=\int_{\mathbb B}|y|^b|\nabla\Phi|^2\,dX
+\frac4{d_t}\int_{B'}v(u+\phi)\,dx\ge0.
\end{align*}
This proves minimality among all competitors with the same weighted Sobolev boundary values and nonnegative thin trace, in particular under the compactly supported variations in the statement.
\end{proof}

\begin{remark}
For the extension of $\psi(x)$ that is independent of $y$, set $\widetilde W(x,y)=Q(x,y)-\psi(x)$. The full distributional identity is
\[
\La\widetilde W
=-\frac2{d_t}v(x)\,dx\otimes\delta_0(dy)
-|y|^b\Delta\psi(x)\,dX
=-\frac2{d_t}v(x)\,dx\otimes\delta_0(dy)
+|y|^bF_\chi(x)\,dX.
\]
Thus $\La\widetilde W=|y|^bF_\chi$ off the thin space. The analytic lift removes this volume forcing term while preserving both the thin trace and the conormal measure. Hence $W=Q-\Psi$ satisfies the homogeneous zero-obstacle equation required by the frequency identities.
\end{remark}

\subsection{Optimal regularity and reaction growth}\label{sec:limit-regularity}\label{ii:sec:regularity}
The next Theorem treats the regularity of the segregated components. 
\begin{theorem}\label{ii:thm:regularity}
Every pair in Definition~\ref{ii:def:pair} admits representatives with
\begin{equation}\label{ii:eq:reg}
u\in C^{1,t}_{\rm loc}(D),\qquad v\in C^{1-t}_{\rm loc}(D),\qquad t=1-s.
\end{equation}
The local norms are controlled by $n,s,M$ and interior distances. In particular the initial assumption of bounded measurable components suffices for continuity of a segregated pair.
\end{theorem}
\begin{proof}
Fix $x_0\in D$. Theorem~\ref{ii:thm:zero} gives a local even zero-obstacle minimizer $W=Q-\Psi$. It belongs to $H^1(\mathbb B_R(x_0,0),|y|^b)$, is bounded, and satisfies
\[
W(x,0)\ge0,\qquad
\La W\le0,\qquad
\La W=0\text{ off }\{(x,0):W(x,0)=0\},
\qquad b=1-2t\in(-1,1).
\]
The measure $-\La W$ has density $2v/d_t\ge0$ on the thin space and is complementary to the trace by $uv=0$. Thus the zero-obstacle case of the local optimal-regularity estimate in \cite[Theorem 6.7 and Corollary 6.10]{CSS} applies (see also \cite{FS}). In particular, the rescaled trace estimate is
\begin{equation}\label{ii:eq:optimal-trace-estimate}
\begin{aligned}
&\|u\|_{L^\infty(B_{R/2}(x_0))}
+R\|\nabla u\|_{L^\infty(B_{R/2}(x_0))}
+R^{1+t}[\nabla u]_{C^t(B_{R/2}(x_0))}\\
&\qquad\le C_{n,t}\|W\|_{L^\infty(\mathbb B_R(x_0,0))}.
\end{aligned}
\end{equation}
The thin trace is included by passage to $y=0$ in the uniform tangential estimates. The factors $R$ and $R^{1+t}$ follow by applying the unit-ball estimate to $W(x_0+Rx,Ry)$. This is the external optimal obstacle estimate; the applicability to the mixed system follows from the exact minimizing property proved in Theorem~\ref{ii:thm:zero}.

The norms and radii entering this application have the required dependence. In fact,
\[
\|W\|_{L^\infty(\mathbb B_R)}
\le\|q\|_{L^\infty(\R^n)}+\|\Psi\|_{L^\infty(\mathbb B_R)}.
\]
The first term is bounded by~\eqref{ii:eq:potential-sup-bound}; the second is bounded by~\eqref{ii:eq:lift-sup-bound}, with the analytic derivative constants obtained in Lemma~\ref{ii:lem:transform}. Choosing the cutoffs and nested balls in terms of the distance to $\partial D$ fixes these constants and a permissible $R$ in terms of $n,s,M$ and those interior distances. Since $\psi$ is analytic,
\[
q=u+\psi\in C^{1,t}_{\rm loc}(O),
\]
with the same type of norm control.

Next we localize and  consider second incremental quotients. Choose $r>0$ so that $q\in C^{1,t}$ on a neighborhood of $\overline{B_{3r}(x_0)}$ and $\chi=1$ there. Let $\eta\in C_c^\infty(B_{3r}(x_0))$, with $0\le\eta\le1$ and $\eta=1$ on $B_{2r}(x_0)$, and set
\[
g=\eta q,\qquad a=(1-\eta)q,\qquad q=g+a.
\]
The extension of $g$ by zero is in $C_c^{1,t}(\R^n)$. The product rule $\nabla g=\eta\nabla q+q\nabla\eta$ and the H\"older product inequality give
\[
\|g\|_{C^{1,t}(\R^n)}\le
C_{n,t,r}\|q\|_{C^{1,t}(B_{3r}(x_0))}.
\]
Write $G_0=\|g\|_\infty$, $G_1=\|\nabla g\|_\infty$, and $H_g=[\nabla g]_{C^t(\R^n)}$. For
\[
\delta_z^2g(x)=2g(x)-g(x+z)-g(x-z),
\]
the fundamental theorem of calculus gives
\[
g(x+z)-g(x)-\nabla g(x)\cdot z
=\int_0^1[\nabla g(x+\tau z)-\nabla g(x)]\cdot z\,d\tau.
\]
Applying this also with $-z$ proves
\begin{equation}\label{ii:eq:second-difference-bounds}
|\delta_z^2g(x)|\le\frac{2H_g}{1+t}|z|^{1+t},
\qquad |\delta_z^2g(x)|\le4G_0.
\end{equation}
The symmetrized fractional-Laplacian integral is therefore absolutely convergent:
\begin{equation}\label{ii:eq:pressure-symmetric-formula}
\Lt g(x)=\frac{c_{n,t}}2\int_{\R^n}
\frac{\delta_z^2g(x)}{|z|^{n+2t}}\,dz.
\end{equation}
This formula follows by averaging the truncated singular integral with its image under $z\mapsto-z$ and then using~\eqref{ii:eq:second-difference-bounds}. Splitting at $|z|=1$ yields the explicit supremum estimate
\begin{align*}
\|\Lt g\|_\infty
&\le\frac{c_{n,t}|\mathbb S^{n-1}|}{2}
\left(\frac{2H_g}{1+t}\int_0^1\rho^{-t}\,d\rho
+4G_0\int_1^\infty\rho^{-1-2t}\,d\rho\right)\\
&=\frac{c_{n,t}|\mathbb S^{n-1}|}{2}
\left(\frac{2H_g}{(1+t)(1-t)}+\frac{2G_0}{t}\right).
\end{align*}

Next we obtain the H\"older estimate for the localized pressure. Fix $x,x'\in\R^n$ with $h=|x-x'|\in(0,1/2)$ and set
$D_z=\delta_z^2g(x)-\delta_z^2g(x')$. Absolute convergence permits the decomposition
\begin{align*}
\Lt g(x)-\Lt g(x')&=\frac{c_{n,t}}2(I_1+I_2+I_3),\\
I_1&=\int_{|z|<h}\frac{D_z}{|z|^{n+2t}}\,dz,\\
I_2&=\int_{h\le|z|\le1}\frac{D_z}{|z|^{n+2t}}\,dz,\\
I_3&=\int_{|z|>1}\frac{D_z}{|z|^{n+2t}}\,dz.
\end{align*}
For the first integral,~\eqref{ii:eq:second-difference-bounds} gives
\[
|I_1|\le\frac{4H_g|\mathbb S^{n-1}|}{1+t}
\int_0^h\rho^{-t}\,d\rho
=\frac{4H_g|\mathbb S^{n-1}|}{(1+t)(1-t)}h^{1-t}.
\]
For the other two integrals, set $x_\tau=x'+\tau(x-x')$. The exact difference formula is
\[
D_z=(x-x')\cdot\int_0^1
\bigl[2\nabla g(x_\tau)-\nabla g(x_\tau+z)-\nabla g(x_\tau-z)\bigr]\,d\tau.
\]
Its integrand is bounded by $2H_g|z|^t$, and also by $4G_1$. Hence
\begin{align*}
|I_2|&\le2H_g|\mathbb S^{n-1}|h\int_h^1\rho^{-1-t}\,d\rho\\
&=\frac{2H_g|\mathbb S^{n-1}|}{t}(h^{1-t}-h)
\le\frac{2H_g|\mathbb S^{n-1}|}{t}h^{1-t},\\
|I_3|&\le4G_1|\mathbb S^{n-1}|h\int_1^\infty\rho^{-1-2t}\,d\rho
=\frac{2G_1|\mathbb S^{n-1}|}{t}h.
\end{align*}
Since $h\le h^{1-t}$ for $0<h<1$, these bounds give a $C^{1-t}$ estimate for separations below $1/2$. For $h\ge1/2$, the supremum estimate gives
\[
|\Lt g(x)-\Lt g(x')|
\le2\|\Lt g\|_\infty
\le2^{2-t}\|\Lt g\|_\infty h^{1-t}.
\]
Consequently,
\begin{equation}\label{ii:eq:localized-pressure-holder}
\|\Lt g\|_{C^{1-t}(\R^n)}
\le C_{n,t}(G_0+G_1+H_g).
\end{equation}

Next we treat the separated tail. The function $a$ is bounded by $\|q\|_\infty$ and vanishes on $B_{2r}(x_0)$. Thus, for $x\in B_r(x_0)$,
\begin{equation}\label{ii:eq:pressure-localization-tail}
\Lt a(x)=-c_{n,t}\int_{\R^n\setminus B_{2r}(x_0)}
\frac{a(z)}{|x-z|^{n+2t}}\,dz=:S_\eta(x).
\end{equation}
The integral is absolutely convergent, since $|x-z|\ge r$ on the integration region. Its distributional identification follows by Fubini: for $\varphi\in C_c^\infty(B_r(x_0))$ the absolute double integral is at most
\[
\|q\|_\infty\|\varphi\|_1|\mathbb S^{n-1}|
\int_r^\infty\rho^{-1-2t}\,d\rho
=\frac{|\mathbb S^{n-1}|}{2t}
\|q\|_\infty\|\varphi\|_1r^{-2t}.
\]
Put $p=n+2t$. Applying~\eqref{ii:eq:power-kernel-derivatives} and differentiating under the integral gives, for $m=|\ell|$,
\begin{align*}
D^\ell S_\eta(x)
&=-c_{n,t}\int_{\R^n\setminus B_{2r}(x_0)}
a(z)D_x^\ell|x-z|^{-p}\,dz,\\
\sup_{B_r(x_0)}|D^\ell S_\eta|
&\le c_{n,t}A_p^m m!\|q\|_\infty|\mathbb S^{n-1}|
\int_r^\infty\rho^{-1-2t-m}\,d\rho\\
&=\frac{c_{n,t}|\mathbb S^{n-1}|A_p^m m!}{2t+m}
\|q\|_\infty r^{-2t-m}.
\end{align*}
Dominated differentiation is justified locally by the separation from the support of $a$ and the integrability of every displayed power at infinity. Thus $S_\eta$ is smooth.

In particular, its first difference can be estimated directly. For $x,x'\in B_r(x_0)$ and $x_\tau=x'+\tau(x-x')$,
\[
|x-z|^{-p}-|x'-z|^{-p}
=-p\int_0^1\frac{(x_\tau-z)\cdot(x-x')}{|x_\tau-z|^{p+2}}\,d\tau.
\]
Since $x_\tau\in B_r(x_0)$ and $a$ vanishes on $B_{2r}(x_0)$, substitution in~\eqref{ii:eq:pressure-localization-tail} gives
\begin{align*}
|S_\eta(x)-S_\eta(x')|
&\le c_{n,t}p\|q\|_\infty|x-x'|
\int_0^1\int_{\R^n\setminus B_{2r}(x_0)}
|x_\tau-z|^{-n-2t-1}\,dz\,d\tau\\
&\le\frac{c_{n,t}p|\mathbb S^{n-1}|}{2t+1}
\|q\|_\infty r^{-2t-1}|x-x'|.
\end{align*}
As $|x-x'|\le2r$, the last factor is bounded by $(2r)^t|x-x'|^{1-t}$. This proves the required local $C^{1-t}$ bound for the tail, with explicit dependence on the separation radius.

We conclude the proof by identifying the continuous pressure as follows.
On $B_r(x_0)$, the distributional identity~\eqref{ii:eq:qpressure} and $\chi=1$ give
\[
v=\Lt q=\Lt g+S_\eta\qquad\text{in }\mathcal D'(B_r(x_0)).
\]
The right-hand side belongs to $C^{1-t}(B_r(x_0))$ by our proof above, and therefore represents the bounded measurable function $v$ almost everywhere. Its norm is controlled by the previously established interior bounds. The continuous representatives obtained on overlapping balls agree everywhere, since they agree almost everywhere. They consequently define a representative of $v$ on $D$. Nonnegativity, the bound by $M$, and $uv=0$ then hold pointwise by continuity. Finally, a finite covering of any $K\Subset D$, together with~\eqref{ii:eq:optimal-trace-estimate} and~\eqref{ii:eq:localized-pressure-holder}, yields both asserted local estimates. Since $1-t=s$, the pressure exponent is precisely the one stated in~\eqref{ii:eq:reg}.
\end{proof}

An immediate application of the previous theorem provides the growth of the limiting reaction measure.

\begin{corollary}\label{ii:cor:mass}
For $K\Subset D$, all sufficiently small $r$ and all $x\in K$,
\begin{equation}\label{ii:eq:mass}
\mu(B_r(x))\le C_K r^{n-1+t}=C_Kr^{n-s}.
\end{equation}
At any $x_0\in\Lambda$, $\nabla u(x_0)=0$ and $0\le u(x)\le C|x-x_0|^{1+t}$ locally.
\end{corollary}
\begin{proof}
Take $\zeta_r(z)=\zeta((z-x)/r)$, with $0\le\zeta\le1$, $\zeta=1$ on $B_1$, and support in $B_2$. Since $\mu\ge0$,
\begin{align*}
\mu(B_r(x))&\le\int\zeta_r\,d\mu=\int u(z)\Delta\zeta_r(z)\,dz\\
&=\int\bigl[u(z)-u(x)-\nabla u(x)\cdot(z-x)\bigr]\Delta\zeta_r(z)\,dz\\
&\le C[u]_{C^{1,t}(B_{2r}(x))}r^{1+t}r^{n-2}.
\end{align*}
Both the constant and linear terms have zero pairing with $\Delta\zeta_r$, by integration by parts. This gives \eqref{ii:eq:mass}. At a zero of the nonnegative differentiable function $u$, every directional derivative vanishes. The pointwise bound follows from Taylor's formula.
\end{proof}
\begin{remark}
The exponent in \eqref{ii:eq:mass} equals $n-2s+\beta$ with $\beta=s$. It is an estimate for the limiting measure. Weak convergence $\mu_\varepsilon\rightharpoonup\mu$ does not imply the corresponding uniform bound for $\mu_\varepsilon$ at radii depending on $\varepsilon$.
\end{remark}

We conclude the present section by providing the phase equations and proving the absence of an open common vacuum. 

\begin{proposition}\label{ii:prop:phases}
For a bounded segregated balance pair, $\Ls v=0$ in $\Omega_v$. In $\Omega_u$, the measure $\mu$ has the smooth nonnegative density
\begin{equation}\label{ii:eq:arrival}
F(x)=c_{n,s}\int_{\R^n}\frac{v(z)}{|x-z|^{n+2s}}\,dz.
\end{equation}
If $v$ is not zero almost everywhere on $\R^n$, no ball compactly contained in $D$ has both $u=v=0$.
\end{proposition}
\begin{proof}
In $\Omega_v$ segregation and continuity give $u=0$. Testing $\Delta u=\mu$ with functions supported there yields $\mu=0$, hence $\Ls v=0$. If $K\Subset\Omega_u$, then $v=0$ in a neighborhood of $K$. The integral in \eqref{ii:eq:arrival} has no singularity for $x\in K$; differentiation under the integral is justified by the positive separation and the integrable tail. It equals $-\Ls v$, proving the density formula. If both components vanish in a ball, the same calculation gives $\Delta u=F>0$ when $v\not\equiv0$ globally, contrary to $u=0$ in that ball.
\end{proof}

\begin{corollary}\label{prop:no-gap}
Let $(u,v)$ be a bounded segregated balance pair in a connected domain $D$, with both $\Omega_u$ and $\Omega_v$ nonempty. Then
\begin{equation}\label{eq:no-positive-gap}
\dist(\Omega_u,\Omega_v)=0.
\end{equation}
\end{corollary}
\begin{proof}
If $\delta=\dist(\Omega_u,\Omega_v)>0$, a path in $D$ from $\Omega_u$ to $\Omega_v$ contains a point $x$ with $\dist(x,\Omega_u)=\delta/3$. The triangle inequality gives $\dist(x,\Omega_v)\ge2\delta/3$. A sufficiently small ball about $x$ therefore has $u=v=0$, contrary to Proposition~\ref{ii:prop:phases}.
\end{proof}

\section{Complete free-boundary decomposition}\label{sec:geometry}

Throughout this section, $(u,v)$ is a bounded segregated balance pair, $t=1-s$, and $b=1-2t$. The local function $W$ is the zero-obstacle minimizer of Theorem~\ref{ii:thm:zero}.  We see that the frequency classification and the regular-profile classification are the ones coming from the local obstacle problem results.

\subsection{Frequency and blow-up normalization}\label{ii:sec:frequency}
Fix $x_0\in\Gamma$ and translate $(x_0,0)$ to the origin. Choose $R_*>0$ such that $W$ is defined and minimizes the weighted energy in $\mathbb B_{R_*}$. Here $\mathbb B_r\subset\R^{n+1}$ and $B_r\subset\R^n$ denote balls centered at zero. The continuity and nonnegativity of $u$ imply $u(0)=0$, and differentiability implies $\nabla u(0)=0$. If $x_j\in\Omega_u$ and $x_j\to0$, then $v(x_j)=0$ by segregation. Hence $v(0)=0$ by continuity.

For $0<r<R_*$, set
\[
H(r)=\int_{\partial\mathbb B_r}|y|^bW^2\,d\mathcal H^n,\qquad
D(r)=\int_{\mathbb B_r}|y|^b|\nabla W|^2\,dX,\qquad
N(r)=\frac{rD(r)}{H(r)}.
\]
Surface integrals below are taken with respect to $\mathcal H^n$, and volume integrals in the extension space with respect to $dX$. The outward unit normal is $\nu=X/r$ on $\partial\mathbb B_r$, and $W_\nu=\nabla W\cdot\nu$.

Firstly, notice that $H(r)$ is positive. Indeed, if $H(r)=0$, then the continuous spherical trace of $W$ vanishes wherever $y\ne0$, since the weight is strictly positive there. Continuity gives the same conclusion on the equator. The function equal to zero in $\mathbb B_r$ and to $W$ outside $\mathbb B_r$ belongs to the local weighted energy space by matching traces across the sphere. Its thin trace is nonnegative, and its difference from $W$ has compact support in $\mathbb B_{R_*}$. Minimality therefore would give
\[
\int_{\mathbb B_r}|y|^b|\nabla W|^2\,dX\le0,
\]
thus $W$ is constant in the ball and its zero boundary trace makes that constant zero. In particular, $u=0$ on $B_r$, contrary to $0\in\partial\Omega_u$. Consequently $H(r)>0$ for $0<r<R_*$.

The next Proposition provides a weighted Almgren formula. The domain-variation calculation proves the formula in the  setting used in the present article. We refer the reader to \cite[Section 3]{ACS}, \cite[Appendix]{CSS} and \cite[Theorem 3.5]{GRO} regarding the crucial role of the Almgren monotonicity formulas in the
identification of limiting blow-up profiles for obstacle problems. 

\begin{proposition}\label{ii:prop:frequency}
The zero-obstacle solution has, for almost every such $r$,
\begin{align}
H'(r)&=\frac{n+b}{r}H(r)+2D(r),\label{ii:eq:H}\\
D'(r)&=\frac{n+b-1}{r}D(r)+2\int_{\partial\mathbb B_r}|y|^bW_\nu^2,\label{ii:eq:D}\\
N'(r)&=\frac{2r}{H(r)}\left[\int_{\partial\mathbb B_r}|y|^bW_\nu^2-\frac{D(r)^2}{H(r)}\right]\ge0.\label{ii:eq:N}
\end{align}
Consequently the finite limit $\kappa(x_0)=N(0+)$ exists.
\end{proposition}
\begin{proof}
The weak equation and complementarity are
\[
\int_{\mathbb B_{R_*}}|y|^b\nabla W\cdot\nabla\varphi
=\frac2{d_t}\int_{B_{R_*}}v(x)\varphi(x,0)\,dx,
\qquad u v=0.
\]
For a compactly supported Lipschitz radial function $\eta$, the product $\eta W$ is an admissible weighted-energy test. The trace approximation established in Theorem~\ref{ii:thm:zero} justifies this test in the weak equation. It gives
\[
0=\int |y|^b\eta|\nabla W|^2
  +\int |y|^bW\nabla W\cdot\nabla\eta,
\]
because its right-hand side is $(2/d_t)\int\eta uv=0$.

Fix $r\in(0,R_*)$ and $0<h<R_*-r$, and use the radial cutoff
\[
\eta_{r,h}(\rho)=
\begin{cases}
1,&0\le\rho\le r,\\
(r+h-\rho)/h,&r<\rho<r+h,\\
0,&\rho\ge r+h.
\end{cases}
\]
Approximation by smooth radial cutoffs is valid in the preceding identity. Coarea then gives
\[
\int |y|^b\eta_{r,h}|\nabla W|^2
=\frac1h\int_r^{r+h}
  \left(\int_{\partial\mathbb B_\rho}|y|^bWW_\nu\right)d\rho.
\]
The integrand on the right belongs to $L^1_{\rm loc}(0,R_*)$, by Cauchy--Schwarz on each annulus. Dominated convergence on the left and Lebesgue differentiation on the right yield
\begin{equation}\label{ii:eq:boundary-energy}
D(r)=\int_{\partial\mathbb B_r}|y|^bWW_\nu
\end{equation}
for almost every $r$.

Also in polar coordinates we have,
\[
H(r)=r^{n+b}\int_{\partial\mathbb B_1}
|\theta_{n+1}|^bW(r\theta)^2\,d\mathcal H^n(\theta).
\]
On every closed radial interval contained in $(0,R_*)$, weighted Sobolev approximation and Fubini's theorem permit differentiation of this expression. Thus $H$ is locally absolutely continuous and
\[
H'(r)=\frac{n+b}{r}H(r)
 +2\int_{\partial\mathbb B_r}|y|^bWW_\nu
=\frac{n+b}{r}H(r)+2D(r)
\]
for almost every $r$.

Now let $Y(X)=\eta(|X|)X$, where $\eta$ is smooth, constant near zero, and compactly supported in $[0,R_*)$. For sufficiently small $|\tau|$, the map
\[
T_\tau(X)=X+\tau Y(X),\qquad
(T_\tau X)_{n+1}=(1+\tau\eta(|X|))y
\]
is a diffeomorphism, equals the identity near $\partial\mathbb B_{R_*}$, and preserves the thin space and each half-space. Consequently $W\circ T_\tau^{-1}$ is admissible for either sign of $\tau$. After changing variables, its energy is
\[
E(\tau)=\int |y|^b(1+\tau\eta)^b
\left|(I+\tau DY)^{-T}\nabla W\right|^2
\det(I+\tau DY)\,dX.
\]
The three factors have the expansions
\begin{align*}
(1+\tau\eta)^b&=1+b\tau\eta+O(\tau^2),\\
\det(I+\tau DY)&=1+\tau\operatorname{div}Y+O(\tau^2),\\
\left|(I+\tau DY)^{-T}\nabla W\right|^2
&=|\nabla W|^2-2\tau\nabla W\cdot DY\nabla W
  +O(\tau^2)|\nabla W|^2.
\end{align*}
with remainders being uniform in $X$. Differentiation under the integral is therefore justified by the integrable function $C|y|^b|\nabla W|^2$. Minimality gives $E'(0)=0$, i.e.
\[
\int |y|^b\left[
(\operatorname{div}Y+b\eta)|\nabla W|^2
-2\nabla W\cdot DY\nabla W\right]=0.
\]
Since
\[
DY=\eta I+\eta'\frac{X\otimes X}{|X|},
\qquad \operatorname{div}Y=(n+1)\eta+|X|\eta',
\]
this identity becomes
\[
0=(n+b-1)\int |y|^b\eta|\nabla W|^2
+\int |y|^b\eta'
\left(|X||\nabla W|^2-\frac{2(X\cdot\nabla W)^2}{|X|}\right).
\]
Use smooth approximations of $\eta_{r,h}$. If
\[
J(\rho)=\int_{\partial\mathbb B_\rho}|y|^bW_\nu^2,
\]
the resulting identity is
\[
(n+b-1)\int |y|^b\eta_{r,h}|\nabla W|^2
=\frac1h\int_r^{r+h}\rho\bigl(D'(\rho)-2J(\rho)\bigr)\,d\rho.
\]
Both $D'$ and $J$ are locally integrable, and
$D'(\rho)=\int_{\partial\mathbb B_\rho}|y|^b|\nabla W|^2$ for almost every $\rho$. Letting $h\downarrow0$ gives
\[
(n+b-1)D(r)=rD'(r)-2rJ(r),
\]
which proves~\eqref{ii:eq:D}.

Since $H$ is positive and locally absolutely continuous, so is $N$. Substitution gives, for almost every $r$,
\begin{align*}
N'(r)
&=\frac{D}{H}+\frac{rD'}H-\frac{rDH'}{H^2}\\
&=\bigl(1+n+b-1-(n+b)\bigr)\frac DH
  +\frac{2rJ}H-\frac{2rD^2}{H^2}\\
&=\frac{2r}{H}\left(J-\frac{D^2}{H}\right).
\end{align*}
By~\eqref{ii:eq:boundary-energy},
\[
D^2=\left(\int_{\partial\mathbb B_r}|y|^bWW_\nu\right)^2
\le HJ.
\]
Equivalently,
\[
N'(r)=\frac{2r}{H(r)}
\int_{\partial\mathbb B_r}|y|^b
\left(W_\nu-\frac{N(r)}rW\right)^2\ge0.
\]
Thus $N$ is nondecreasing. For every fixed $R<R_*$,
$0\le N(r)\le N(R)<\infty$ on $(0,R)$, so
$\kappa=\inf_{0<r<R}N(r)$ exists and is finite. 
\end{proof}

The next lemma provides weighted bounds which allows compactness. 
\begin{lemma}\label{ii:lem:weighted-compactness}
Let $Z$ be a local zero thin-obstacle minimizer in $\mathbb B_4$, even in $y$, with weight $|y|^b$, where $b=1-2t\in(0,1)$. Write $\mathbb B_R^+=\mathbb B_R\cap\{y>0\}$. Then
\begin{equation}\label{ii:eq:weighted-moser}
\|Z\|_{L^\infty(\mathbb B_2)}
\le C_{n,b}\left(\int_{\mathbb B_4}|y|^bZ^2\,dX\right)^{1/2}.
\end{equation}
For every $0<\alpha<t$,
\begin{equation}\label{ii:eq:weighted-derivatives}
\|\nabla_x Z\|_{C^\alpha(\overline{\mathbb B_1^+})}
+\|y^b Z_y\|_{C^\alpha(\overline{\mathbb B_1^+})}
\le C_{n,t,\alpha}\|Z\|_{L^\infty(\mathbb B_2)}.
\end{equation}
Consequently, a sequence of such minimizers with bounded weighted $L^2(\mathbb B_4)$ norms has a subsequence converging uniformly and strongly in $H^1(\mathbb B_{1/2},|y|^b)$. The tangential gradients and the upper-half-space weighted normal derivatives converge uniformly on $\overline{\mathbb B_{1/2}^+}$, including their thin traces.
\end{lemma}
\begin{proof}
Write $w=|y|^b$ and $\eta_\delta(q)=\min\{q_+/\delta,1\}$. Let $\phi\ge0$ be smooth and compactly supported in $\mathbb B_4$. On the thin space, $Z\ge0$ and
\[
0\le\eta_\delta(Z)\le Z/\delta.
\]
It follows that
$Z+\tau\eta_\delta(Z)\phi\ge Z(1-|\tau|\|\phi\|_\infty/\delta)\ge0$
there whenever $|\tau|\|\phi\|_\infty<\delta$.  The first variation for both signs of $\tau$ gives
\[
\int w\eta_\delta(Z)\nabla Z\cdot\nabla\phi
=-\int w\eta_\delta'(Z)|\nabla Z|^2\phi\le0.
\]
As $\delta\downarrow0$, the left-hand side converges to
$\int w\nabla Z_+\cdot\nabla\phi$ by dominated convergence and the chain rule, hence
\[
\int w\nabla Z_+\cdot\nabla\phi\le0.
\]

For the negative part, the variation $-\eta_\delta(-Z)\phi$ has zero thin trace, and is admissible with either sign of its coefficient. Its first variation is
\[
-\int w\eta_\delta(-Z)\nabla Z\cdot\nabla\phi
=-\int w\eta_\delta'(-Z)|\nabla Z|^2\phi\le0.
\]
Letting $\delta\downarrow0$ gives
$\int w\nabla Z^-\cdot\nabla\phi\le0$, where $Z^-=\max\{-Z,0\}$, thus both nonnegative parts are weighted weak subsolutions, with this precise sign convention.

Now, the weight $w$ belongs to $A_2$, since $-1<b<1$. The subsolution estimate of \cite{FKS}, applied separately to $Z_+$ and $Z^-$, gives
\[
\|Z_\pm\|_{L^\infty(\mathbb B_2)}
\le C\left(\int_{\mathbb B_4}wZ_\pm^2\right)^{1/2}
\]
and their sum proves~\eqref{ii:eq:weighted-moser}. Under the change of variables $X=r\widetilde X$, weighted volume scales by $r^{n+1+b}$; hence
\begin{equation}\label{ii:eq:weighted-moser-scaled}
\|Z\|_{L^\infty(\mathbb B_r)}
\le C_{n,b}\left(r^{-n-1-b}
\int_{\mathbb B_{2r}}|y|^bZ^2\,dX\right)^{1/2}.
\end{equation}

Lemma 4.1 and Proposition 4.3 of  \cite{CSS} apply to the local zero-obstacle problem: the obstacle and bulk forcing are zero, the solution is even, and its thin trace is nonnegative. Those estimates control $\nabla_xZ$ with every exponent less than $t$, and $y^bZ_y$ in the closed upper half-ball with every exponent less than $1-t$. The dependence is linear in the local supremum norm in the present homogeneous problem. Since $t<1/2$, any common exponent $0<\alpha<t$ proves~\eqref{ii:eq:weighted-derivatives}. 

Now, to obtain uniform convergence we suppose $\int_{\mathbb B_4}wZ_j^2\le M_0$ for all $j$. The preceding estimates imply, on $\mathbb B_1^+$,
\[
|Z_j|+|\nabla_xZ_j|+|y^b(Z_j)_y|\le C,\qquad
|(Z_j)_y(x,y)|\le Cy^{-b}.
\]
For $0\le y'<y$ and a vertical segment contained in that half-ball,
\begin{align*}
|Z_j(x,y)-Z_j(x,y')|
&\le C\int_{y'}^y q^{-b}\,dq\\
&=\frac C{1-b}\bigl(y^{1-b}-(y')^{1-b}\bigr)
\le\frac C{2t}|y-y'|^{2t}.
\end{align*}
The last inequality uses the subadditivity of $q\mapsto q^{2t}$.
Tangential integration gives
$|Z_j(x,y)-Z_j(x',y)|\le C|x-x'|$ along horizontal segments.
For points in $\overline{\mathbb B_{1/2}}$, the intermediate vertical and horizontal segments lie in $\mathbb B_1$ after reflection into $y\ge0$. Evenness therefore yields
\[
|Z_j(X)-Z_j(X')|\le C|X-X'|^{2t}.
\]
Arzel\`a--Ascoli, first on $\overline{\mathbb B_{3/4}}$ and its upper half and then by restriction, provides a common subsequence with
\[
Z_j\to Z_0,\qquad \nabla_xZ_j\to T_0,\qquad
y^b(Z_j)_y\to F_0
\]
uniformly on smaller closed balls, with the latter convergence from above. In a set where $y\ge\delta>0$, the equations are uniformly elliptic with smooth coefficients. Interior regularity and integration of the uniformly converging derivatives along segments, identifies
$T_0=\nabla_xZ_0$ and $F_0=y^b(Z_0)_y$ for $y>0$. Their continuous upper traces are consequently identified as well.

For  strong convergence notice that  the uniform bounds imply, for $y\ne0$,
\[
w|\nabla Z_j|^2
\le C\bigl(|y|^b+|y|^{-b}\bigr).
\]
Both terms on the right are locally integrable: integration in $y$ gives
$\int_0^1 y^b\,dy=(1+b)^{-1}$ and
$\int_0^1 y^{-b}\,dy=(1-b)^{-1}$.
The same bound holds for $Z_0$. The identified derivative convergence away from $y=0$ and dominated convergence give
\[
\int_{\mathbb B_{1/2}}w|\nabla Z_j-\nabla Z_0|^2\longrightarrow0.
\]
Uniform convergence also gives convergence in weighted $L^2$, proving the asserted strong $H^1$ convergence.

To prove the  preservation of minimality, consider $z_j=Z_j(\cdot,0)$ and
$\pi_j=-d_t(y^b(Z_j)_y)|_{y=0+}$. The local obstacle estimates give
$z_j\ge0$, $\pi_j\ge0$, and $z_j\pi_j=0$. Uniform trace convergence implies
$z_0\ge0$, $\pi_0\ge0$, and $z_0\pi_0=0$, where
$\pi_0=-d_tF_0(\cdot,0)$. For a smooth test function supported in a smaller ball, strong energy convergence and uniform pressure convergence give
\[
\int w\nabla Z_0\cdot\nabla\varphi
=\frac2{d_t}\int \pi_0\varphi(x,0)\,dx.
\]
The weighted trace estimate from Theorem~\ref{ii:thm:zero} extends this identity to compactly supported energy test functions. If $h$ is such a test function and $z_0+h(\cdot,0)\ge0$, then
\[
\int \pi_0 h(\cdot,0)
=\int \pi_0\bigl(z_0+h(\cdot,0)\bigr)\ge0,
\]
consequently
\[
\int w\bigl(|\nabla(Z_0+h)|^2-|\nabla Z_0|^2\bigr)
=\int w|\nabla h|^2+\frac4{d_t}\int\pi_0h(\cdot,0)\ge0.
\]
This shows that $Z_0$ is a local zero-obstacle minimizer. The local boundedness estimate used above is the weighted subsolution estimate; equicontinuity across the reaction measure follows from the obstacle derivative estimates.
\end{proof}

Before we proceed, let us highlight the certain properties of Almgrens type arguments to be used in the sequel. Define the height-normalized rescaling by
\begin{equation}\label{ii:eq:normalized}
a_r=\bigl(r^{-n-b}H(r)\bigr)^{1/2},\qquad
W_r(X)=\frac{W(rX)}{a_r}.
\end{equation}
The following calculations establish compactness and homogeneity in this normalization. Since surface measure, the weight, and the squared gradient scale respectively by $r^n$, $r^b$, and $r^2/a_r^2$, one has, for $rR<R_*$,
\begin{align*}
H_{W_r}(R)&=a_r^{-2}r^{-n-b}H_W(rR)
             =\frac{H_W(rR)}{H_W(r)},\\
D_{W_r}(R)&=a_r^{-2}r^{1-n-b}D_W(rR)
             =\frac{rD_W(rR)}{H_W(r)},\\
N_{W_r}(R)&=N_W(rR).
\end{align*}
In particular $H_{W_r}(1)=1$ and $D_{W_r}(1)=N_W(r)$.
Fix $R_0<R_*$ and set $N_0=N_W(R_0)$. Integration of the height identity gives
\[
H_{W_r}(R)=
\exp\left(\int_1^R\frac{n+b+2N_W(r\rho)}{\rho}\,d\rho\right).
\]
For $R\ge1$ and $rR<R_0$, monotonicity gives
\[
H_{W_r}(R)\le R^{n+b+2N_0},\qquad
D_{W_r}(R)=\frac{N_W(rR)}R H_{W_r}(R)
\le N_0R^{n+b-1+2N_0}.
\]
For $0<R\le1$, the orientation of the integral and $N_W\ge0$ give
$H_{W_r}(R)\le R^{n+b}$. Thus, for each fixed $R\ge1$,
\[
\int_{\mathbb B_R}|y|^bW_r^2
=\int_0^R H_{W_r}(\rho)\,d\rho
\le\frac1{n+b+1}+\int_1^R\rho^{n+b+2N_0}\,d\rho.
\]
The right-hand side is independent of $r$ when $rR<R_0$.

Regarding compactness and the limiting equation we let $r_j\downarrow0$. For each integer $m\ge1$, apply Lemma~\ref{ii:lem:weighted-compactness}, after a fixed spatial dilation, to the family $W_{r_j}$ on $\mathbb B_{8m}$. The preceding bounds hold there for all sufficiently large $j$. Diagonal extraction gives
\begin{align}
W_{r_j}&\longrightarrow W_0
\quad\text{locally uniformly and strongly in }H^1_{\rm loc}(|y|^b),
\label{ii:eq:blowup-compactness}\\
\nabla_xW_{r_j}&\longrightarrow\nabla_xW_0,\qquad
y^b\partial_yW_{r_j}\longrightarrow y^b\partial_yW_0
\quad\text{locally uniformly for }y\ge0.
\label{ii:eq:blowup-flux}
\end{align}
The rescaled thin trace and pressure are
\[
u_r(x)=\frac{u(rx)}{a_r},\qquad
\pi_r(x)=\frac{r^{2t}}{a_r}v(rx)
       =-d_t\lim_{y\downarrow0}y^b\partial_yW_r(x,y).
\]
Indeed $y^b\partial_yW_r=(r^{1-b}/a_r)(ry)^bW_y(rx,ry)$ and $1-b=2t$.
The weak equation becomes
\[
\int |y|^b\nabla W_r\cdot\nabla\varphi
=\frac2{d_t}\int \pi_r\varphi(x,0)\,dx.
\]
The preceding convergences pass this identity, nonnegativity, and complementarity to the limit on every compact set. The last part of Lemma~\ref{ii:lem:weighted-compactness} therefore proves local minimality of $W_0$ throughout $\R^{n+1}$. Uniform convergence on $\partial\mathbb B_1$ gives
$H_{W_0}(1)=\lim_jH_{W_{r_j}}(1)=1$; in particular $W_0\not\equiv0$.

Now, for every fixed $R>0$, dominated convergence on the radial interval between $1$ and $R$ gives
\[
H_{W_{r_j}}(R)\longrightarrow
\exp\left((n+b+2\kappa)\int_1^R\frac{d\rho}{\rho}\right)
=R^{n+b+2\kappa}.
\]
The domination is by $(n+b+2N_0)/\rho$ on that fixed interval. Uniform convergence near the sphere and strong energy convergence in the ball also give
\[
H_{W_{r_j}}(R)\to H_{W_0}(R),\qquad
D_{W_{r_j}}(R)\to D_{W_0}(R).
\]
The limiting height is strictly positive, so
\[
N_{W_0}(R)=\lim_j N_{W_{r_j}}(R)
          =\lim_j N_W(r_jR)=\kappa
\qquad(R>0).
\]
The squared form of the frequency derivative in Proposition~\ref{ii:prop:frequency} implies
\[
\int_{\partial\mathbb B_R}|y|^b
\left(\partial_\nu W_0-\frac{\kappa}{R}W_0\right)^2=0
\]
for almost every $R$. Fubini's theorem in polar coordinates gives
$\partial_R W_0(R\theta)=\kappa W_0(R\theta)/R$
for almost every $(R,\theta)$ with $\theta_{n+1}\ne0$.
In addition, 
$R\mapsto R^{-\kappa}W_0(R\theta)$ is absolutely continuous for almost every such $\theta$ and  its derivative is zero. Therefore
\[
W_0(\lambda X)=\lambda^\kappa W_0(X)
\qquad(\lambda>0,\ X\in\R^{n+1})
\]
first almost everywhere and then everywhere by continuity. This proves the standard normalized blow-up compactness and homogeneity of \cite[Proposition 4.3]{GRO}. The conormal convergence used below follows from the derivative estimates and blow-up convergence in \cite[Propositions 4.3 and 6.3]{CSS}, with the scaling factors specified here.

\begin{proposition}\label{ii:prop:scaling}
For any scaling exponent $k$, set $U_r(x)=r^{-k}u(x_0+rx)$ and $\mathcal W_r(X)=r^{-k}W((x_0,0)+rX)$. Then the pressure and reaction measure scale as
\begin{equation}\label{ii:eq:scaling}
V_r(x)=r^{2t-k}v(x_0+rx),\qquad
(\Delta U_r)(A)=r^{2-k-n}\mu(x_0+rA)
\end{equation}
for Borel sets $A$ compactly contained in the rescaled domain.
\end{proposition}
\begin{proof}
The pressure of $\mathcal W_r$ is its normalized upper conormal derivative. At a point with $y>0$, the chain rule gives
\[
y^b\partial_y\mathcal W_r(x,y)
=r^{1-k}y^bW_y(x_0+rx,ry)
=r^{1-k-b}(ry)^bW_y(x_0+rx,ry).
\]
Since $1-b=2t$, passage to the continuous upper conormal trace yields
\[
-d_t\lim_{y\downarrow0}y^b\partial_y\mathcal W_r(x,y)
=r^{2t-k}v(x_0+rx)=V_r(x).
\]
In particular $U_r\ge0$, $V_r\ge0$, and $U_rV_r=0$ on the rescaled thin domain.

Let $\phi\in C_c^\infty((D-x_0)/r)$ and define
$\phi_r(z)=\phi((z-x_0)/r)$. The identity
$\Delta_z\phi_r(z)=r^{-2}(\Delta\phi)((z-x_0)/r)$ gives
\begin{align*}
\langle\Delta U_r,\phi\rangle
&=\int r^{-k}u(x_0+rx)\Delta\phi(x)\,dx\\
&=r^{-k-n}\int u(z)(\Delta\phi)((z-x_0)/r)\,dz\\
&=r^{2-k-n}\int u(z)\Delta_z\phi_r(z)\,dz\\
&=r^{2-k-n}\int\phi((z-x_0)/r)\,d\mu(z).
\end{align*}
The last expression is the action of the nonnegative Radon measure
$A\mapsto r^{2-k-n}\mu(x_0+rA)$. Equality on all smooth compactly supported test functions identifies this measure with $\Delta U_r$, and proves the second formula in~\eqref{ii:eq:scaling}.

The extension equation has the compatible weak form
\[
\int |y|^b\nabla\mathcal W_r\cdot\nabla\varphi
=\frac2{d_t}\int V_r(x)\varphi(x,0)\,dx.
\]
Indeed, after $Z=(x_0,0)+rX$, its left-hand side is
$r^{1-k-n-b}\int |Z_{n+1}|^b\nabla W\cdot\nabla_Z
[\varphi((Z-(x_0,0))/r)]\,dZ$; the thin change of variables contributes $r^n$, leaving $r^{1-b-k}=r^{2t-k}$ on the right. For $k=1+t$, these formulas give
$V_r=r^{t-1}v(x_0+r\,\cdot)=r^{-s}v(x_0+r\,\cdot)$
and $\Delta U_r(A)=r^{s-n}\mu(x_0+rA)$, consistent with Corollary~\ref{ii:cor:mass}.
\end{proof}

Next lemma associates frequency and pointwise growth.
\begin{lemma}\label{ii:lem:frequency-growth}
Let $x_0\in\Gamma$ and let $W$ be its local zero-obstacle extension, with $x_0$ translated to zero. Set $\kappa=N(0+)$. For a fixed sufficiently small $R>0$,
\begin{equation}\label{ii:eq:height-growth}
H(r)\le H(R)\left(\frac rR\right)^{n+b+2\kappa}
\qquad(0<r<R).
\end{equation}
Consequently there is $C_{x_0,R}<\infty$ such that
\begin{equation}\label{ii:eq:frequency-growth}
\sup_{\mathbb B_r}|W|\le C_{x_0,R}r^\kappa,
\qquad \sup_{B_r}u\le C_{x_0,R}r^\kappa
\qquad(0<r<R/2).
\end{equation}
\end{lemma}
\begin{proof}
Positivity and local absolute continuity of $H$ imply the same local absolute continuity for $\log H$. By Proposition~\ref{ii:prop:frequency},
\[
\frac{d}{dr}\log H(r)
=\frac{n+b+2N(r)}r
\ge\frac{n+b+2\kappa}r
\]
for almost every $r$, since $N(r)\ge\kappa$. Integrating over $[r,R]$ gives
\[
\log H(R)-\log H(r)
\ge(n+b+2\kappa)\log(R/r)
\]
thus exponentiation proves~\eqref{ii:eq:height-growth}. The estimate holds for every $0<r<R$ by continuity, although the differential identity is initially an almost-everywhere identity.

Let $0<r<R/2$. Coarea and~\eqref{ii:eq:height-growth} give
\begin{align*}
\int_{\mathbb B_{2r}}|y|^bW^2\,dX
&=\int_0^{2r}H(\rho)\,d\rho\\
&\le H(R)R^{-n-b-2\kappa}
      \int_0^{2r}\rho^{n+b+2\kappa}\,d\rho\\
&=\frac{H(R)R^{-n-b-2\kappa}}
        {n+b+2\kappa+1}(2r)^{n+b+2\kappa+1}.
\end{align*}
The exponent is integrable at zero because $n+b+2\kappa>-1$.
Substituting into~\eqref{ii:eq:weighted-moser-scaled} yields
\[
\sup_{\mathbb B_r}|W|
\le C_{n,b}\left(
\frac{2^{n+b+2\kappa+1}H(R)}
     {(n+b+2\kappa+1)R^{n+b+2\kappa}}
\right)^{1/2}r^\kappa.
\]
This is the asserted bound with a finite constant depending on the local height. Since $W(x,0)=u(x)$ and $W$ is continuous up to the thin space, restriction to $y=0$ gives the second bound. The height estimate is the one used in \cite[Lemma 4.1]{GRO}; the displayed calculation specifies its conversion to pointwise growth.
\end{proof}

\subsection{Regularity and the structure of the Free boundary}\label{ii:sec:decomposition}

We start with the quadratic nondegeneracy property. 
\begin{proposition}\label{ii:prop:nondeg}
At each $x_0\in\Gamma$ there are $c_0,r_0>0$ such that
\begin{equation}\label{ii:eq:nondeg}
\sup_{B_r(x_0)}u\ge c_0 r^2\qquad(0<r<r_0).
\end{equation}
For a fixed pair and every $K\Subset D$, the constants may be chosen uniformly for $x_0\in\Gamma\cap K$. 
They depend on positive mass of $v$ on a bounded set and on its location.
\end{proposition}
\begin{proof}
If $v=0$ almost everywhere in $\R^n$, the balance identity gives $\Delta u=0$ in $D$. The strong maximum principle and $u\ge0$ then imply that $u$ is either positive or identically zero on each connected component of $D$ and there is no relative free boundary in $D$. Hence $\Gamma\ne\varnothing$ implies $v\not\equiv0$ as an almost-everywhere class.

Since $v\ge0$ is bounded, monotone convergence provides a bounded measurable set $E$ such that
\[
0<m_E:=\int_Ev(z)\,dz<\infty.
\]
Fix $K\Subset D$ and choose $r_0>0$ such that
\[
K_{2r_0}:=\{x:\dist(x,K)\le2r_0\}\Subset D.
\]
There exists $L>0$ such that $|x-z|\le L$ for all
$x\in K_{2r_0}$ and $z\in E$. For $x\in\Omega_u$, continuity of $u$ and segregation imply $v=0$ on a neighborhood of $x$. The phase formula of Proposition~\ref{ii:prop:phases} therefore gives the ordinary, finite integral
\[
\Delta u(x)=F(x)=c_{n,s}\int_{\R^n}
\frac{v(z)}{|x-z|^{n+2s}}\,dz.
\]
There is no singular contribution near $z=x$ because $v$ vanishes there; the integral at infinity converges because $v$ is bounded and $n+2s>n$. Positivity of the kernel gives, for $x\in\Omega_u\cap K_{2r_0}$,
\[
F(x)\ge c_{n,s}\int_E\frac{v(z)}{|x-z|^{n+2s}}\,dz
\ge c_{n,s}L^{-n-2s}m_E=:a_0>0.
\]
The constants $a_0$ and $r_0$ are independent of the particular point of $\Gamma\cap K$.

We conclude the proof by comparing on a positivity component. Let $x_0\in\Gamma\cap K$ and $0<r<r_0$. By the definition of $\Gamma$, choose
$x_1\in\Omega_u\cap B_{r/4}(x_0)$. Set $\rho=r/2$ and let $\mathcal O$ be the connected component of
$\Omega_u\cap B_\rho(x_1)$ containing $x_1$. Its closure is compact in $D$, and
\[
\overline{\mathcal O}\subset\overline{B_\rho(x_1)}
\subset B_{3r/4}(x_0)\subset B_r(x_0)\subset K_{2r_0}.
\]
Every point of $\partial\mathcal O\cap B_\rho(x_1)$ belongs to $\{u=0\}$. Indeed, if $u(x)>0$ at such a point, a sufficiently small ball about $x$ is contained in
$\Omega_u\cap B_\rho(x_1)$ and meets $\mathcal O$. Its connectedness places it in the same component, contradicting $x\in\partial\mathcal O$.

Define
\[
z(x)=u(x)-\frac{a_0}{2n}|x-x_1|^2.
\]
The phase regularity gives $z\in C^2(\mathcal O)\cap C(\overline{\mathcal O})$ and
$\Delta z=F-a_0\ge0$ in $\mathcal O$. Moreover,
\[
z(x_1)=u(x_1)>0,\qquad
z(x)\le0\quad\text{on }\partial\mathcal O\cap B_\rho(x_1).
\]
To apply the maximum principle without any boundary regularity assumption, fix $0<\epsilon<a_0/(2n)$ and put
$z_\epsilon=z+\epsilon|x-x_1|^2$.
Then $\Delta z_\epsilon\ge2n\epsilon>0$, so its maximum on the compact set $\overline{\mathcal O}$ cannot occur in $\mathcal O$. At a boundary maximizer $x_\epsilon$,
\[
z_\epsilon(x_\epsilon)\ge z_\epsilon(x_1)=u(x_1)>0.
\]
On $\partial\mathcal O\cap B_\rho(x_1)$, however,
$z_\epsilon=-(a_0/(2n)-\epsilon)|x-x_1|^2\le0$.
Consequently $|x_\epsilon-x_1|=\rho$, and
\[
u(x_\epsilon)\ge u(x_1)
+\left(\frac{a_0}{2n}-\epsilon\right)\rho^2.
\]
Since $x_\epsilon\in B_r(x_0)$, taking the supremum there and then letting $\epsilon\downarrow0$ yields
\[
\sup_{B_r(x_0)}u\ge u(x_1)+\frac{a_0}{2n}\rho^2
\ge\frac{a_0}{8n}r^2.
\]
Thus $c_0=a_0/(8n)$ proves~\eqref{ii:eq:nondeg}. Its explicit dependence on $m_E$ and $L$ establishes the stated uniformity for a fixed pair and compact set.
\end{proof}

\begin{corollary}\label{ii:cor:frequency-bound}
Every $x_0\in\Gamma$ satisfies $\kappa(x_0)\le2$.
\end{corollary}
\begin{proof}
Fix $x_0\in\Gamma$ and choose a radius smaller than both the nondegeneracy radius of Proposition~\ref{ii:prop:nondeg} and the growth radius of Lemma~\ref{ii:lem:frequency-growth}. There are constants $c_0>0$ and $C<\infty$ such that
\[
c_0r^2\le\sup_{B_r(x_0)}u\le Cr^{\kappa(x_0)}
\]
for every smaller positive $r$. If $\kappa(x_0)>2$, division by $r^2$ gives
$0<c_0\le Cr^{\kappa(x_0)-2}$, whose right-hand side tends to zero. This contradiction proves $\kappa(x_0)\le2$. 
\end{proof}

Recall that $\Gamma_{\rm reg}$ consists of points with two-sided growth of order $1+t$ and that $\Sigma$ consists of points where $\Lambda$ has zero Lebesgue density. The next lemma provides the contact density at regular-frequency points.

\begin{lemma}\label{ii:lem:regular-density}
If $x_0\in\Gamma$ and $\kappa(x_0)=1+t$, then
\begin{equation}\label{ii:eq:regular-density}
\lim_{r\downarrow0}\frac{|\Lambda\cap B_r(x_0)|}{|B_r|}=\frac12.
\end{equation}
\end{lemma}
\begin{proof}
For the profile we translate $x_0$ to zero and use~\eqref{ii:eq:normalized}. For any sequence $r_j\downarrow0$, the compactness established in~\eqref{ii:eq:blowup-compactness}--\eqref{ii:eq:blowup-flux} gives a subsequence converging to a nonzero homogeneous zero-obstacle solution $P$ of degree $1+t$. Both the thin traces and the upper conormal traces converge uniformly on compact sets.

The frequency convention in \cite{CSS} can be checked directly. Choose $0<\delta<1-t$, and then $R>0$ such that $N(r)\le1+t+\delta$ for $r<R$. Integration of the height identity gives
\[
H(r)\ge H(R)(r/R)^{n+b+2(1+t+\delta)}.
\]
Therefore
$H(r)/r^{n+b+4}\ge c_\delta r^{-2(1-t-\delta)}\to\infty$.
The maximum in the modified frequency of \cite{CSS} is consequently $H(r)$ for small $r$, and its limit is $n+b+2(1+t)$. The regular-profile classification in Propositions 5.5 and 6.3 of \cite{CSS} applies to this exact local zero-obstacle solution. Up to a tangential rotation, it gives
\begin{equation}\label{ii:eq:regular-profile}
P(x,y)=c\bigl(\sqrt{\xi^2+y^2}+\xi\bigr)^t
\bigl(\xi-t\sqrt{\xi^2+y^2}\bigr),\qquad
\xi=x\cdot e,\quad |e|=1,\quad c>0.
\end{equation}
The expression is extended continuously to $\{y=0,\xi\le0\}$. The positive constant $c$ is fixed by the unit-height normalization. The trace and conormal derivative are computed as follows.
Set $R_\xi=(\xi^2+y^2)^{1/2}$. At $y=0$, one has $R_\xi+\xi=2\xi$ if $\xi>0$, whereas the continuous trace vanishes if $\xi\le0$. Thus
$P(x,0)=c2^t(1-t)\xi_+^{1+t}$.
For $y>0$, differentiation without a remainder gives
\begin{align*}
P_y
&=ct\,\frac y{R_\xi}(R_\xi+\xi)^{t-1}(\xi-tR_\xi)
  -ct\,\frac y{R_\xi}(R_\xi+\xi)^t\\
&=ct\,\frac y{R_\xi}(R_\xi+\xi)^{t-1}
  \bigl(\xi-tR_\xi-(R_\xi+\xi)\bigr)\\
&=-ct(1+t)y(R_\xi+\xi)^{t-1}.
\end{align*}
Using $(R_\xi+\xi)(R_\xi-\xi)=y^2$ and $b=1-2t$, one obtains the exact identity
\[
-d_t y^bP_y
=d_tct(1+t)y^{b+1}(R_\xi+\xi)^{t-1}
=d_tct(1+t)(R_\xi-\xi)^{1-t}.
\]
As $y\downarrow0$, the last factor tends to $(-2\xi)^{1-t}$ for $\xi<0$ and to zero for $\xi\ge0$. Hence
\begin{equation}\label{ii:eq:regular-trace-flux}
P(x,0)=c_+\xi_+^{1+t},\qquad
\pi_P(x):=-d_t\lim_{y\downarrow0}y^bP_y(x,y)
=c_-(-\xi)_+^{1-t},
\end{equation}
where $c_+=c2^t(1-t)>0$ and
$c_-=d_tct(1+t)2^{1-t}>0$.

We finish the proof by proving the convergence of the contact density.
Define
\[
u_j(x)=\frac{u(r_jx)}{a_{r_j}},\qquad
\pi_j(x)=\frac{r_j^{2t}}{a_{r_j}}v(r_jx).
\]
Then $u_j\pi_j=0$, and
$u_j\to P(\cdot,0)$ and $\pi_j\to\pi_P$ uniformly on $\overline{B_1}$.
Fix $0<\delta<1$. For all sufficiently large $j$,
\[
\|u_j-P(\cdot,0)\|_{L^\infty(B_1)}
<\tfrac12c_+\delta^{1+t},\qquad
\|\pi_j-\pi_P\|_{L^\infty(B_1)}
<\tfrac12c_-\delta^{1-t}.
\]
Consequently $u_j>0$ on $\overline{B_1}\cap\{\xi\ge\delta\}$ and
$\pi_j>0$ on $\overline{B_1}\cap\{\xi\le-\delta\}$.
Complementarity gives the inclusions
\[
B_1\cap\{\xi\le-\delta\}
\subset B_1\cap\{u_j=0\}
\subset B_1\cap\{\xi<\delta\}.
\]
The middle set is $B_1\cap r_j^{-1}\Lambda$. Lebesgue measure and dilation therefore give
\[
\frac{|B_1\cap\{\xi\le-\delta\}|}{|B_1|}
\le\frac{|\Lambda\cap B_{r_j}|}{|B_{r_j}|}
\le\frac{|B_1\cap\{\xi<\delta\}|}{|B_1|}.
\]
If $\omega_m$ denotes the volume of the unit ball in $\R^m$, Fubini's theorem gives
$|B_1\cap\{|\xi|<\delta\}|\le2\omega_{n-1}\delta$.
Since each half-ball has volume $\omega_n/2$, it follows that
\[
\limsup_{j\to\infty}
\left|\frac{|\Lambda\cap B_{r_j}|}{|B_{r_j}|}-\frac12\right|
\le\frac{2\omega_{n-1}}{\omega_n}\delta.
\]
Letting $\delta\downarrow0$ proves the limit along the extracted subsequence. If the full limit failed, some sequence of radii would keep the density a fixed positive distance from $1/2$; applying the same extraction to that sequence gives a contradiction. This proves~\eqref{ii:eq:regular-density}. The first set inclusion uses positivity of the limiting pressure and uniform conormal convergence, in addition to convergence of the trace.
\end{proof}

The next theorem provides the complete free-boundary decomposition.

\begin{theorem}\label{ii:thm:decomposition}
For every bounded segregated balance pair,
\begin{equation}\label{ii:eq:decomposition}
\kappa(x_0)\in\{1+t,2\}\quad(x_0\in\Gamma),\qquad
\Gamma=\Gamma_{\rm reg}\mathbin{\dot\cup}\Sigma_2,\qquad \Sigma=\Sigma_2.
\end{equation}
The first set consists exactly of the points of frequency $1+t=2-s$; the second consists exactly of the points of frequency two. The regular set is relatively open in $\Gamma$, and $\Sigma_2$ is relatively closed.
\end{theorem}
\begin{proof}
Fix $x_0\in\Gamma$. Theorem~\ref{ii:thm:zero} supplies a bounded even local minimizer $W\in H^1(|y|^b)$ with nonnegative thin trace, nonnegative pressure, and complementarity. In particular
\[
L_bW=0\quad\text{off }\Lambda\times\{0\},\qquad
L_bW=-\frac2{d_t}v\,dx\otimes\delta_0\le0.
\]
The obstacle and the bulk forcing are both zero thus Corollary~\ref{ii:cor:frequency-bound} gives $\kappa(x_0)\le2$.

Suppose $\kappa:=\kappa(x_0)<2$, and choose $0<\delta<2-\kappa$. After translation, take $R>0$ such that $N(r)\le\kappa+\delta$ for $r<R$. Integration of the height identity gives
\[
H(r)\ge H(R)(r/R)^{n+b+2(\kappa+\delta)},\qquad
\frac{H(r)}{r^{n+b+4}}
\ge H(R)R^{-n-b-2(\kappa+\delta)}
r^{-2(2-\kappa-\delta)}\longrightarrow\infty.
\]
For the modified frequency
\[
\Phi(r)=(r+C_0r^2)\frac{d}{dr}
\log\max\{H(r),r^{n+b+4}\},
\]
the maximum therefore equals $H(r)$ for all sufficiently small $r$. Here $C_0\ge0$ is the fixed constant in the formula of \cite{CSS}. It follows that
\[
\Phi(r)=(1+C_0r)\bigl(n+b+2N(r)\bigr),\qquad
\Phi(0+)=n+b+2\kappa<n+b+4.
\]
Lemma 6.1 of \cite{CSS} gives
$\Phi(0+)=n+b+2(1+t)$ or $\Phi(0+)\ge n+b+4$.
Only the first alternative is possible, so $\kappa=1+t$. Together with $\kappa\le2$, this proves
$\kappa(x_0)\in\{1+t,2\}$ at every free-boundary point.

Now anytime $\kappa(x_0)=1+t$, we have
\[
0<c r^{1+t}\le\sup_{B_r(x_0)}u\le Cr^{1+t}
\]
for all sufficiently small $r$, which gives relative openness of this set of points. To see this, proceed as follows.

Fix a point of frequency \(\lambda=1+t\), translate it to the origin, and take the exact local minimizer \(W\) from Theorem~\ref{ii:thm:zero}. Set \(m=n+b\), \(A=m+2\lambda-1\), and let \(H,D,N=rD/H\) have the meanings in \S\ref{ii:sec:frequency}. For \(Y_r(X)=r^{-\lambda}W(rX)\) put
\[
 h(r)=r^{-m-2\lambda}H(r)=\left(\frac{a_r}{r^\lambda}\right)^2,\qquad
 \mathcal{E}(r)=r^{-A}D(r)-\lambda h(r)=h(r)(N(r)-\lambda).
\]
Since \(N(r)\ge\lambda\), Proposition \ref{ii:prop:frequency} gives \(\mathcal{E}\ge0\) and \(h'(r)=2 \mathcal{E}(r)/r\) for almost every \(r\). Thus \(h(0+)\) exists. To prove its positivity, define the unit-ball Weiss energy
\[
 \mathcal{W}_\lambda(Y)=\int_{\mathbb{B}_1}|y|^b|\nabla Y|^2
          -\lambda\int_{\partial\mathbb{B}_1}|y|^bY^2 .
\]
For almost every \(r\), \(c_r=Y_r|_{\partial\mathbb{B}_1}\) belongs to the weighted \(H^1\) space of the sphere. Its homogeneous extension \(z_r(\rho\theta)=\rho^\lambda c_r(\theta)\) is even and has nonnegative thin trace. Theorem 1.1 of \cite{Carducci}, applied with obstacle order \(t\) and weight exponent \(b\), gives a competitor \(\zeta\) with this spherical trace such that
\[
 \mathcal{E}(r)=\mathcal{W}_\lambda(Y_r)\le\mathcal{W}_\lambda(\zeta)
       \le(1-\eta)\mathcal{W}_\lambda(z_r),\qquad 0<\eta<1 .
\]
The first inequality follows from the minimality of \(Y_r\). For the differential identity let \(d\sigma_b=|\theta_{n+1}|^b\,d\sigma\) on the unit sphere. Radial integration and differentiation of \(r^{-A}D(r)-\lambda h(r)\) give, respectively,
\begin{align*}
 A\int_{\mathbb{B}_1}|y|^b|\nabla z_r|^2
   &=\int_{\partial\mathbb{B}_1}\bigl(|\nabla_\tau c_r|^2+\lambda^2c_r^2\bigr)\,d\sigma_b,\\
 r\mathcal{E}'(r)
   &=A\bigl(\mathcal{W}_\lambda(z_r)-\mathcal{E}(r)\bigr)
     +\int_{\partial\mathbb{B}_1}|\partial_\nu Y_r-\lambda c_r|^2\,d\sigma_b .
\end{align*}
Consequently \(r\mathcal{E}'(r)\ge\gamma\mathcal{E}(r)\) with \(\gamma=A\eta/(1-\eta)>0\). Monotonicity of \(r^{-\gamma}\mathcal{E}(r)\) yields \(\mathcal{E}(r)\le C r^\gamma\). If \(h(0+)=0\), integration of \(h'=2\mathcal{E}/r\) gives \(h(r)\le C' r^\gamma\). On the other hand, for every \(\delta>0\) the convergence \(N(r)\to\lambda\) gives \(h'/h\le2\delta/r\) at small radii, so \(h(r)\ge c_\delta r^{2\delta}\). Choosing \(2\delta<\gamma\) gives a contradiction. Thus \(a_r\ge c r^\lambda\).
By (\ref{ii:eq:blowup-compactness}) and (\ref{ii:eq:regular-trace-flux}), every sequence \(r_j\downarrow0\) has a subsequence along which \(u(r_j\,\cdot)/a_{r_j}\) converges to a nonzero regular profile on the thin unit ball. Consequently \(\liminf_{r\downarrow0}\sup_{B_r}u/a_r>0\). Together with Lemma~\ref{ii:lem:frequency-growth} this proves
\[
                       c r^{1+t}\le\sup_{B_r}u\le C r^{1+t}.
\]
To obtain the relative openness, use a common local extension for all thin centers in a smaller ball. For each fixed small \(r\), \(x\mapsto H_x(r)>0\) is continuous on \(\Gamma\) by continuity of \(W\), and \(x\mapsto D_x(r)\) is continuous by local integrability of the energy density. Thus \(x\mapsto N_x(r)\) is continuous and \(\kappa(x)=\inf_{0<r<R}N_x(r)\) is upper semicontinuous. The frequency alternatives give \(\Gamma_{\rm reg}=\{\kappa<2\}\), relatively open in \(\Gamma\).

Thus every frequency-$1+t$ point belongs to $\Gamma_{\rm reg}$.
Conversely, let $x_0\in\Gamma_{\rm reg}$. If its frequency were two, Lemma~\ref{ii:lem:frequency-growth} would imply
\[
cr^{1+t}\le\sup_{B_r(x_0)}u\le Cr^2,
\qquad c\le Cr^{1-t}\longrightarrow0,
\]
which contradicts $c>0$. Hence $\Gamma_{\rm reg}$ is precisely the frequency-$1+t$ set.

At a frequency-two point, the polynomial characterization in
\cite[Proposition 4.4]{GRO} applies to the same zero-obstacle minimizer. Every normalized blow-up is a nonzero even weighted-harmonic quadratic polynomial with nonnegative trace.
The resulting zero-density assertion can also be verified from that polynomial conclusion. For an arbitrary sequence $r_j\downarrow0$, extract a normalized limit $P$ and set $p=P(\cdot,0)$. Even quadratic homogeneity gives
$P(x,y)=x^TAx+c y^2$. Its trace is nonnegative, so $A$ is positive semidefinite. The equation $L_bP=0$ gives
$\operatorname{tr}A+(1+b)c=0$. Consequently $A=0$ would imply $P=0$, which is impossible. Thus
\[
\{p=0\}=\ker A,\qquad |\{p=0\}\cap B_1|=0.
\]
With $a_{r_j}$ computed for the extension centered at $(x_0,0)$, uniform convergence of $u(x_0+r_j\,\cdot)/a_{r_j}$ to $p$ implies, for every $\eta>0$ and all sufficiently large $j$,
\[
B_1\cap r_j^{-1}(\Lambda-x_0)
\subset B_1\cap\{p\le\eta\}.
\]
Indeed $p>\eta$ forces the rescaled trace to be positive once the uniform error is less than $\eta/2$. Therefore
\[
\limsup_j\frac{|\Lambda\cap B_{r_j}(x_0)|}{|B_{r_j}|}
\le\frac{|B_1\cap\{p\le\eta\}|}{|B_1|}
\longrightarrow0\quad(\eta\downarrow0).
\]
Continuity from above of Lebesgue measure gives the last limit. The arbitrary-sequence argument used in Lemma~\ref{ii:lem:regular-density} gives zero density along all radii. Thus every frequency-two point belongs to $\Sigma_2$.

If $x_0\in\Sigma$, the frequency alternatives considered above leave only $1+t$ and $2$. The first is excluded by Lemma~\ref{ii:lem:regular-density}, since its contact density equals $1/2$, hence $x_0\in\Sigma_2$. The reverse inclusion is part of the definition of $\Sigma_2$, and therefore $\Sigma=\Sigma_2$.

Our consideration above gave the disjoint decomposition
$\Gamma=\Gamma_{\rm reg}\mathbin{\dot\cup}\Sigma_2$.
Relative openness of the regular set implies relative closedness of $\Sigma_2$ in $\Gamma$. Moreover, regular points are characterized by growth of $u$ and singular points by the density of $\{u=0\}$. These conditions do not involve the cutoff or the analytic lift. Since they distinguish the only two possible frequency values, the limiting frequency and the decomposition are independent of those choices.
\end{proof}

\begin{remark}\label{ii:rem:BFR}
The implication from quadratic nondegeneracy to the frequency alternatives follows the method of \cite[Proposition 5.1]{BFR}; their Proposition 5.3 identifies the corresponding regular and quadratic blow-ups. Their global hypotheses are used to obtain nondegeneracy for the obstacle problem. Proposition~\ref{ii:prop:nondeg} supplies this estimate for the mixed system through the positive nonlocal interaction. The remaining classification uses local zero-obstacle results; no direct application of the global theorem in \cite{BFR} to the cutoff-dependent potential is required.
\end{remark}

An immediate corollary presents the regular free-boundary points.
\begin{corollary}\label{ii:thm:regularset}
Near every point of $\Gamma_{\rm reg}$, the entire free boundary is a $C^{1,\alpha_*}$ hypersurface for some $\alpha_*\in(0,1)$.
\end{corollary}

\begin{proof}
Fix $x_0\in\Gamma_{\rm reg}$ and choose $R>0$ such that the minimizer from Theorem~\ref{ii:thm:zero} is defined in $\mathbb B_{2R}(x_0,0)$. For any $A>0$, define
\[
Z(X)=A^{-1}W((x_0,0)+RX),\qquad
z(x)=A^{-1}u(x_0+Rx),\qquad
\pi_Z(x)=A^{-1}R^{2t}v(x_0+Rx).
\]
Then $Z$ is bounded, even, and belongs to the local weighted energy space. The scaling calculation in Proposition~\ref{ii:prop:scaling} gives
\[
z\ge0,\quad \pi_Z\ge0,\quad z\pi_Z=0,\qquad
L_bZ=-\frac2{d_t}\pi_Z\,dx\otimes\delta_0.
\]
In particular $L_bZ=0$ outside the thin contact set, and the obstacle is identically zero and hence has the $C^{2,1}$ regularity. Also $0\in\partial\{z>0\}$ and $N_Z(0+)=1+t$. The conversion established in the proof of Theorem~\ref{ii:thm:decomposition} gives
\[
\Phi_Z(0+)=n+b+2(1+t)<n+b+4.
\]
Thus all the hypotheses of Theorem 7.7 of \cite{CSS} are satisfied.

That theorem gives a tangential orthogonal coordinate system, a neighborhood of zero, and a function $f\in C^{1,\alpha_*}$ whose graph equals the entire thin free boundary in that neighborhood. Its conclusion is a statement about
$\partial\{z>0\}$, not only about a selected subset of that boundary.
In the original coordinates the graph is, after the corresponding rotation and translation,
\[
x_n=x_{0,n}+R f\bigl((x'-x_0')/R\bigr).
\]
Its gradient is $(\nabla f)((x'-x_0')/R)$ and its local $\alpha_*$-H\"older seminorm is $R^{-\alpha_*}[\nabla f]_{C^{\alpha_*}}$. Hence it is a $C^{1,\alpha_*}$ hypersurface. Since $z(x)>0$ exactly when $u(x_0+Rx)>0$, this free boundary is precisely $\Gamma$ in the corresponding neighborhood of $x_0$.
\end{proof}
At a regular point, the homogeneity $1+t=2-s$ gives the pressure scaling factor $r^{-s}$ in~\eqref{ii:eq:scaling}. The height-normalized conormal convergence is established in~\eqref{ii:eq:blowup-flux}; the corresponding regular profile and its pressure are given in~\eqref{ii:eq:regular-trace-flux}.

\begin{theorem}\label{ii:thm:singular}
At each $x_0\in\Sigma_2$, the zero-obstacle extension has a unique nonzero quadratic polynomial blow-up under $r^{-2}$ rescaling. Its trace and extension are
\begin{align}
p_{x_0}(x)&=x^TA_{x_0}x,
\qquad A_{x_0}=A_{x_0}^T\ge0,\quad A_{x_0}\ne0,\label{ii:eq:quadratic-trace}\\
P_{x_0}(x,y)&=x^TA_{x_0}x-
\frac{\operatorname{tr}A_{x_0}}{1+b}y^2.\label{ii:eq:quadratic-extension}
\end{align}
where $\ge$ means that the matrix is symmetric positive semidefinite. In particular,
\begin{equation}\label{ii:eq:singexp}
u(x_0+x)=p_{x_0}(x)+o(|x|^2).
\end{equation}
For $0\le d\le n-1$, 
\[
\Sigma_2^d=\{x_0\in\Sigma_2:\dim\ker A_{x_0}=d\}
\]
is contained in a countable union of $d$-dimensional $C^1$ submanifolds of $D$.
\end{theorem}
\begin{proof}
The method originates in Monneau's formula for the classical obstacle problem \cite{Monneau} and its thin-obstacle extension by Garofalo--Petrosyan \cite{GP} (see also the degree-two case of \cite{GRO}) applied to our setting. Let us give the details below.

Fix $x_0\in\Sigma_2$, and write $W_{x_0}(X)=W((x_0,0)+X)$ in a fixed extension neighborhood. Let $H_{x_0}$ and $D_{x_0}$ be its height and energy, and write $N_W(x_0,r)=rD_{x_0}(r)/H_{x_0}(r)$ for the frequency at this center. Theorem~\ref{ii:thm:decomposition} gives $\kappa(x_0)=2$.
For $Z_r(X)=r^{-2}W_{x_0}(rX)$, Lemma~\ref{ii:lem:frequency-growth} and Proposition~\ref{ii:prop:nondeg} imply, for every fixed $R>0$ and all sufficiently small $r$,
\[
\sup_{\mathbb B_R}|Z_r|\le C R^2,\qquad
\sup_{B_R}Z_r(x,0)\ge c_0R^2.
\]
The constants are fixed before $r\downarrow0$. Lemma~\ref{ii:lem:weighted-compactness} and diagonal extraction therefore give, along any sequence tending to zero, a subsequence converging locally uniformly and strongly in weighted $H^1$ to a global zero-obstacle minimizer $P$. The trace lower bound passes to the limit for each $R$; thus $P\not\equiv0$ and the origin is a free-boundary point of its trace.

The same height and energy passage to the limit as in~\eqref{ii:eq:blowup-compactness} gives
$N_P(R)=\lim_{r\to0}N_W(x_0,rR)=2$ for every $R>0$.
Its height is positive by the minimizing argument at the beginning of the section. Consequently $P$ is homogeneous of degree two. The polynomial characterization of \cite[Proposition 4.4]{GRO} implies that $P$ is an even weighted-harmonic quadratic polynomial with nonnegative thin trace.

Every even homogeneous quadratic polynomial has the form
$P(x,y)=x^TAx+c y^2$, with $A=A^T$ and nonnegativity on the thin space results $A$ to be positive semidefinite. For $y>0$,
\[
|y|^{-b}L_bP
=\Delta_xP+P_{yy}+by^{-1}P_y
=2\operatorname{tr}A+2(1+b)c.
\]
Its weighted normal derivative is $2c\,y^{b+1}$ and tends to zero, so the same equation holds distributionally across $y=0$. Hence
$c=-\operatorname{tr}A/(1+b)$.
If $A=0$, then $c=0$, contrary to $P\not\equiv0$. This proves the forms in~\eqref{ii:eq:quadratic-trace}--\eqref{ii:eq:quadratic-extension} for any subsequential limit.

Now let $P$ be any even weighted-harmonic homogeneous quadratic polynomial with $p=P(\cdot,0)\ge0$ and define the Monneau  formula
\[
\mathcal M_{x_0}(r,P)
=r^{-n-b-4}\int_{\partial\mathbb B_r}
|y|^b\bigl(W_{x_0}-P\bigr)^2.
\]
Write $H_{x_0},D_{x_0}$ for the height and energy centered at $(x_0,0)$, and
$\pi_{x_0}(x)=v(x_0+x)$.
Weighted integration by parts, justified by the radial cutoff argument in Proposition~\ref{ii:prop:frequency}, gives for almost every $r$
\begin{align*}
\int_{\partial\mathbb B_r}|y|^bP\,\partial_\nu W_{x_0}
&=\int_{\mathbb B_r}|y|^b\nabla P\cdot\nabla W_{x_0}
  -\frac2{d_t}\int_{B_r}p\,\pi_{x_0}\\
&=\int_{\partial\mathbb B_r}|y|^bW_{x_0}\partial_\nu P
  -\frac2{d_t}\int_{B_r}p\,\pi_{x_0}\\
&=\frac2r\int_{\partial\mathbb B_r}|y|^bW_{x_0}P
  -\frac2{d_t}\int_{B_r}p\,\pi_{x_0}.
\end{align*}
Here the second equality uses $L_bP=0$, including its zero thin flux, and the third uses $\partial_\nu P=2P/r$.
Differentiating the polar form of $\mathcal M_{x_0}$ consequently yields
\begin{align*}
\mathcal M_{x_0}'(r,P)
&=2r^{-n-b-4}\int_{\partial\mathbb B_r}|y|^b
(W_{x_0}-P)\left(\partial_\nu W_{x_0}-\frac2rW_{x_0}\right)\\
&=2r^{-n-b-4}
\left(D_{x_0}(r)-\frac2rH_{x_0}(r)
      +\frac2{d_t}\int_{B_r}p\,\pi_{x_0}\right)\\
&=2r^{-n-b-4}
\left(\frac{H_{x_0}(r)}r\bigl(N_W(x_0,r)-2\bigr)
      +\frac2{d_t}\int_{B_r}p\,\pi_{x_0}\right)\ge0.
\end{align*}
The last inequality uses $N_W(x_0,r)\ge N_W(x_0,0+)=2$ and $p,\pi_{x_0}\ge0$.

Now choose a subsequential limit $P_{x_0}$. Along its defining radii $r_j$,
\[
\mathcal M_{x_0}(r_j,P_{x_0})
=\int_{\partial\mathbb B_1}|y|^b
\left|r_j^{-2}W_{x_0}(r_jX)-P_{x_0}(X)\right|^2\longrightarrow0.
\]
Nonnegativity and monotonicity imply
$\lim_{r\downarrow0}\mathcal M_{x_0}(r,P_{x_0})=0$.
If a different sequence has a subsequential limit $Q$, the same identity gives
\[
\int_{\partial\mathbb B_1}|y|^b|Q-P_{x_0}|^2=0.
\]
Continuity and homogeneity imply $Q=P_{x_0}$ everywhere. Since every sequence has a convergent subsequence, the entire family converges:
\[
r^{-2}W_{x_0}(r\,\cdot)\longrightarrow P_{x_0}
\quad\text{locally uniformly as }r\downarrow0.
\]
In particular,
$\sup_{|h|\le r}|u(x_0+h)-p_{x_0}(h)|=o(r^2)$.
Taking $r=|h|$ gives~\eqref{ii:eq:singexp}.

To get continuity in the center and a uniform remainder,  work in a fixed extension neighborhood, and let $E$ be a compact subset of its thin singular set. A fixed radius $R>0$ can be chosen so that $\mathbb B_{2R}(x,0)$ lies in that neighborhood for every $x\in E$. The local supremum of $W$ bounds $H_x(R)$ uniformly. The explicit constant in Lemma~\ref{ii:lem:frequency-growth}, with $\kappa=2$, therefore gives
\[
\sup_{\mathbb B_r(x,0)}|W|\le C_Er^2
\qquad(x\in E,\ 0<r<R/2).
\]
In particular the coefficients of $P_x$ are uniformly bounded on $E$.
On the finite-dimensional space of these polynomials use the norm
\[
\|P\|_*^2=\int_{\partial\mathbb B_1}|y|^bP^2.
\]
For $x_j,x\in E$ with $x_j\to x$, we have
\[
\|P_{x_j}-P_x\|_*^2
=\lim_{r\downarrow0}\mathcal M_{x_j}(r,P_x)
\le\mathcal M_{x_j}(\rho,P_x)
\]
at any fixed sufficiently small $\rho>0$. Continuity of $W$ on compact sets implies
$\mathcal M_{x_j}(\rho,P_x)\to\mathcal M_x(\rho,P_x)$.
Taking the upper limit in $j$ and then letting $\rho\downarrow0$ proves
$P_{x_j}\to P_x$ in this norm and hence in coefficient norm. In particular $x\mapsto A_x$ is continuous on $E$.
For each fixed $r$, the function $x\mapsto\mathcal M_x(r,P_x)$ is continuous on $E$. These functions are nonnegative, decrease as $r\downarrow0$, and converge pointwise to zero. Dini's theorem on a decreasing sequence of radii, followed by monotonicity between consecutive radii, gives
\[
\epsilon_E(r):=\sup_{x\in E}\mathcal M_x(r,P_x)\longrightarrow0.
\]
For $Z_{x,r}(X)=r^{-2}W((x,0)+rX)$, polar integration gives the quantitative weighted remainder
\begin{align*}
\int_{\mathbb B_2}|y|^b|Z_{x,r}-P_x|^2
&=\int_0^2\rho^{n+b+4}\mathcal M_x(r\rho,P_x)\,d\rho\\
&\le\frac{2^{n+b+5}}{n+b+5}\epsilon_E(2r).
\end{align*}
The uniform quadratic bound and Lemma~\ref{ii:lem:weighted-compactness} make the families $Z_{x,r}$ precompact uniformly on $\overline{\mathbb B_1}$. The displayed weighted $L^2$ remainder therefore implies
\[
\sup_{x\in E}\sup_{\mathbb B_1}|Z_{x,r}-P_x|\longrightarrow0.
\]
For completeness, failure of this assertion would give $x_j\in E$, $r_j\downarrow0$, and a positive lower bound for the supremum difference. After extraction, $x_j\to x$, $P_{x_j}\to P_x$, and $Z_{x_j,r_j}$ converges uniformly on $\overline{\mathbb B_1}$. The weighted $L^2$ estimate forces its limit to equal $P_x$, a contradiction.
Thus there is a nondecreasing function $\omega_E(r)\to0$ such that
\[
|u(x+h)-h^TA_xh|\le\omega_E(r)r^2
\qquad(x\in E,\ |h|\le r,\ 0<r<R/2).
\]

We conclude the proof by studying the Whitney compatibility and the manifold covering. First note that since $A_x\ge0$, the trace spine is
\[
\{\xi:\xi\cdot\nabla p_x\equiv0\}
=\{\xi:2\xi^TA_xh=0\text{ for all }h\}
=\ker A_x.
\]
Let $x,z\in E$, put $h=z-x$, and set $M_E=\sup_{x\in E}\|A_x\|<\infty$.
Because $u(z)=0$, the uniform remainder gives
\[
0\le h^TA_xh\le\omega_E(|h|)|h|^2.
\]
For a positive semidefinite matrix,
$|A_xh|^2=h^TA_x^2h\le\|A_x\|h^TA_xh$.
Consequently
\[
|2A_xh|\le2\sqrt{M_E\omega_E(|h|)}\,|h|.
\]
These estimates and continuity of $A_x$ are precisely the order-two Whitney compatibility conditions for the jets
\[
F(x)=0,\qquad \nabla F(x)=0,\qquad D^2F(x)=2A_x
\qquad(x\in E).
\]
Indeed the error in the value Taylor formula is $-h^TA_xh=o(|h|^2)$, the error in the gradient Taylor formula is $-2A_xh=o(|h|)$, and the Hessian error is $2(A_z-A_x)=o(1)$, uniformly on the compact set. Whitney's extension theorem \cite{Whitney}, applied with differentiability order two to the compact set $E$, therefore supplies a $C^2$ function $F$ with these jets.

Fix $x_0\in E\cap\Sigma_2^d$. Choose orthonormal eigenvectors
$e_1,\ldots,e_{n-d}$ of $A_{x_0}$ corresponding to its positive eigenvalues, and define the $C^1$ map
\[
G=(\partial_{e_1}F,\ldots,\partial_{e_{n-d}}F).
\]
At $x_0$, its derivative has rows $2e_i^TA_{x_0}$, which are linearly independent. The implicit function theorem implies that $G^{-1}(0)$ is a $d$-dimensional $C^1$ submanifold in a neighborhood of $x_0$. Since $\nabla F=0$ on $E$, that manifold contains $E$ in this neighborhood. This includes $d=0$, when the local zero set is a single point.

The set $\Sigma_2$ is relatively closed in $D$. Cover $D$ by countably many smaller interior balls on which a common local extension is defined, and exhaust their thin interiors by compact sets. Their intersections with $\Sigma_2$ are compact sets $E$ as above and cover $\Sigma_2$. For each such set and each $d$, second countability gives a countable subcover of the implicit-function neighborhoods. The associated manifolds give the asserted countable covering of $\Sigma_2^d$. Finally $A_x\ne0$ implies $\dim\ker A_x\le n-1$.
\end{proof}

We conclude the section by proving that there is no reaction mass on the free boundary which results the absolute continuity of the reaction. 

\begin{theorem}\label{ii:thm:no-interface-mass}
Every bounded segregated balance pair satisfies
\[
\mu(\Gamma)=0.
\]
\end{theorem}
\begin{proof}
Set $q_0=n-s$. Since $0<s<1$, one has
$n-1<q_0<n$.
By Corollary~\ref{ii:thm:regularset}, every regular point has a neighborhood in which $\Gamma$ is a $C^1$ hypersurface. Second countability provides a countable collection of these neighborhoods covering $\Gamma_{\rm reg}$. Theorem~\ref{ii:thm:singular} covers each singular set by countably many $C^1$ manifolds of dimension $d\le n-1$. The decomposition in Theorem~\ref{ii:thm:decomposition} thus covers all of $\Gamma$ by countably many such manifolds.

To verify their $\mathcal H^{q_0}$ nullity, consider a $C^1$ parametrization of a $d$-dimensional manifold and restrict its parameter domain to a compact cube on which its derivative is bounded by $L$. Subdivision into cubes of side $\delta$ uses at most $C\delta^{-d}$ cubes. Each image has diameter at most $C L\delta$, and hence the sum of the $q_0$th powers of these diameters is at most
\[
C\delta^{-d}(CL\delta)^{q_0}\le C_L\delta^{q_0-d}\longrightarrow0.
\]
Thus the image of the compact cube has zero $\mathcal H^{q_0}$ measure. A countable exhaustion by such charts proves the same for the manifold. For $d=0$, each chart is a singleton and the assertion follows directly because $q_0>0$.
Countable subadditivity now gives
\[
\mathcal H^{q_0}(\Gamma)=0.
\]

Now, fix $K\Subset D$ and a compact neighborhood $K'\Subset D$ of $K$. Corollary~\ref{ii:cor:mass} gives constants $C_{K'}$ and $r_{K'}>0$ such that
\[
\mu(B_r(x))\le C_{K'}r^{n-s}=C_{K'}r^{q_0}
\qquad(x\in K',\ 0<r<r_{K'}).
\]
Given $\varepsilon>0$, the Hausdorff nullity permits a countable cover of $\Gamma\cap K$ by balls $B_{r_j}(x_j)$, centered on $\Gamma\cap K$, with
\[
0<r_j<\min\{r_{K'},\tfrac12\dist(K,\partial K')\},
\qquad \sum_j r_j^{q_0}<\varepsilon.
\]
Centers may be chosen on the covered set by replacing each intersecting covering ball with a ball of twice its radius and adjusting the initial Hausdorff sum by $2^{q_0}$. Countable subadditivity of $\mu$ gives
\[
\mu(\Gamma\cap K)
\le\sum_j\mu(B_{r_j}(x_j))
\le C_{K'}\sum_jr_j^{q_0}
<C_{K'}\varepsilon.
\]
Letting $\varepsilon\downarrow0$ proves $\mu(\Gamma\cap K)=0$. An increasing compact exhaustion of $D$ then gives $\mu(\Gamma)=0$.
\end{proof}

\begin{remark}
The measure conclusion also has an independent justification. Since
Theorem~\ref{ii:thm:zero} gives an exact local zero-obstacle minimizer,
\cite[Theorem~1.1]{FS} yields $\mathcal H^{n-1}(\Gamma\cap K)<\infty$ for
every $K\Subset D$ (see Remark~\ref{rem:FS}). As $n-s>n-1$, it follows that
$\mathcal H^{n-s}(\Gamma)=0$, and the ball estimate of Corollary~\ref{ii:cor:mass} gives
$\mu(\Gamma)=0$ by the covering argument above. This route establishes the
measure conclusion independently of the growth characterization in
Theorem~\ref{ii:thm:decomposition}.
\end{remark}

\begin{remark}\label{rem:FS}
The local function $W$ of Theorem~\ref{ii:thm:zero} is an even minimizer of the weighted
energy with nonnegative thin trace, hence a solution of the thin obstacle
problem studied by Focardi and Spadaro~\cite{FS}, with weight $|y|^b$. In
their notation $a=b=2s-1$, and their fractional parameter $(1-a)/2$ equals
our $t=1-s$; in particular their regular frequency $1+(1-a)/2$ is our
$2-s$. Covering $\Gamma\cap K$, $K\Subset D$, by finitely many thin balls
on which a common extension is defined, \cite[Theorem~1.1]{FS} yields
\[
\mathcal L^{n+1}\big(\mathcal T_r(\Gamma\cap K)\big)\le C_K\, r^2
\qquad (0<r<r_K),
\]
where $\mathcal T_r$ denotes the $r$-neighbourhood in $\mathbb R^{n+1}$.
Since $\mathcal T_r(\Gamma\cap K)$ contains
$\{x:\operatorname{dist}(x,\Gamma\cap K)<r/2\}\times(-r/2,r/2)$, this gives
the thin tubular estimate
\[
\big|\{x\in\mathbb R^n:\operatorname{dist}(x,\Gamma\cap K)<\rho\}\big|
\le C_K\,\rho \qquad (0<\rho<r_K/2),
\]
and in particular $\mathcal H^{n-1}(\Gamma\cap K)<\infty$.

For the general thin obstacle problem, \cite[Theorem~1.3]{FS} classifies
the frequencies as $2m$, $2m-1+t$ or $2m+2t$, $m\ge1$, only outside a set
of Hausdorff dimension at most $n-2$, and obtains uniqueness of blow-ups at
frequencies $2m$ and $2m-1+t$ only $\mathcal H^{n-1}$-almost everywhere;
free-boundary points of none of these types may occur. In the mixed
system, the quadratic nondegeneracy of Proposition~\ref{ii:prop:nondeg}, which has no
counterpart for the general thin obstacle problem, excludes every frequency
other than $2-s$ and $2$ at every free-boundary point
(Theorem~\ref{ii:thm:decomposition}). Thus the decomposition $\Gamma=\Gamma_{\rm reg}\,\dot\cup\,\Sigma_2$
and the uniqueness of quadratic blow-ups (Theorem~\ref{ii:thm:singular}) hold pointwise, with
no exceptional set, while \cite{FS} supplies the quantitative bound on the
size of $\Gamma$ that the covering argument of Theorem~\ref{ii:thm:no-interface-mass} does not give.
\end{remark}

\begin{corollary}\label{ii:cor:absolute-continuity}
The reaction measure of every bounded segregated balance pair is absolutely continuous with respect to Lebesgue measure in $D$. More precisely,
\begin{equation}\label{ii:eq:absolute-continuity}
\mu=\rho\,dx\text{ in }D,\qquad \rho\in L^1_{\rm loc}(D),
\end{equation}
where one may choose
\begin{equation}\label{ii:eq:global-phase-density}
\rho(x)=
\begin{cases}
\displaystyle c_{n,s}\int_{\R^n}\frac{v(z)}{|x-z|^{n+2s}}\,dz,&x\in\Omega_u,\\[6pt]
0,&x\in D\setminus\Omega_u.
\end{cases}
\end{equation}
\end{corollary}
\begin{proof}
Continuity and nonnegativity of $u$ give the disjoint partition
\[
D=\Omega_u\mathbin{\dot\cup}\operatorname{int}_D\Lambda
  \mathbin{\dot\cup}\Gamma.
\]
On $\Omega_u$, Proposition~\ref{ii:prop:phases} gives
$\mu=F\,dx$, where
\[
F(x)=c_{n,s}\int_{\R^n}\frac{v(z)}{|x-z|^{n+2s}}\,dz.
\]
At each such point the integral is finite, and $F$ is smooth locally in $\Omega_u$. On $\operatorname{int}_D\Lambda$, the function $u$ is identically zero, so $\Delta u=0$ there as a distribution and hence $\mu=0$ there as a Radon measure.
Define $\rho=F$ on $\Omega_u$ and $\rho=0$ on its complement. This is a nonnegative Borel function. For a compact set $K\Subset D$, let
\[
K_m=\{x\in K:\dist(x,\R^n\setminus\Omega_u)\ge1/m\}.
\]
Then $K_m\uparrow K\cap\Omega_u$. The local phase identity and monotone convergence imply
\[
\int_K\rho\,dx
=\lim_{m\to\infty}\int_{K_m}F\,dx
=\lim_{m\to\infty}\mu(K_m)
=\mu(K\cap\Omega_u)\le\mu(K)<\infty.
\]
Thus $\rho\in L^1_{\rm loc}(D)$, including across the free boundary.

For every relatively compact Borel set $A\subset D$, the partition and the phase identities give
\[
\mu(A)=\mu(A\cap\Omega_u)
       +\mu(A\cap\operatorname{int}_D\Lambda)
       +\mu(A\cap\Gamma)
       =\int_A\rho\,dx+\mu(A\cap\Gamma).
\]
Consequently, as Radon measures in $D$,
\[
\mu=\rho\,dx+\mu\!\restriction_\Gamma,
\qquad
(\mu\!\restriction_\Gamma)(A):=\mu(A\cap\Gamma).
\]
Theorem~\ref{ii:thm:no-interface-mass} gives $\mu(\Gamma)=0$. Since $\mu$ is nonnegative, its restriction to $\Gamma$ is the zero measure. Hence
\[
\mu(A)=\int_A\rho\,dx
\]
for every relatively compact Borel set $A\subset D$. An increasing compact exhaustion of $D$ extends this identity to every Borel set $A\subset D$. In particular, $|A|=0$ implies $\mu(A)=0$, which proves absolute continuity and~\eqref{ii:eq:absolute-continuity}--\eqref{ii:eq:global-phase-density}.
\end{proof}

\begin{remark}\label{ii:rem:density-scope}
The argument requires only a countable manifold covering and the reaction growth estimate. By itself it gives neither local finiteness of $\mathcal H^{n-1}(\Gamma)$ nor a tubular bound; these follow from \cite{FS}, see Remark~\ref{rem:FS}.
\end{remark}

\section{Uniqueness under boundary hypotheses}\label{sec:uniqueness}

This section establishes uniqueness of segregated limit pairs for prescribed boundary and exterior
data under certain energy and integrability hypotheses. The proof combines the opposite
ordering imposed by segregation with contraction properties of the local and fractional Dirichlet
operators. Corollary~\ref{ii:cor:absolute-continuity} gives an $L^1_{\rm loc}$ reaction density for every bounded segregated balance pair. The comparison below requires its global integrability and prescribed energy traces. Finite reaction mass in a boundary collar is sufficient; separation of the interface from the fixed boundary is one condition implying it. No interior interface geometry is assumed, and the candidate pairs may have distinct positivity sets. Having this discussion in mind, we see that the proof of Theorem~\ref{thm:main-uniqueness} is essentially obtained by proving Theorems ~\ref{uniq:thm:L1}, ~\ref{uniq:thm:collar} and ~\ref{uniq:thm:interior-interface} below.

\subsection{The Dirichlet operators and an \texorpdfstring{$L^1$}{L1} comparison}
Throughout this subsection, $D$ is a bounded $C^2$ domain. The smoothness assumption concerns only the fixed boundary $\partial D$. Let $\mathsf A_{D,2}$ and $\mathsf B_{D,2}$ be the nonnegative self-adjoint operators on $L^2(D)$ associated respectively with the closed forms
\[
\mathcal E_A(w,\phi)=\int_D\nabla w\cdot\nabla\phi,
\quad \mathcal V_A=H_0^1(D),
\qquad
\mathcal E_B(z,\phi)=\E(z,\phi),
\quad \mathcal V_B=X_s(D).
\]
Functions in $X_s(D)$ are extended by zero to $D^c$. Thus $\mathsf B_{D,2}$ is the zero-exterior integral fractional Laplacian, rather than a spectral fractional power of $\mathsf A_{D,2}$. Both forms are symmetric Markov forms. Their semigroups extend consistently to strongly continuous positive contraction semigroups $S_D(\tau)$ and $T_D(\tau)$ on $L^1(D)$; see \cite[Chapters 2--3]{Ouhabaz}. Denote their positive generators by $\mathsf A_D$ and $\mathsf B_D$. In particular,
\begin{equation}\label{uniq:eq:generator}
\mathcal D(\mathsf A_D)=\left\{w\in L^1(D):
\lim_{\tau\downarrow0}\frac{w-S_D(\tau)w}{\tau}
\text{ exists in }L^1(D)\right\},
\end{equation}
and the limit is $\mathsf A_Dw$; the analogous definition uses $T_D$ for $\mathsf B_D$. The symbol $\mathcal D(\mathsf A_D)$ denotes now an operator domain, not a space of test functions.

Choose $R>0$ such that $D\subset B_R$. Define the exterior killing coefficient
\begin{equation}\label{uniq:eq:killing}
k_D(x)=c_{n,s}\int_{D^c}\frac{dy}{|x-y|^{n+2s}},
\qquad
\kappa_R=\frac{c_{n,s}|\mathbb S^{n-1}|}{2s(2R)^{2s}}>0.
\end{equation}
For $x\in D$, every $y$ with $|y-x|>2R$ lies in $D^c$, so $k_D(x)\ge\kappa_R$. The zero extension gives
\begin{equation}\label{uniq:eq:form-decomposition}
\E(z)=\frac{c_{n,s}}2\iint_{D\times D}
\frac{|z(x)-z(y)|^2}{|x-y|^{n+2s}}\,dx\,dy
+\int_D k_D(x)|z(x)|^2\,dx.
\end{equation}
Consequently $\mathcal E_B-\kappa_R\langle\cdot,\cdot\rangle_{L^2(D)}$ is again a closed Markov form: its killing coefficient is $k_D-\kappa_R\ge0$. The semigroup bounds are therefore
\begin{equation}\label{uniq:eq:contractions}
\|S_D(\tau)w\|_1\le\|w\|_1,
\qquad
\|T_D(\tau)z\|_1\le e^{-\kappa_R\tau}\|z\|_1.
\end{equation}

For $r\in\R$, set
\[
\operatorname{Sign}(r)=
\begin{cases}\{1\},&r>0,\\[-2pt]
[-1,1],&r=0,\\[-2pt]
\{-1\},&r<0.
\end{cases}
\]
The single-valued function $\operatorname{sgn}$ has value zero at the origin. A measurable selection $\xi\in\operatorname{Sign}(w)$ means $\xi(x)\in\operatorname{Sign}(w(x))$ almost everywhere.

\begin{lemma}\label{uniq:lem:sign}
For every $w\in\mathcal D(\mathsf A_D)$, $z\in\mathcal D(\mathsf B_D)$, and measurable selections $\xi\in\operatorname{Sign}(w)$, $\eta\in\operatorname{Sign}(z)$,
\begin{equation}\label{uniq:eq:sign}
\int_D\xi\,\mathsf A_Dw\ge0,
\qquad
\int_D\eta\,\mathsf B_Dz\ge\kappa_R\|z\|_{L^1(D)}.
\end{equation}
\end{lemma}
\begin{proof}
These inequalities are the usual $L^1$ accretivity consequence of the semigroup contractions~\eqref{uniq:eq:contractions}; the operator-theoretic input is the Markov semigroup theory in \cite[Chapters 2--3]{Ouhabaz}. The argument for arbitrary measurable sign selections is as follows.
Since $|\xi|\le1$ and $\xi w=|w|$,
\[
\int_D\xi\bigl(w-S_D(\tau)w\bigr)
\ge\|w\|_1-\|S_D(\tau)w\|_1\ge0.
\]
Divide by $\tau$ and use the $L^1$ limit in~\eqref{uniq:eq:generator}. The same calculation for $T_D$ gives
\[
\int_D\eta\bigl(z-T_D(\tau)z\bigr)
\ge(1-e^{-\kappa_R\tau})\|z\|_1.
\]
Division by $\tau$ and passage to the limit prove the second inequality. The inequalities hold for every measurable selection on the zero sets and follow directly from the generator limits.
\end{proof}

\begin{lemma}\label{uniq:lem:domain}
Let $\mathsf L_2$ be either of the above form operators, with energy domain $\mathcal V$ and bilinear form $\mathcal F$, and let $\mathsf L$ be its $L^1$ realization. Suppose $z\in\mathcal V\cap L^\infty(D)$ satisfies $-\Delta z=f$ in the local case, or $\Ls z=f$ in the fractional case, distributionally in $D$, where $f\in L^1(D)$. In the fractional case the distribution is computed using the zero extension. Then
\[
z\in\mathcal D(\mathsf L),\qquad \mathsf Lz=f.
\]
\end{lemma}
\begin{proof}
For a bounded $C^2$ domain, $C_c^\infty(D)$ is dense both in $H_0^1(D)$ and in $X_s(D)$ in the respective energy norms. In the fractional case this density can be obtained by a finite boundary-chart construction: flatten the boundary, translate the zero extension a positive distance into the flattened half-space, and mollify at a smaller scale. Smooth changes of coordinates act continuously on $H^s$, and translations and mollification converge in $H^s(\R^n)$. A partition of unity and the usual interior approximation give compactly supported smooth approximants.

Let $\phi\in\mathcal V\cap L^\infty(D)$ and choose energy approximants $\psi_j\in C_c^\infty(D)$. After extraction they converge almost everywhere. Choose a smooth bounded function $T:\R\to\R$ with $T(0)=0$, bounded derivative, and $T(r)=r$ for $|r|\le\|\phi\|_\infty$. Then $\phi_j=T(\psi_j)\in C_c^\infty(D)$, $\sup_j\|\phi_j\|_\infty<\infty$, and $\phi_j\to\phi$ almost everywhere and in energy.

The last convergence follows from continuity of Lipschitz composition in these Sobolev spaces. Explicitly, in $H^1$ the identity $\nabla T(\psi_j)=T'(\psi_j)\nabla\psi_j$ and dominated convergence give the result. For $H^s$, extract $\sum_j\|\psi_j-\phi\|_{H^s}<\infty$. The difference quotients
\[
\frac{T(\psi_j(x))-T(\psi_j(y))}{|x-y|^{n/2+s}}
\]
converge almost everywhere and are bounded by a single $L^2(\R^{2n})$ function, use for instance the Lipschitz constant of $T$ and the sum of the $L^2$ difference quotients of $\psi_j-\phi$, together with that of $\phi$. Dominated convergence proves convergence of the seminorms of the differences. The $L^2$ convergence is immediate from the Lipschitz property. This constructs the required bounded approximating subsequence.

The distributional equation holds for $\phi_j$. Energy convergence on the left and dominated convergence against $f\in L^1(D)$ on the right give
\begin{equation}\label{uniq:eq:bounded-test}
\mathcal F(z,\phi)=\int_Df\phi
\qquad(\phi\in\mathcal V\cap L^\infty(D)).
\end{equation}

Now let $k\in L^\infty(D)$. Since $D$ has finite measure, $k\in L^2(D)$. The function
$\phi=(I+\mathsf L_2)^{-1}k$ belongs to $\mathcal V$ and satisfies $\|\phi\|_\infty\le\|k\|_\infty$ by the Markov resolvent property. Its weak equation, tested with $z\in\mathcal V$, is
\[
\int_Dzk=\int_Dz\phi+\mathcal F(z,\phi).
\]
Using~\eqref{uniq:eq:bounded-test} gives
\[
\int_Dzk=\int_D(z+f)(I+\mathsf L_2)^{-1}k.
\]
Let $R_1=(I+\mathsf L)^{-1}$. Consistency of the $L^2$ and $L^\infty$ resolvents and symmetry on $L^2$ imply
\[
\int_D R_1(z+f)k=\int_D(z+f)(I+\mathsf L_2)^{-1}k.
\]
This equality follows first for $L^1\cap L^2$ data and then by $L^1$ approximation and the $L^\infty$ contraction of the dual resolvent. Thus $z=R_1(z+f)$ in $L^1(D)$, since $k$ is arbitrary in $L^\infty(D)$. The range of $R_1$ is $\mathcal D(\mathsf L)$, so $z\in\mathcal D(\mathsf L)$ and $\mathsf Lz=f$.
\end{proof}

The next theorem provides $L^1$-uniqueness with the original data.
\begin{theorem}\label{uniq:thm:L1}
Let $D$ be bounded and $C^2$, and fix $H\in C^2(\overline D)$ and $G\in C_c^\infty(\R^n)$. There is at most one bounded segregated balance pair satisfying
\begin{equation}\label{uniq:eq:energy-data}
u-H\in H_0^1(D),\qquad v-G\in X_s(D),
\end{equation}
whose reaction measure is $\mu=\rho\,dx$ with $\rho\in L^1(D)$.
\end{theorem}
\begin{proof}
The equations for the bounded zero-data functions are
\[
\mathsf A_D(u-H)=-\rho+\Delta H,
\qquad
\mathsf B_D(v-G)=-\rho-\Ls G.
\]
Both right-hand sides belong to $L^1(D)$. Lemma~\ref{uniq:lem:domain} justifies these identities in the $L^1$ generator domains.

Let $(u_1,v_1)$ and $(u_2,v_2)$ be two such pairs, with reaction densities $\rho_1,\rho_2$, and set
\[
a=u_1-u_2,\qquad z=v_1-v_2.
\]
The common boundary data give $a\in\mathcal D(\mathsf A_D)\cap H_0^1(D)$ and $z\in\mathcal D(\mathsf B_D)\cap X_s(D)$. Subtracting the balance equations gives
\begin{equation}\label{uniq:eq:balance-difference}
\mathsf A_Da=\rho_2-\rho_1=\mathsf B_Dz
\quad\text{in }L^1(D).
\end{equation}
Nonnegativity and segregation imply
\begin{equation}\label{uniq:eq:opposite-signs}
az=(u_1-u_2)(v_1-v_2)=-u_1v_2-u_2v_1\le0.
\end{equation}
Set $\xi=\operatorname{sgn}(a-z)$. If $a>0$, then $z\le0$ and $\xi=1$; if $a<0$, then $z\ge0$ and $\xi=-1$. On $\{a=0\}$, $\xi\in[-1,1]=\operatorname{Sign}(0)$, thus $\xi\in\operatorname{Sign}(a)$. Interchanging the roles of $a$ and $z$ gives $-\xi\in\operatorname{Sign}(z)$, including both zero sets. The sign inequalities yield the quantitative estimate
\[
\kappa_R\|z\|_1
\le\int_D\xi\mathsf A_Da+\int_D(-\xi)\mathsf B_Dz
=\int_D\xi(\mathsf A_Da-\mathsf B_Dz)
\le\|\mathsf A_Da-\mathsf B_Dz\|_1.
\]
Equation~\eqref{uniq:eq:balance-difference} makes its last member zero, thus $z=0$. Equation~\eqref{uniq:eq:balance-difference} also gives $-\Delta a=0$ distributionally. Since $a\in H_0^1(D)$, density extends its weak equation to the test function $a$, yielding $\int_D|\nabla a|^2=0$. Poincar\'e's inequality gives $a=0$. The exterior difference of the two $v$ components already vanishes by the common datum, so the two pairs coincide in their full prescribed class.
\end{proof}

\begin{remark}\label{uniq:rem:compatibility}
Any bounded segregated pair satisfying~\eqref{uniq:eq:energy-data} necessarily has $HG=0$ on $\partial D$ which infers the compatibility of the boundary traces. Indeed, $u\in H^1(D)$ and $v\in H^s(D)$ with $s>1/2$ have $L^2$ traces. In boundary coordinates their restrictions to interior parallel surfaces converge in $L^2$ to $H$ and $G$. Along surfaces on which the almost-everywhere identity $uv=0$ holds, Cauchy--Schwarz gives convergence of the products in $L^1$ to $HG$. Thus $HG=0$ almost everywhere on $\partial D$, and continuity of $H,G$ gives the pointwise identity. This is a necessary condition for the uniqueness class to be nonempty.
\end{remark}

\begin{remark}\label{uniq:rem:scope}
The comparison permits distinct interfaces. Smooth lifts $H,G$ are sufficient but are not required by the comparison itself. It suffices that the zero-data differences belong to the two $L^1$ generator domains and that a local harmonic difference with zero boundary data vanishes. The interior distributional equations alone do not imply the sign inequalities. In particular, the global energy conditions~\eqref{uniq:eq:energy-data} are additional hypotheses, not consequences of Theorem~\ref{thm:compact} as stated.
\end{remark}

\subsection{Boundary mass and uniqueness}
The absolute continuity in Corollary~\ref{ii:cor:absolute-continuity} is local. On a bounded domain, the remaining integrability issue concerns only the fixed boundary. The next Theorem shows uniqueness with finite reaction mass in a boundary collar.

\begin{theorem}\label{uniq:thm:collar}
Let $D,H,G$ be as in Theorem~\ref{uniq:thm:L1}. There is at most one bounded segregated balance pair satisfying~\eqref{uniq:eq:energy-data} and, for some $r_b>0$,
\begin{equation}\label{uniq:eq:collar-mass}
\mu(\{x\in D:d_D(x)<r_b\})<\infty.
\end{equation}
The collar widths and mass bounds may differ between candidates. No assumption is imposed on the interior geometry of their interfaces.
\end{theorem}
\begin{proof}
Corollary~\ref{ii:cor:absolute-continuity} gives $\mu=\rho\,dx$ with $\rho\in L^1_{\rm loc}(D)$. The set $\{x\in D:d_D(x)\ge r_b/2\}$ is compactly contained in $D$, so its reaction mass is finite. Together with~\eqref{uniq:eq:collar-mass}, this gives $\rho\in L^1(D)$. Theorem~\ref{uniq:thm:L1} proves uniqueness.
\end{proof}

Separation of the interface from the fixed boundary (a collar without free boundary) implies~\eqref{uniq:eq:collar-mass}, as follows.

\begin{lemma}\label{uniq:lem:boundary}
Let $(u,v)$ satisfy the hypotheses on $D,H,G$ and the energy data in Theorem~\ref{uniq:thm:L1}. Suppose $\Gamma\Subset D$. There is $r_b>0$ such that in $\{d_D<r_b\}$ the reaction has a density satisfying
\begin{equation}\label{uniq:eq:boundary-density}
0\le\rho(x)\le C\bigl(1+d_D(x)^{1-2s}\bigr).
\end{equation}
In particular, the reaction is integrable in that collar.
\end{lemma}
\begin{proof}
Choose $r_b>0$ so small that the collar $\{0<d_D<4r_b\}$ is disjoint from $\Gamma$ and is parametrized by the inward normal coordinates of $\partial D$. The compact $C^2$ boundary has finitely many connected components and admits a uniform tubular radius. Each connected collar component $C$ is either contained in $\Omega_u$ or disjoint from it: $\Omega_u\cap C$ is relatively open, and its relative boundary is empty because $C\cap\Gamma=\varnothing$. Connectedness proves the assertion. In the second case $u=0$ on $C$, so $\mu=0$. In the first case $v=0$ on $C$ and $\rho=F$ there.

On a boundary component adjacent to a collar where $v=0$, the global condition $v-G\in X_s(D)$ gives $v\in H^s(\R^n)$, since $G$ is smooth and compactly supported. For $s>1/2$, the interior and exterior traces of this global Sobolev function coincide. The interior trace is zero, and the exterior trace is that of $G$. Thus $G=0$ on that boundary component, first almost everywhere and then everywhere by continuity.

Taking $r_b$ smaller initially if necessary, choose $r_b<r_0<2r_b$ so that, for $x$ in a positive-$u$ component with $d_D(x)<r_b$, every interior point $y$ with $|x-y|<r_0$ belongs to the same original collar component. Such a choice follows from the uniform tubular radius and separation of the finitely many boundary components; moreover $d_D(y)<3r_b$. These interior points have $v(y)=0$. If instead $y\in D^c$ and $|x-y|<r_0$, its nearest boundary point lies on the adjacent component where $G=0$. Hence
\[
0\le v(y)=G(y)\le\|\nabla G\|_\infty\operatorname{dist}(y,\partial D)
\le\|\nabla G\|_\infty|x-y|.
\]
The last inequality follows because the segment from $x\in D$ to $y\in D^c$ meets $\partial D$.

Split the integral in~\eqref{ii:eq:arrival} at distance $r_0$. Its far part is at most $CMr_0^{-2s}$. In the near part only exterior points contribute, and these satisfy $|x-y|\ge d_D(x)$. Thus
\[
\rho(x)\le CMr_0^{-2s}
+C\|\nabla G\|_\infty\int_{d_D(x)}^{r_0}\tau^{-2s}\,d\tau
\le C\bigl(1+d_D(x)^{1-2s}\bigr).
\]
On the remaining collar components the density is zero. Finally, the normal-coordinate Jacobian is bounded above and below for small $r_b$, so
\[
\int_{\{d_D<r_b\}}\rho\,dx
\le C\mathcal H^{n-1}(\partial D)
\left(r_b+\frac{r_b^{2-2s}}{2-2s}\right)<\infty.
\]
This proves the collar estimate and its integrability.
\end{proof}
Lemma~\ref{uniq:lem:boundary} verifies the collar condition in Theorem~\ref{uniq:thm:collar} thus uniqueness for interfaces separated from the fixed boundary is obtained:
\begin{theorem}\label{uniq:thm:interior-interface}
Let $D\subset\R^n$ be bounded and $C^2$, $H\in C^2(\overline D)$, and $G\in C_c^\infty(\R^n)$. There is at most one bounded segregated balance pair satisfying~\eqref{uniq:eq:energy-data} and $\Gamma\Subset D$. The candidate interfaces need not coincide. No regularity or quantitative measure condition on $\Gamma$ is assumed.
\end{theorem}

\begin{remark}
The condition $\Gamma\Subset D$ is sufficient for the collar estimate; it is not required by the comparison. Interfaces meeting $\partial D$ are permitted in Theorem~\ref{uniq:thm:collar} whenever their reaction mass in a collar is finite. Neither the local free-boundary decomposition nor interior compactness establishes this mass bound or preservation of the global energy traces.
\end{remark}

\begin{proposition}\label{uniq:prop:components}
Under the assumptions of Theorem~\ref{uniq:thm:interior-interface}, each connected component $S$ of $\partial D$ satisfies
\[
H|_S\equiv0\quad\text{or}\quad G|_S\equiv0.
\]
If $\partial D$ is connected, this restriction holds on the whole boundary. If $H|_{\partial D}\equiv0$, then $u\equiv0$ in $D$.
\end{proposition}
\begin{proof}
The normal collar adjacent to $S$ is connected and does not meet $\Gamma$. By the argument of Lemma~\ref{uniq:lem:boundary}, either $u=0$ throughout that collar or $u>0$ throughout it. In the first case the Sobolev trace of $u$ is zero, so $H|_S=0$. In the second case segregation gives $v=0$ there, and equality of the interior and exterior $H^s$ traces gives $G|_S=0$.

If $H=0$ on all of $\partial D$, then $u\in H_0^1(D)$ and $\Delta u=\mu\ge0$ distributionally. Approximation by nonnegative compactly supported tests extends the subharmonicity inequality to $u\ge0$ itself, giving $\int_D|\nabla u|^2\le0$. Hence $u=0$.
\end{proof}
Thus a compact interior interface with connected fixed boundary imposes one-sided boundary traces. The identity $G|_{\partial D}=0$ does not imply that the nonlocal exterior datum vanishes on $D^c$.

The next construction provides an annular pair with two nonzero components.
\begin{proposition}\label{uniq:prop:annulus}
Fix $0<r_-<R<r_+$ and let $D=\{r_-<|x|<r_+\}$. There exist nonnegative smooth data $H\in C^2(\overline D)$ and $G\in C_c^\infty(\R^n)$ for which the uniqueness class of Theorem~\ref{uniq:thm:interior-interface} contains a pair satisfying
\[
\Omega_u=\{r_-<|x|<R\},\qquad
\Omega_v=\{R<|x|<r_+\},\qquad
\Gamma=\{|x|=R\}.
\]
The trace of $H$ is positive on $\{|x|=r_-\}$ and zero on $\{|x|=r_+\}$; the trace of $G$ has the opposite properties.
\end{proposition}
\begin{proof}
Choose $0<\delta<r_+-R$ and a radial function $G\in C_c^\infty(\R^n)$ such that $G\ge0$, $G=0$ on $\overline{B_{R+\delta}}$, and $G>0$ on a neighborhood of $\{|x|=r_+\}$. Put $A_R=\{R<|x|<r_+\}$. The coercive energy problem has a unique solution
\[
v-G\in X_s(A_R),\qquad \Ls v=0\ \text{in }A_R.
\]
Testing the negative part and the excess above $\|G\|_\infty$ gives $0\le v\le\|G\|_\infty$. Rotational invariance and uniqueness imply that $v$ is radial. Moreover $v>0$ in $A_R$: interior fractional regularity gives a pointwise equation, and at an interior zero the integral defining $\Ls v$ would be strictly negative because $G$ is positive on an exterior open set. By construction $v=0$ on $\overline{B_R}$.

Write $z=v-G$. Then $z=0$ on $A_R^c$ and $\Ls z=f:=-\Ls G\in L^\infty(A_R)$. The boundary barrier of \cite[Lemma 2.6]{RS} is a nonnegative radial function $\Phi$ with
\[
\Phi=0\text{ in }B_1,\quad \Ls\Phi\ge1\text{ in }B_4\setminus\overline{B_1},
\quad \Phi\ge1\text{ in }B_4^c,\quad
\Phi(x)\le C(|x|-1)^s\text{ near }\partial B_1.
\]
Let $B_\varrho(c)$ be a fixed-radius exterior ball tangent to $\partial A_R$ at $x_*$, and set $w(x)=K\Phi((x-c)/\varrho)$. Choose
\[
K\ge\|z\|_\infty,\qquad K\varrho^{-2s}\ge\|f\|_\infty.
\]
On $A_R\cap B_{4\varrho}(c)$ one has $\Ls w\ge|f|$. On its complement $w\ge\pm z$: outside $B_{4\varrho}(c)$ this follows from the choice of $K$, and on $A_R^c$ it follows from $z=0$. The weak comparison principle gives $|z|\le w$. At a point $x=x_*+d\nu$ on the inward normal, $|x-c|=\varrho+d$. Uniform exterior balls and boundedness away from the boundary therefore give
\begin{equation}\label{uniq:eq:annular-barrier}
|z(x)|\le C\dist(x,\partial A_R)^s\quad(x\in A_R).
\end{equation}
The global boundary estimate in \cite[Proposition 1.1]{RS} also gives $z\in C^s(\R^n)$; all its hypotheses hold because $A_R$ is smooth and bounded, $z$ has zero exterior values, and $f$ is bounded. Thus $v\in C^s(\R^n)$. Since $G$ vanishes near $\partial B_R$,~\eqref{uniq:eq:annular-barrier} implies $v(x)\le C(|x|-R)^s$ for $|x|>R$ close to $R$.

To consider the local component,  for $r_-<r<R$, define
\[
F(r)=c_{n,s}\int_{\R^n}\frac{v(y)}{|re_1-y|^{n+2s}}\,dy,
\]
where $e_1$ is any fixed unit vector. Radial symmetry makes this definition independent of its choice. The integral is positive and smooth for $r<R$. Since $v(re_1)=0$ and $v\in C^s(\R^n)$, with $d=R-r$ one has
\[
0<F(r)\le C\int_{|y-re_1|\ge d}|y-re_1|^{-n-s}\,dy
\le C d^{-s}.
\]
Consequently $F\in L^1((r_-,R),r^{n-1}dr)$. Define
\begin{equation}\label{uniq:eq:annular-u}
u(r)=\begin{cases}
\displaystyle\int_r^R\xi^{1-n}\int_\xi^R\tau^{n-1}F(\tau)\,d\tau\,d\xi,
&r_-<r<R,\\[4pt]
0,&R\le r<r_+.
\end{cases}
\end{equation}
For $r<R$,
\[
u'(r)=-r^{1-n}\int_r^R\tau^{n-1}F(\tau)\,d\tau,
\qquad (r^{n-1}u'(r))'=r^{n-1}F(r).
\]
In particular, $u>0$ for $r<R$, $u'(R-)=0$, and
\[
|u'(r)|\le C(R-r)^{1-s},\qquad
0\le u(r)\le C(R-r)^{2-s}.
\]
Thus $u\in H^1(D)$ is bounded, and integration by parts across the sphere gives
\begin{equation}\label{uniq:eq:annular-local}
\Delta u=F(|x|)\mathbf1_{\{r_-<|x|<R\}}\,dx=:\rho\,dx,
\qquad \rho\in L^1(D).
\end{equation}
There is no surface term because the two normal derivatives at $r=R$ are zero.

Finally, for the fractional equation across the interface, notice that away from $S_R=\{|x|=R\}$, the defining Dirichlet problem and the separated-support formula imply $\Ls v=-\rho$. It remains to exclude a distribution supported on $S_R$. Let $\phi\in C_c^\infty(D)$ and choose $\chi_h\in C_c^\infty(D)$ equal to one in the $h$-neighborhood of $S_R$, supported in its $2h$-neighborhood, and satisfying $\|\nabla\chi_h\|_\infty\le C/h$. Put $\psi_h=\phi\chi_h$. Its support has measure at most $Ch$, and
\[
|\psi_h(x)-\psi_h(y)|\le C\min\{1,|x-y|/h\}.
\]
Using symmetry of the energy integral and the global $C^s$ estimate of $v$ gives
\begin{align*}
|\E(v,\psi_h)|
&\le C|\supp\psi_h|\int_0^\infty
q^{s}\min\{1,q/h\}q^{-1-2s}\,dq\\
&\le Ch\left(h^{-1}\int_0^h q^{-s}\,dq
+\int_h^\infty q^{-1-s}\,dq\right)
\le Ch^{1-s}\longrightarrow0.
\end{align*}
The test function $\phi(1-\chi_h)$ is supported away from $S_R$, so
\[
\E(v,\phi(1-\chi_h))=-\int_D\rho\phi(1-\chi_h).
\]
Letting $h\downarrow0$ and using $\rho\in L^1(D)$ proves $\Ls v=-\rho$ throughout $D$. Together with~\eqref{uniq:eq:annular-local} and $uv=0$, this proves the balance equations.

For the boundary data and membership in the class, set $A=u(r_-)>0$, with the continuous boundary value given by~\eqref{uniq:eq:annular-u}. Choose a smooth nonnegative radial $H$ on $\overline D$ with trace $A$ on the inner sphere and zero on the outer sphere, then $u-H\in H_0^1(D)$. Also $v-G\in X_s(A_R)\subset X_s(D)$. The interface $S_R$ is compactly contained in $D$. Both components are nonzero, and their boundary traces have the asserted supports. Theorem~\ref{uniq:thm:interior-interface} therefore identifies this pair as the unique pair in its stated class for these data.
\end{proof}
This construction establishes nonemptiness for the specified annular data. It does not establish existence in the uniqueness class for arbitrary compatible data or preservation of energy traces for the competition approximations.

Our last corollary gives the conditional full-sequence convergence in the uniqueness class.
\begin{corollary}\label{uniq:cor:full-sequence}
Assume the hypotheses of Theorem~\ref{thm:compact}. If every cluster pair satisfies the assumptions of Theorem~\ref{uniq:thm:collar}, or of Theorem~\ref{uniq:thm:interior-interface}, with the same $D,H,G$, then the entire family converges locally uniformly in $D$ to the unique pair. Its reaction measures converge locally weakly to the reaction of that pair. Convergence also holds in every smaller H\"older topology specified by the uniform estimates.
\end{corollary}
\begin{proof}
Every sequence has a convergent subsequence by Theorem~\ref{thm:compact}, and the uniqueness theorem identifies all cluster pairs. A sequence remaining a fixed positive distance from that pair in a compact-set supremum norm would have a subsequence converging to it, a contradiction. The uniform H\"older bounds give the smaller H\"older convergence by interpolation. The identity $\mu_\varepsilon=\Delta u_\varepsilon$ identifies every locally weak limit of the reaction measures with $\Delta u$.
\end{proof}

\section{Concluding remarks: the range $0<s\le 1/2$}

The obstacle reduction, the regularity and free-boundary results, and the
uniqueness theorems concern arbitrary bounded segregated balance pairs.
Inspection of our approach indicates that they could extend to
$0<s<1/2$ after certain technical modifications, except for the trace
statements of Section~\ref{sec:uniqueness}, since $H^s$ functions with
$s\le 1/2$ have no traces. Such pairs still arise as limits: the bound
$\mu_\varepsilon(K)\le M\|\Delta\zeta\|_{L^1}$, for a cutoff $\zeta$ equal
to one on $K$, together with Lemma~\ref{lem:energy} gives subsequential
convergence in $L^p_{\rm loc}(D)$ to a bounded segregated balance pair for
every $s\in(0,1)$.

The restriction $s>1/2$ is essential in Section~\ref{sec:coupled-holder},
which concerns estimates uniform in $\varepsilon$, and the proof of
Theorem~\ref{hold:thm:main} does not extend to $s\le 1/2$. The admissible
range $0<\beta<2s-1$ is empty, the natural scale for $u_\varepsilon$ is
$C^{1,\alpha}$ rather than a H\"older space of order less than one, and the
maximum argument of Theorem~\ref{hold:thm:liouville} uses sublinear growth
of the blow-ups, which fails for $C^{1,\alpha}$-normalized limits.

The following open questions indicate directions for future research.

\begin{enumerate}
\item[(i)] For $0<s<1/2$, do interior estimates independent of
$\varepsilon$ hold, and is the convergence locally uniform? This would
require a Liouville theorem for pairs normalized at different
differentiability levels.

\item[(ii)] For $s=1/2$, where $b=0$ and the obstacle problem is of
Signorini type, several estimates become logarithmic. Do uniform estimates
hold at this borderline order?
\end{enumerate}



\appendix
\renewcommand{\thesection}{A}
\refstepcounter{section}
\section*{Appendix. Test functions and Riesz-potential identities}\label{app:tests}

\begin{lemma}\label{lem:test-tail}
Let $0<\theta<1$ and $N=n+3$. For $\phi\in\mathcal S(\R^n)$, set
\[
\mathcal P_N(\phi)=\max_{|\ell|\le2}\sup_{x\in\R^n}
(1+|x|)^N|D^\ell\phi(x)|.
\]
Then
\begin{equation}\label{eq:schwartz-tail}
|(-\Delta)^\theta\phi(x)|\le
C_{n,\theta}\mathcal P_N(\phi)(1+|x|)^{-n-2\theta}.
\end{equation}
In particular $(-\Delta)^\theta\phi\in L^1\cap L^\infty$ and
\begin{equation}\label{eq:zero-integral}
\int_{\R^n}(-\Delta)^\theta\phi=0.
\end{equation}
If $\phi_r(x)=\phi((x-x_0)/r)$, then
\begin{equation}\label{eq:test-scaling}
(-\Delta)^\theta\phi_r(x)=r^{-2\theta}
(( -\Delta)^\theta\phi)((x-x_0)/r),
\qquad
\|(-\Delta)^\theta\phi_r\|_1=r^{n-2\theta}\|(-\Delta)^\theta\phi\|_1.
\end{equation}
For $0\le q<2\theta$, the map
$\phi\mapsto(-\Delta)^\theta\phi$ is continuous from $\mathcal S$ to
$L^1((1+|x|^q)\,dx)$.
\end{lemma}
\begin{proof}
The symmetric formula is
\[
(-\Delta)^\theta\phi(x)=\frac{c_{n,\theta}}2
\int\frac{2\phi(x)-\phi(x+h)-\phi(x-h)}{|h|^{n+2\theta}}\,dh.
\]
For $|x|\le2$, the numerator is bounded by
$\min\{\|D^2\phi\|_\infty|h|^2,4\|\phi\|_\infty\}$.
The radial integrals over $|h|<1$ and $|h|\ge1$ are respectively
$(2-2\theta)^{-1}$ and $(2\theta)^{-1}$, up to the surface measure of the unit sphere. This proves~\eqref{eq:schwartz-tail} on $B_2$.

Let $r=|x|>2$. If $|h|<r/2$, every point of the two Taylor segments has modulus at least $r/2$. The contribution from this region is bounded by
\[
C\mathcal P_N(\phi)r^{-N}\int_0^{r/2}\rho^{1-2\theta}\,d\rho
\le C\mathcal P_N(\phi)r^{-N+2-2\theta}.
\]
For $|h|\ge r/2$, the term containing $\phi(x)$ is at most
$C\mathcal P_N(\phi)r^{-N-2\theta}$, whereas
\[
\int_{|h|\ge r/2}
\frac{|\phi(x+h)|+|\phi(x-h)|}{|h|^{n+2\theta}}\,dh
\le Cr^{-n-2\theta}\|\phi\|_1.
\]
Since $N>n+2$ and $\|\phi\|_1\le C\mathcal P_N(\phi)$, these estimates give~\eqref{eq:schwartz-tail}.

Moreover,
\[
\int|2\phi(x)-\phi(x+h)-\phi(x-h)|\,dx
\le\min\{\|D^2\phi\|_1|h|^2,4\|\phi\|_1\}.
\]
Its integral against $|h|^{-n-2\theta}$ is finite. Fubini's theorem and invariance of the integral under translations therefore prove~\eqref{eq:zero-integral}. Changes of variables in the symmetric formula and its $L^1$ norm prove~\eqref{eq:test-scaling}. Finally,
\[
\int(1+|x|^q)|(-\Delta)^\theta\phi(x)|\,dx
\le C_{n,\theta,q}\mathcal P_N(\phi),
\]
because $q<2\theta$. Apply this inequality to differences of Schwartz functions to obtain continuity.
\end{proof}

\begin{lemma}\label{lem:fourier-localization}
Suppose $|f(x)|\le C(1+|x|^q)$ with $0\le q<2\theta$, $0<\theta<1$. The pairing
\[
\langle(-\Delta)^\theta f,\phi\rangle
=\int f(-\Delta)^\theta\phi
\]
defines a tempered distribution and extends the compact-test definition. On $\R^n\setminus\{0\}$ in Fourier variables,
\begin{equation}\label{eq:localized-multiplier}
\widehat{(-\Delta)^\theta f}=|\xi|^{2\theta}\widehat f.
\end{equation}
If an identity between such distributions and local derivatives holds against compactly supported smooth tests, it also holds against Schwartz tests.
\end{lemma}
\begin{proof}
Continuity of the pairing follows from Lemma~\ref{lem:test-tail}. Let $\zeta\in C_c^\infty$ equal one near zero and put $\phi_R=\zeta(\cdot/R)\phi$. For $\phi\in\mathcal S$, Leibniz' rule and rapid decay imply $\phi_R\to\phi$ in every Schwartz seminorm. Lemma~\ref{lem:test-tail} gives convergence of the fractional pairings, and the analogous convergence for local derivatives follows directly from polynomial growth. This proves the extension assertion.

For $\omega\in C_c^\infty(\R^n\setminus\{0\})$, both $\omega$ and $|\xi|^{2\theta}\omega$ have Schwartz inverse Fourier transforms. Apply the preceding extension and the Fourier multiplier formula on Schwartz functions to these tests. Duality yields~\eqref{eq:localized-multiplier}. All multiplier products in this argument are taken away from the origin, where the multiplier is smooth.
\end{proof}

For $0<\alpha<n$, the Riesz kernel and potential in~\eqref{eq:notation-riesz} are
\[
K_\alpha(x)=a_{n,\alpha}|x|^{\alpha-n},\qquad
a_{n,\alpha}=\frac{\Gamma((n-\alpha)/2)}{2^\alpha\pi^{n/2}\Gamma(\alpha/2)},
\qquad \mathcal I_\alpha f=K_\alpha*f.
\]
The convolution with a compactly supported finite measure is locally integrable, since $K_\alpha$ is locally integrable. It need not be finite at every point without a growth assumption.

\begin{lemma}\label{lem:riesz}
Use the Fourier convention
\[
\widehat f(\xi)=\int_{\R^n}e^{-ix\cdot\xi}f(x)\,dx.
\]
Then $\widehat K_\alpha(\xi)=|\xi|^{-\alpha}$ as tempered distributions. In particular, for $0<\alpha<\min\{2,n\}$ and compactly supported finite measures $f$,
\begin{equation}\label{eq:multiplier}
(-\Delta)^{\alpha/2}\mathcal I_\alpha f=f.
\end{equation}
For compactly supported bounded $f$, one also has
\begin{equation}\label{eq:riesz-balance}
-\Delta\mathcal I_{2-2s}f=\Ls f.
\end{equation}
Both equations hold in distributions.
\end{lemma}
\begin{proof}
Set $d_\alpha=(n-\alpha)/2>0$. The Gamma integral and the substitution $q|x|^2=r$ give, for $x\ne0$,
\[
|x|^{\alpha-n}=\frac1{\Gamma(d_\alpha)}\int_0^\infty q^{d_\alpha-1}e^{-q|x|^2}\,dq.
\]
The Fourier transform of the Gaussian is $(\pi/q)^{n/2}e^{-|\xi|^2/(4q)}$. Consequently, for $\xi\ne0$,
\begin{align*}
\widehat K_\alpha(\xi)
&=\frac1{2^\alpha\Gamma(\alpha/2)}
\int_0^\infty q^{-\alpha/2-1}e^{-|\xi|^2/(4q)}\,dq\\
&=\frac1{2^\alpha\Gamma(\alpha/2)}
\left(\frac{|\xi|^2}{4}\right)^{-\alpha/2}
\int_0^\infty r^{\alpha/2-1}e^{-r}\,dr
=|\xi|^{-\alpha}.
\end{align*}
The change of variables in the second line is $r=|\xi|^2/(4q)$. The calculation is also valid in tempered distributions. Indeed, testing the Gaussian integral against a Schwartz function is absolutely integrable in $q$: near $q=0$ the spatial pairing is bounded and $q^{d_\alpha-1}$ is integrable; near infinity it is $O(q^{-n/2})$, giving $q^{-\alpha/2-1}$. The Fourier-side calculation has the corresponding integrable bounds. Thus the interchange of integrals is justified, and both resulting kernels are locally integrable since $0<\alpha<n$.

For $f\in C_c^\infty$, multiplication of the locally integrable Fourier functions gives
\[
|\xi|^\alpha|\xi|^{-\alpha}\widehat f=\widehat f,
\qquad
|\xi|^2|\xi|^{-(2-2s)}\widehat f=|\xi|^{2s}\widehat f.
\]
The multiplier $|\xi|^{2s}$ agrees with the normalization~\eqref{eq:normalization}; see \cite{DPV,Bucur}. This proves the two identities for smooth data.

For a compactly supported finite measure $f$, let $f_\delta=f*\zeta_\delta$, where $\zeta_\delta$ is a smooth approximate identity. Associativity of convolution gives
\[
\mathcal I_\alpha f_\delta=(\mathcal I_\alpha f)*\zeta_\delta
\longrightarrow\mathcal I_\alpha f\quad\text{in }L^1_{\rm loc}.
\]
Outside a fixed ball containing all supports, the potentials are bounded in absolute value by $C|x|^{\alpha-n}|f|(\R^n)$, uniformly for small $\delta$. For a test function $\phi\in C_c^\infty$, Lemma~\ref{lem:test-tail}, with $s$ replaced by $\alpha/2$, gives $|(-\Delta)^{\alpha/2}\phi(x)|\le C_\phi(1+|x|)^{-n-\alpha}$ outside a fixed ball. The product of these bounds has integrable tail, uniformly in $\delta$. Local $L^1$ convergence and the tail bound therefore permit passage to the limit in
\[
\int\mathcal I_\alpha f_\delta\,(-\Delta)^{\alpha/2}\phi
=\int f_\delta\phi.
\]
This proves~\eqref{eq:multiplier}. For bounded compactly supported $f$, the same approximation gives $\mathcal I_{2-2s}f_\delta\to\mathcal I_{2-2s}f$ in $L^1_{\rm loc}$ and $\int f_\delta\Ls\phi\to\int f\Ls\phi$. Testing the smooth identity by $\phi$ yields~\eqref{eq:riesz-balance} in the limit.
\end{proof}
The restrictions of the lemma hold for both $\alpha=2s$ and $\alpha=2-2s$, because $n\ge2$ and $1/2<s<1$. All Riesz potentials in the preceding arguments have compactly supported data; no whole-space potential of the bounded, possibly nondecaying exterior datum is required.

\section*{Acknowledgements}

\textbf{Conflict of interest.} The authors state that there is no conflict of interest.

\vspace{0.5em} 

\textbf{Data availability.} Data sharing is not applicable to this article as no datasets were generated or
analysed during the current study.

\vspace{0.5em} 

\textbf{Declaration of use of AI.} The authors used GPT-6 Astra (OpenAI) during the preparation and revision of this manuscript for language editing, organization, \LaTeX{} formatting, and checking the clarity and internal consistency of the text. The mathematical arguments, results, and conclusions were developed and verified by the authors, who also checked all references and take full responsibility for the content of the manuscript.

\end{document}